\documentclass{amsart}

\IfFileExists{lmodern.sty}{\usepackage[T1]{fontenc}\usepackage{lmodern}}{\usepackage[OT1]{fontenc}}
\usepackage[utf8]{inputenc}
\usepackage[american]{babel}
\usepackage{amsmath,amssymb,amsthm,amsfonts}
\usepackage[a4paper, margin=2.5cm]{geometry}
\usepackage{array,booktabs,adjustbox}
\usepackage{enumitem}
\usepackage{listings}
\usepackage{longtable}
\usepackage{float}
\usepackage{placeins}
\usepackage{needspace}
\usepackage{mathrsfs}
\usepackage{pdflscape}
\usepackage{microtype}
\usepackage{xcolor}
\usepackage[sort,nocompress]{cite}
\usepackage[hidelinks,hypertexnames=false]{hyperref}
\usepackage{orcidlink}

\lstdefinelanguage{GAP}{
  morekeywords={function,end,if,then,else,elif,fi,for,in,do,od,while,repeat,until,return,local,not,and,or,mod,rec,true,false,fail},
  sensitive=true,
  morecomment=[l]{\#},
  morestring=[b]"
}
\theoremstyle{plain}
\newtheorem{thm}{Theorem}[section]
\newtheorem{cor}[thm]{Corollary}
\newtheorem{lem}[thm]{Lemma}
\newtheorem{prop}[thm]{Proposition}
\newtheorem*{Theorem A}{\textbf{Theorem A}}
\newtheorem*{Theorem B}{\textbf{Theorem B}}
\newtheorem*{Theorem C}{\textbf{Theorem C}}
\newtheorem*{Theorem D}{\textbf{Theorem D}}
\newtheorem*{Theorem E}{\textbf{Theorem E}}
\newtheorem*{Theorem F}{\textbf{Theorem F}}
\newtheorem*{Theorem G}{\textbf{Theorem G}}
\theoremstyle{definition}
\newtheorem{defn}[thm]{Definition}
\theoremstyle{remark}
\newtheorem{rem}[thm]{Remark}
\newtheorem{example}[thm]{Example}
\numberwithin{equation}{section}

\makeatletter
\g@addto@macro\normalsize{%
  \setlength{\abovedisplayskip}{3pt plus 2pt minus 1pt}%
  \setlength{\belowdisplayskip}{3pt plus 2pt minus 1pt}%
  \setlength{\abovedisplayshortskip}{0pt plus 1pt}%
  \setlength{\belowdisplayshortskip}{2pt plus 1pt minus 1pt}%
  \setlength{\jot}{2pt}%
}
\makeatother
\begin{document}
\raggedbottom

\title[Alternating Bilinear Maps and Algebraic Invariants]{Alternating Bilinear Maps and Algebraic Invariants of Nilpotent Lie Algebras and Finite $p$-Groups}
\author[F. Johari]{Farangis Johari\textsuperscript{*}\,\orcidlink{0000-0002-2173-0323}}
\thanks{\textsuperscript{*}Corresponding author: Farangis Johari (\texttt{farangis.johari@ufabc.edu.br}).}
\address{Center of Mathematics, Computer Science and Cognition,
Federal University of ABC, Av.\ dos Estados, 5001, Bang\'u, Santo Andr\'e, 09210-580, S\~ao Paulo, Brazil.}
\email{farangis.johari@ufabc.edu.br}

\author[A. Kaheni]{Azam Kaheni}
\address{Department of Mathematics, Faculty of
Mathematical Science and Statistics, University of Birjand, Birjand, Iran.}
\email{azamkaheni@birjand.ac.ir}

\date{}

\begin{abstract}
Let $\mathbb F$ be a field of characteristic different from two and let $\mathcal{ALT}$ be the category of alternating bilinear maps of finite-dimensional vector spaces over $\mathbb F$ whose values span their codomains. Continuing the study of Lie algebras of class two via alternating bilinear maps, we construct free objects and describe tensor and exterior squares, commutator kernels, $c$-nilpotent multipliers, and, for maps with nonzero codomain, $c$-capability for positive integers $c$. By extending the morphisms in $\mathcal{ALT}$, we describe automorphism groups and, for maps with nonzero codomain over $\mathbb F_p$, establish a categorical equivalence with finite $p$-groups of class two and exponent $p$ and the corresponding Lie algebras over $\mathbb F_p$, for odd primes $p$. We compare their Schur multipliers, tensor and exterior squares, commutator kernels, and epicenters, and compare capability. More generally, under the Lazard correspondence, we compare $k$-nilpotent multipliers and $k$-epicenters, as well as $k$-capability, of finite $p$-groups of class at most $c$ and their associated Lie rings when $c,k\geq1$ and $c+k<p$. Applications to groups of rank two and GAP computations are also presented.
\end{abstract}

\maketitle

\section{Introduction}\label{sec1}
\noindent\textbf{Terminology and Notation.}
Throughout, $p$ is an odd prime, $\mathbb F$ is a field of characteristic different from two, and $\mathbb F_p$ is the field with $p$ elements. Vector spaces and Lie algebras are finite dimensional except in unrestricted free presentations and auxiliary constructions.
\begin{itemize}[leftmargin=2em,itemsep=0pt,topsep=3pt]
\item $\operatorname{Hom}(X,Y)$ denotes the set of all morphisms from $X$ to $Y$, and $\operatorname{Hom}_{\mathbb F}(U,W)$ denotes the space of linear maps from $U$ to $W$.
\item $\mathbb{Z}_p^{(r)}$ denotes the direct product of $r$ copies of the cyclic group $\mathbb{Z}_p$ of order $p$.
\item For a group, Lie ring, or Lie algebra $H$, $\gamma_i(H)$ and $Z_i(H)$ denote the lower and upper central series, respectively. We put $\gamma_1(H)=H$, $\gamma_i(H)=[\gamma_{i-1}(H),H]$ for $i\ge2$, $Z_0(H)=0$ (or $1$ for groups), and $Z_1(H)=Z(H)$, the center of $H$. The derived subgroup or subalgebra is $\gamma_2(H)$.
\item For elements $g,h$ of a group, $[g,h]=ghg^{-1}h^{-1}$ and ${}^g h=ghg^{-1}$. For a Lie algebra, $[\cdot,\cdot]$ denotes the Lie bracket.
\item $\mathcal{ALT}$ and $\mathcal{ALT}^+$ denote the ordinary and enriched categories of spanning alternating bilinear maps $B:U\times U\to W$ over $\mathbb F$, and $\mathcal N_2$ denotes the category of finite-dimensional nilpotent Lie algebras of class two over $\mathbb F$. In the ordinary category morphisms are compatible pairs of linear maps; in the enriched category they also retain a central linear component (Definitions~\ref{def:s2-ALT} and~\ref{alt:def:enriched}).
\item $\mathcal{N}_2(n,m,p)$ is the category of $n$-dimensional nilpotent Lie algebras of class two over $\mathbb F_p$ with derived subalgebras of dimension $m$.
\item $\mathcal{EX}_p(n,m)$ is the category of finite $p$-groups of order $p^n$, nilpotency class two, and exponent $p$, whose derived subgroups have order $p^m$.
\item $\mathcal{ALT}_p(d,m)$ and $\mathcal{ALT}_p^+(d,m)$ are the ordinary and enriched categories over $\mathbb F_p$ with domain dimension $d=n-m$ and codomain dimension $m$. The notation $\mathcal{EX}_p$, $\mathcal{ALT}_p$, and $\mathcal{ALT}_p^+$ omits the fixed dimensions. In the categories with fixed parameters we assume $n>m\ge1$ and $m\le\binom{n-m}{2}$. The categories of alternating maps over finite fields without fixed dimensions have nonzero codomain ($W\ne0$).
\item $B_G$ and $B_L$ denote the alternating maps associated with $G$ and $L$; $L_B$ and $G_B$ denote the corresponding realizations. We write $L_G=L_{B_G}$ and, over $\mathbb F_p$, $G_L=G_{B_L}$.
\item $\operatorname{Aut}(H)$ denotes the group of all automorphisms of $H$; $\operatorname{Aut}(B)$ and $\operatorname{Aut}_+(B)$ are the ordinary and enriched automorphism groups of $B$.
\item $\mathcal M(H)$ and $Z^*(H)$ denote the Schur multiplier and epicenter of $H$, respectively; $\mathcal M^{(c)}(H)$ and $Z_c^*(H)$ denote the $c$-nilpotent multiplier and $c$-epicenter. The kernel of the commutator map from the nonabelian tensor square is denoted by $J_2(H)$.
\item $H(r)$ is a Heisenberg Lie algebra of dimension $2r+1$ for $r\ge1$; $A(n)$ is an abelian Lie algebra of dimension $n\ge0$.
\item For vector spaces over $\mathbb F$, $\otimes_{\mathbb F}$ denotes the ordinary (linear) tensor product over the field $\mathbb F$ (written $\otimes_{\mathbb F_p}$ when $\mathbb F=\mathbb F_p$) and $\wedge$ denotes the ordinary exterior product, with $\bigwedge^2 U=U\wedge U$. For groups and Lie algebras, the unadorned symbols $\otimes$ and $\wedge$ denote the corresponding nonabelian tensor and exterior products.
\item $\mathrm{Lie}(G)$ and $\mathrm{Grp}(L)$ denote the Lie ring and group associated with $G$ and $L$, respectively, under the Lazard correspondence.
\item In a semidirect product $N\rtimes A$, the group $N$ is normal and $A$ acts on $N$. For a vector space $V$, $V^*=\operatorname{Hom}_{\mathbb F}(V,\mathbb F)$ is its dual and $S^2V$ its symmetric square. We write $\mathbb F_p^*=\mathbb F_p\setminus\{0\}$ for the multiplicative group of $\mathbb F_p$, $\mathcal C\simeq\mathcal D$ for an equivalence of categories, and $\operatorname{Id}_{\mathcal C}$ for the identity functor on a category $\mathcal C$.
\item $\operatorname{rad}(B)=\{u\in U:B(u,v)=0\text{ for all }v\in U\}$ denotes the radical of $B$. A spanning map satisfies $\operatorname{span}_{\mathbb F}B(U,U)=W$. The special, generalized Heisenberg, nondegenerate and capable subcategories retain all morphisms of their ambient categories between objects satisfying the respective conditions in Section~\ref{sec2}.
\item The superscript $\mathrm{cap}$ denotes the full subcategory of capable objects: $\mathcal{EX}_p^{\mathrm{cap}}(n,m)$, $\mathcal N_2^{\mathrm{cap}}(n,m,p)$, and $\mathcal{ALT}_p^{+,\mathrm{cap}}(n-m,m)$ have the ambient categories specified above.
\item For a group $G$, $\Phi(G)$ is its Frattini subgroup and $\exp(G)$ its exponent. For a Lie algebra $L$, $H_i(L,\mathbb F)$ and $H^i(L,\mathbb F)$ denote Chevalley--Eilenberg homology and cohomology with trivial coefficients. The subscript $\mathbb Z$ on $k$-nilpotent multipliers and $k$-epicenters indicates that they are taken in the category of Lie rings.
\end{itemize}

\smallskip\noindent\textbf{Background and Motivation.}
The use of bilinear maps in the study of groups of class two goes back to Brahana and Baer (see \cite[Section~10]{kh} and \cite[Section~V.5]{jab}). Blackburn \cite{bla} used alternating forms to describe groups of class two with derived subgroup of order $p$, and Wilson \cite{wil3,wil1,wil2} developed related methods involving bilinear forms and algebras. For finite-dimensional nilpotent Lie algebras of class two, Johari \cite{johari5} established a framework based on alternating bilinear maps for the Schur multiplier and epicenter.

A central theme in both group and Lie algebra theory is \emph{capability}: a group or Lie algebra $H$ is capable if it is isomorphic to a central quotient $E/Z(E)$, which is equivalent to the triviality of its epicenter $Z^*(H)$ (see Section~\ref{sec2} for formal definitions). Among objects of class two, special $p$-groups (where $Z(G)=\gamma_2(G)=\Phi(G)\cong\mathbb Z_p^{(k)}$ for $k\ge 1$, called extraspecial when $k=1$) and their Lie algebra counterparts, generalized Heisenberg Lie algebras (where $Z(H)=\gamma_2(H)$ of dimension $k\ge 1$, called Heisenberg when $k=1$; see \cite[Section~2]{johari5}), play a fundamental structural role. For special $p$-groups, Heineken \cite{h}, Magidin \cite{mag1}, and Mazur \cite{mazur} used alternating forms and linear transformations to study capability, including the case of rank two. On the Lie algebra side, capability for a derived subalgebra of dimension two was studied in \cite{jo2,NiroomandJohariParvizi2016}, and the corresponding algebraic invariants in \cite{j1n}. Bounds on the dimension of the center factor of capable Lie algebras of class two were obtained in \cite{JohariCenter2022}, while capability and algebraic invariants for generalized Heisenberg Lie algebras of certain ranks were studied in \cite{JohariFunctors2022,NiroomandJohari2018}.

The Lazard correspondence gives an equivalence between finite $p$-groups and finite Lie rings of $p$-power order, both of nilpotency class less than $p$, via the Baker--Campbell--Hausdorff formula and its inverse \cite{Cica,eick}. For groups of exponent $p$, the associated Lie rings are $\mathbb F_p$-Lie algebras. Eick, Horn, and Zandi \cite{eick} compared Schur multipliers and epicenters under this correspondence; a functorial comparison of Schur multipliers is also given in \cite{Garaialde2017}.

The $c$-nilpotent multiplier generalizes the Schur multiplier as the Baer invariant for the variety of nilpotent objects of class at most $c$ (see \cite{BurnsEllis1997,JohariHigher}), and $c$-capability asks whether an object can be realized as a quotient by the $c$th upper central term. Direct sums of Lie algebras, two-generator $2$-groups of class two, and Lie algebras with derived subalgebra of dimension two have been studied in \cite{MonfaredJohari2020,JohariHigher,ParviziJohari2019}. For finite two-generator $p$-groups of class two, the structure of the $2$-nilpotent multiplier and the characterization of $2$-capable groups were obtained in \cite{JohariKaheni2023}. Related work includes exact sequences and bounds for $c$-nilpotent multipliers \cite{NiroomandJohari2020c} and bounds on Schur multipliers \cite{JohariBounds2024,JohariMax2021,NiroomandJohari2019}.

The framework developed in \cite{johari5} focuses on the Schur multiplier and epicenter of Lie algebras of class two. A further question is how other invariants can be described directly in terms of alternating bilinear maps. There is also a categorical issue: although compatible pairs of linear maps suffice to classify the objects up to isomorphism, they do not retain all the information in a homomorphism. In particular, the functors to the ordinary category of alternating maps are not faithful because they forget the central linear component.

Our aim is to extend the approach of \cite{johari5} to these invariants and to account for the missing component of the morphisms. To this end, we distinguish the category $\mathcal{ALT}$, whose morphisms are compatible pairs of linear maps, from $\mathcal{ALT}^+$, whose morphisms also retain a central linear component. Over $\mathbb F_p$, the categories $\mathcal{EX}_p(n,m)$ and $\mathcal N_2(n,m,p)$ consist of groups of class two and exponent $p$ of order $p^n$ and Lie algebras of class two of dimension $n$, respectively, with derived subgroup of order $p^m$ or derived subalgebra of dimension $m$. The corresponding category of alternating maps is $\mathcal{ALT}_p^+(n-m,m)$. We begin with free objects and free presentations, which lead to formulas for $c$-nilpotent multipliers and a linear criterion for $c$-capability. In addition to the known description of the Schur multiplier, we develop models for the nonabelian tensor square, exterior square, and commutator kernel and establish the naturality of the corresponding comparisons. Retaining the central component in the morphisms then gives a description of the automorphism groups as split extensions.

Over $\mathbb F_p$, these constructions distinguish the equivalence of the enriched categories from the classification up to isomorphism in the ordinary category. In conjunction with the Lazard correspondence, they allow us to compare Schur multipliers, tensor and exterior squares, commutator kernels, epicenters, and capability for every odd prime, including $p=3$. We also compare $k$-nilpotent multipliers, $k$-epicenters, and $k$-capability of finite $p$-groups of class at most $c$ with those of their associated Lie rings under the bound $c+k<p$. For groups of class two and exponent $p$, this gives comparisons with the corresponding Lie algebras when $k+2<p$. As an application, we relate the classification and invariant formulas for generalized Heisenberg Lie algebras of rank two to those for special $p$-groups of rank two, including capable and noncapable cases. Computations in GAP illustrate the comparisons of algebraic invariants in Theorems B, E, and G.

\subsection{Main results}

Continuing the investigation in \cite{johari5}, we present our main results for objects $B:U\times U\to W$ of $\mathcal{ALT}$ over a field $\mathbb F$ of characteristic different from two. We denote by $L_B$ the Lie algebra corresponding to $B$, with underlying vector space $L_B=U\oplus W$ (Definition~\ref{alt:def:realization}). The definitions and notation used below are given in Section~\ref{sec2}.

We first investigate free objects in $\mathcal{ALT}$ (Definition~\ref{alt:def:free}) and their Lie algebra realizations. The resulting presentations are then used to describe nilpotent multipliers and $c$-epicenters.

For an alternating map $B:U\times U\to W$, let $\xi_B:U\wedge U\to W$ be induced by $u\wedge v\mapsto B(u,v)$. For a free Lie algebra $F$, $F_i$ denotes its homogeneous component of bracket degree $i$.
\begin{Theorem A}
Let $V$ be a finite-dimensional $\mathbb F$-vector space and let $B:U\times U\to W$ be an object of $\mathcal{ALT}$. Then:
\begin{enumerate}
\item The alternating map $B_V^{\mathrm{fr}}:V\times V\to V\wedge V$, $(v,v')\mapsto v\wedge v'$, is free on $V$ relative to the domain functor $B\mapsto U$ on $\mathcal{ALT}$. There is a natural bijection
\[
\operatorname{Hom}_{\mathcal{ALT}}(B_V^{\mathrm{fr}},B)\cong\operatorname{Hom}_{\mathbb F}(V,U).
\]
\item There are a Lie algebra isomorphism preserving the generators and a natural bijection
\[
\begin{aligned}
L_{B_V^{\mathrm{fr}}}&\cong\mathfrak F(V)/\gamma_3(\mathfrak F(V)),\\
\operatorname{Hom}_{\mathcal{ALT}^{+}}(B_V^{\mathrm{fr}},B)&\cong\operatorname{Hom}_{\mathbb F}(V,U\oplus W),
\end{aligned}
\]
where $\mathfrak F(V)$ is the free Lie algebra on $V$, its displayed quotient is free in the variety of Lie algebras of class at most two, and $U\oplus W$ is viewed as the underlying vector space of $L_B$.
\item Writing $F=\mathfrak F(U)$ and identifying $F_2$ with $U\wedge U$, we have
\[
L_B\cong F/R_B,\qquad R_B=\ker\xi_B+\gamma_3(F).
\]
\end{enumerate}
\end{Theorem A}

Using the description of the Schur multiplier in \cite{johari5} (Definition~\ref{def:s2-schur-B}), we introduce the tensor square, exterior square, and associated commutator kernel of an alternating map in Definitions~\ref{alt:def:squares} and~\ref{alt:def:j2}. The following theorem compares these constructions with those of $L_B$.

\begin{Theorem B}
For every object $B:U\times U\to W$ of $\mathcal{ALT}$, the following are isomorphisms of abelian Lie algebras:
\begin{align*}
(1)\quad L_B\otimes L_B&\cong\mathcal T(B),&
(2)\quad L_B\wedge L_B&\cong\mathcal E(B),\\
(3)\quad J_2(L_B)&\cong J_2(B),&
(4)\quad \mathcal M(L_B)&\cong\mathcal M(B).
\end{align*}
\begin{enumerate}
\setcounter{enumi}{4}
\item There are exact sequences
\[
\begin{aligned}
0\longrightarrow J_2(B)&\longrightarrow\mathcal T(B)\longrightarrow W\longrightarrow0,\\
0\longrightarrow\mathcal M(B)&\longrightarrow\mathcal E(B)\longrightarrow W\longrightarrow0.
\end{aligned}
\]
\item The isomorphisms in (1)--(4) are natural for the coordinate Lie algebra realizations on $\mathcal{ALT}$ and $\mathcal{ALT}^{+}$ with the induced morphisms described in Section~\ref{sec:alternating-invariants}.
\end{enumerate}
\end{Theorem B}
The multiplier comparison in (4) was previously established in \cite[Proposition~4.3]{johari5}.

The free presentation in Theorem~A allows us to describe the $c$-nilpotent multiplier of an alternating map, introduced in Definition~\ref{alt:def:higher}.

For a subspace $P$ of a free Lie algebra, $[P,{}_cU]$ denotes the span of left-normed brackets $[x,u_1,\ldots,u_c]$ with $x\in P$ and $u_i\in U$.
\begin{Theorem C}
Let $B:U\times U\to W$ be an object of $\mathcal{ALT}$ and let $c\geq1$. The following are isomorphisms of vector spaces. In particular,
\[
\mathcal M^{(c)}(B)\cong\mathcal M^{(c)}(L_B).
\]
Put $F=\mathfrak F(U)$ and $K_B=\ker\xi_B$. If $c\geq2$, then
\[
\mathcal M^{(c)}(B)\cong F_{c+1}\oplus\frac{F_{c+2}}{[K_B,{}_cU]}.
\]
For $c=1$, the formula is
\[
\mathcal M^{(1)}(B)\cong K_B\oplus F_3/[K_B,U]\cong\mathcal M(B).
\]
\end{Theorem C}

Extending the epicenter criterion of \cite{johari5}, we introduce the $c$-epicenter and $c$-capability in Definition~\ref{alt:def:epicenter}. The following theorem gives an explicit linear criterion.

Write $U^{\otimes c}=U\otimes_{\mathbb F}\cdots\otimes_{\mathbb F} U$ for the $c$-fold linear tensor power over $\mathbb F$.
\begin{Theorem D}
Let $B:U\times U\to W$ be an object of $\mathcal{ALT}$ with $W\ne0$, and let $c\geq1$. With $F=\mathfrak F(U)$ and $K_B=\ker\xi_B$, write $D_c(B)=[K_B,{}_cU]$ and let $\widetilde w\in F_2$ be any preimage of $w\in W$ under $\xi_B$. Then:
\begin{enumerate}
\item $Z_c^*(L_B)=0\oplus Z_c^*(B)=0\oplus\{w\in W:[\widetilde w,{}_cU]\subseteq D_c(B)\}$; in particular, $L_B$ is $c$-capable if and only if $B$ is $c$-capable.
\item $Z_c^*(B)=\ker\Theta_c$, where the linear map $\Theta_c:W\to\operatorname{Hom}_{\mathbb F}(U^{\otimes c},F_{c+2}/D_c(B))$ is given by
\[
\Theta_c(w)(u_1\otimes_{\mathbb F}\cdots\otimes_{\mathbb F} u_c)=[\widetilde w,u_1,\ldots,u_c]+D_c(B).
\]
The map $\Theta_c$ is independent of the choice of $\widetilde w$. Consequently, $B$ is $c$-capable if and only if $\Theta_c$ is injective.
\end{enumerate}
\end{Theorem D}

The enriched morphisms of Definition~\ref{alt:def:enriched} give a description of the automorphism group of the corresponding Lie algebra. We use the notation in Definition~\ref{alt:def:aut}.

\begin{Theorem E}
For every object $B:U\times U\to W$ of $\mathcal{ALT}$:
\begin{enumerate}
\item $\operatorname{Aut}_{+}(B)\cong\operatorname{Aut}(L_B)$.
\item The sequence
\[
1\longrightarrow\operatorname{Hom}_{\mathbb F}(U,W)\longrightarrow
\operatorname{Aut}_{+}(B)\longrightarrow\operatorname{Aut}(B)\longrightarrow1
\]
is split exact, with the space of linear maps viewed as an additive group.
\item $\operatorname{Aut}(L_B)\cong\operatorname{Hom}_{\mathbb F}(U,W)\rtimes\operatorname{Aut}(B)$, where $(\alpha,\beta)\in\operatorname{Aut}(B)$ acts on $t\in\operatorname{Hom}_{\mathbb F}(U,W)$ by $\beta t\alpha^{-1}$.
\end{enumerate}
\end{Theorem E}

\medskip
\noindent\textbf{Applications to finite $p$-groups.}

We now apply the preceding results to finite $p$-groups of class two and exponent $p$, for odd primes $p$. The enriched category provides a common description of their algebraic invariants and those of the corresponding Lie algebras.

\begin{Theorem F}
Let $p$ be an odd prime and let $n>m\ge1$ be integers with $m\le\binom{n-m}{2}$. Then the categories $\mathcal{EX}_p(n,m)$, $\mathcal{ALT}_p^+(n-m,m)$, and $\mathcal{N}_2(n,m,p)$ are equivalent. Their isomorphism classes correspond bijectively to those of $\mathcal{ALT}_p(n-m,m)$. The functors to the ordinary pair category $\mathcal{ALT}_p(n-m,m)$ are full, essentially surjective, and reflect isomorphisms, but are not faithful.
\end{Theorem F}

Combining the categorical equivalences with the invariant comparisons and the Lazard correspondence gives the following result.

\begin{Theorem G}
Let $G\in\mathcal{EX}_p(n,m)$, where $p$ is an odd prime, and let $B_G$ and $L_G$ be the corresponding alternating bilinear map and Lie algebra, respectively. Then the following statements hold:
\begin{enumerate}
\item $\operatorname{Aut}(G)\cong\operatorname{Aut}_{+}(B_G)\cong\operatorname{Aut}(L_G)$.
\item $\mathcal M(G)\cong\mathcal M(B_G)\cong\mathcal M(L_G)$.
\item $G\otimes G\cong\mathcal T(B_G)\cong L_G\otimes L_G$.
\item $G\wedge G\cong\mathcal E(B_G)\cong L_G\wedge L_G$.
\item $J_2(G)\cong J_2(B_G)\cong J_2(L_G)$.
\item $Z^*(G)\cong Z^*(B_G)\cong Z^*(L_G)$.
\item $G$ is capable if and only if $B_G$ is capable if and only if $L_G$ is capable.
\end{enumerate}
The isomorphisms in (2)--(6) are isomorphisms of $\mathbb F_p$-vector spaces. Furthermore, for every positive integer $k$ with $k+2<p$, the following statements hold:
\begin{enumerate}
\setcounter{enumi}{7}
\item $\mathcal M^{(k)}(G)\cong\mathcal M^{(k)}(B_G)\cong\mathcal M^{(k)}(L_G)$.
\item $Z_k^*(G)\cong Z_k^*(B_G)\cong Z_k^*(L_G)$.
\item $G$ is $k$-capable if and only if $B_G$ is $k$-capable if and only if $L_G$ is $k$-capable.
\end{enumerate}
The isomorphisms in (8)--(9) are isomorphisms of $\mathbb F_p$-vector spaces.
\end{Theorem G}

The comparison of $k$-nilpotent multipliers, $k$-epicenters, and $k$-capability also holds for finite $p$-groups of class at most $c$ and their associated Lie rings whenever $c$ and $k$ are positive integers with $c+k<p$; see Theorem~\ref{higher:multiplier}.

\smallskip\noindent\textbf{Organization of the Paper.}
Section~\ref{sec2} recalls the definitions and results needed throughout the paper. Building on this background, Section~\ref{sec:alternating-invariants} develops the invariants of alternating bilinear maps, proves Theorems~A--E, and describes second cohomology. We then turn to finite $p$-groups in Section~\ref{sec3}, where we prove Theorem~F and the automorphism comparison in Theorem~G(1). Section~\ref{sec5} completes the proof of Theorem~G, extends the comparison of $k$-nilpotent multipliers and $k$-capability through the Lazard correspondence, and applies these results to groups of rank two. Finally, Section~\ref{sec6} presents the GAP computations, with the corresponding programs and parameters collected in Appendix~\ref{app:gap}.

  \section{Preliminaries}\label{sec2}
We recall the definitions and results needed to study alternating bilinear maps, their invariants, and their applications to Lie algebras and finite $p$-groups of class two.

\subsection{Alternating bilinear maps and their realizations}\label{subsec:s2-alt}
We first describe the categories of alternating maps and their realizations.
Let $ \mathbb{F} $ be a field of characteristic different from two.
The spaces defining alternating maps are finite-dimensional; unrestricted free Lie algebras and auxiliary objects need not be finite-dimensional.

Let \( V_1 \) and \( V_2 \) be two \( \mathbb{F} \)-vector spaces. We first recall alternating, nondegenerate, and spanning bilinear maps.

\begin{defn}\label{def:s2-alternating}
A bilinear map \( B : V_1 \times V_1 \to V_2 \) is called alternating if \( B(v, v) = 0 \) for all \( v \in V_1 \).
For an alternating map $B$ and subsets $Y_1,Y_2$ of $V_1$, put
 \begin{equation}\label{3.1}
B(Y_1, Y_2) = \langle B(x, y) \mid x \in Y_1, y \in Y_2 \rangle. 
 \end{equation}
A bilinear map \( B : V_1 \times V_1 \to V_2 \) is called nondegenerate if the set \( \{ x \in V_1 \mid B(x,V_1) = B(V_1, x) = 0 \} \) is zero. For alternating $B$, this set is denoted by $\operatorname{rad}(B)$.
We call $B$ spanning if $V_2=B(V_1,V_1)$. From now on, we assume that \( V_2 = B(V_1, V_1) \) for every alternating bilinear map $B$.
\end{defn}

Next, we introduce the ordinary category of alternating bilinear maps.
\begin{defn}\label{def:s2-ALT}
Consider the category $\mathcal{ALT}$ whose objects are alternating bilinear maps $B : U \times U\rightarrow W $ such that $U$ and  $W$ are finite-dimensional vector spaces over the field $ \mathbb{F}$ and the image of $B $ spans $W.$ The rank and dimension of $B$ are defined as $\dim W$ and $\dim U$, respectively. Unlike the convention in \cite[Section~1]{johari5}, we also allow zero vector spaces, in particular $W=0$ (so $B=0$), in order to include free objects on at most one generator. The definitions of rank and dimension are unchanged. We retain the convention that $\mathcal N_2$ (Definition~\ref{def:s2-categories}) consists of Lie algebras of class exactly two; the variety of Lie algebras of class at most two is used explicitly when discussing free objects.
A morphism between \( B_1 : U_1 \times U_1 \to W_1 \) and \( B_2 : U_2 \times U_2 \to W_2 \) is a pair \( (\delta_U, \delta_W) \), where \( \delta_U : U_1 \to U_2 \) and \( \delta_W : W_1 \to W_2 \) are linear maps satisfying \( \delta_W B_1 = B_2(\delta_U \times \delta_U) \).
Composition is componentwise and identities are pairs of identity maps $(\mathrm{id}_U,\mathrm{id}_W)$, where $\mathrm{id}_V$ denotes the identity map on a vector space or object $V$.
\end{defn}
Definitions~\ref{def:s2-alternating} and~\ref{def:s2-ALT}, the morphisms of $\mathcal{ALT}$, and the notation \eqref{3.1} follow \cite[Definitions~3.1--3.2 and (3.1)]{johari5}.

\begin{defn}\label{alt:def:enriched}
The enriched category $\mathcal{ALT}^+$ has the same objects as $\mathcal{ALT}$, but its morphisms are triples $(\alpha,\beta,t)$, where $(\alpha,\beta)$ is an ordinary morphism from $B:U\times U\to W$ to $B':U'\times U'\to W'$ and $t:U\to W'$ is linear. For composable triples $f=(\alpha,\beta,t)$ and $g=(\alpha',\beta',t')$, put
\[
gf=(\alpha'\alpha,\beta'\beta,t'\alpha+\beta't).
\]
The identity is $(\mathrm{id}_U,\mathrm{id}_W,0)$. Here, the term enriched refers to the additional central linear component of a morphism, rather than enrichment in the usual categorical sense.
\end{defn}

We next fix notation for the corresponding categories with prescribed dimensions and orders over $\mathbb F_p$.
\begin{defn}\label{def:s2-categories}
Let $p$ be an odd prime and let $n>m\ge1$ be integers. Put $d=n-m$.
\begin{enumerate}
\item The category $\mathcal N_2$ consists of finite-dimensional nilpotent Lie algebras of class two over $\mathbb F$. When $\mathbb F=\mathbb F_p$, let $\mathcal N_2(n,m,p)$ be the full subcategory of $\mathcal N_2$ whose objects have dimension $n$ and derived subalgebra of dimension $m$.
\item The category $\mathcal{EX}_p$ consists of finite $p$-groups of class two and exponent $p$ \cite{mazur}. The category $\mathcal{EX}_p(n,m)$ is the full subcategory of $\mathcal{EX}_p$ whose objects have order $p^n$ and derived subgroup of order $p^m$.
\item When $\mathbb F=\mathbb F_p$, the category $\mathcal{ALT}_p$ is the full subcategory of $\mathcal{ALT}$ of spanning alternating maps with $W\ne0$. The category $\mathcal{ALT}_p(d,m)$ is its full subcategory of objects with $\dim U=d$ and $\dim W=m$. In the categories with fixed parameters, $n>m\ge1$, $d=n-m$, and $m\le\binom d2$ by surjectivity of the induced map $U\wedge U\to W$.
\item For the categorical equivalence we use $\mathcal{ALT}_p^+$, the restriction of $\mathcal{ALT}^+$ to the objects of $\mathcal{ALT}_p$, with morphisms, composition and identities as in Definition~\ref{alt:def:enriched}. The category $\mathcal{ALT}_p^+(d,m)$ is defined in the same way.
\end{enumerate}
The group and Lie algebra categories have group and Lie algebra homomorphisms, respectively, as morphisms. A full subcategory specified by a condition on objects retains all ambient morphisms between those objects. In particular, the special, generalized Heisenberg, nondegenerate and capable subcategories used below are full; the object conditions are given in Definitions~\ref{def:s2-alternating}, \ref{def:s2-capable}, and~\ref{def:s2-special}.
\end{defn}

The next remark compares the enriched and ordinary categories of alternating maps via the forgetful functor.
\begin{rem}\label{rem:s2-forgetful}
The pair category $\mathcal{ALT}_p$ is retained for the invariants below. The forgetful functor from $\mathcal{ALT}_p^+$ to $\mathcal{ALT}_p$ is full and bijective on isomorphism classes, but is not faithful in general: for nonzero $t:U\to W$, the distinct automorphisms $(\mathrm{id}_U,\mathrm{id}_W,t)$ and $(\mathrm{id}_U,\mathrm{id}_W,0)$ have the same image.
\end{rem}

We now attach an alternating map to a Lie algebra of class two and to a group of class two and exponent $p$.
We identify $(\mathbb F_p,+)$ with the cyclic group $\mathbb Z_p$ when viewing elementary abelian groups as vector spaces.
\begin{defn}\label{def:s2-BLBG}
\begin{enumerate}
\item[(a)] For a given object \( L \) of \( \mathcal{N}_2 \), consider \( U_L = L/\gamma_2(L) \) and \( W_L = \gamma_2(L) \) as \( \mathbb{F} \)-vector spaces. Define
 \begin{align}\label{3.2}
B_L :  U_L \times U_L &\to  W_L\nonumber \\
(x + \gamma_2(L), y + \gamma_2(L)) & \mapsto [x, y]. 
 \end{align}
\item[(b)] For every object $ G $ of $\mathcal{EX}_p,$  we associate the $\mathbb{F}_p$-vector spaces $U_G = G/\gamma_2(G)$ and  $W_G=\gamma_2(G)$ and  define 
 \begin{align}\label{e11}
  B_G : U_G \times U_G\rightarrow W_G ~\text{ given by}~ B_G(g\gamma_2(G), h\gamma_2(G)) = [g, h].
 \end{align}
\end{enumerate}
\end{defn}
Since $\gamma_2(L)$ is central, $B_L$ is well defined; bilinearity and alternation follow from the Lie bracket, and its image spans $\gamma_2(L)$ by definition. See \cite[(3.2)]{johari5}. 
Similarly, centrality of $W_G$ and the commutator identities for groups of class two imply that $B_G$ is well defined, alternating, and bilinear over $\mathbb F_p$. Its image spans $W_G$. We next define the morphisms induced on these alternating maps by Lie algebra and group homomorphisms.

\begin{defn}\label{def:s2-induced}
\begin{enumerate}
\item[(a)] For two objects \( H_1 \) and \( H_2 \) of \( \mathcal{N}_2 \) with a Lie algebra homomorphism \( \delta : H_1 \to H_2 \), consider
$U_{H_i} = H_i / \gamma_2(H_i)$ and $ W_{H_i} = \gamma_2(H_i)$ as $\mathbb{F}$-vector spaces for each $ i = 1, 2.$
The induced linear maps are
\begin{align*}
    \delta_1 &: U_{H_1} \to U_{H_2} \ \text{given by} \ a + \gamma_2(H_1) \mapsto \delta(a) + \gamma_2(H_2),\nonumber\\
\delta_2 &= \delta \vert_{W_{H_1}} : W_{H_1} \to W_{H_2}, 
\end{align*}
where \( \delta \vert_{W_{H_1}} \) denotes the restriction of \( \delta \) to \( \gamma_2(H_1) \). 
\item[(b)] For two objects $ K_1 $ and $ K_2 $ of $ \mathcal{EX}_p$ with   a  homomorphism $\sigma :K_1 \rightarrow K_2,$ consider 
$ U_{K_i}=K_i/\gamma_2(K_i)$ and  $ W_{K_i}=\gamma_2(K_i) $ as $\mathbb{F}_p$-vector spaces for each $ i=1,2.$ Now,
    we can define two maps
     \begin{equation}\label{ep}
     \sigma_1 : U_{K_1} \rightarrow U_{K_2} ~\text{given by}~a \gamma_2(K_1)\mapsto \sigma (a)\gamma_2(K_2)~~\text{and}~~ \sigma_2=\sigma\vert_{W_{K_1}} :W_{K_1} \rightarrow W_{K_2},
     \end{equation}where $\sigma\vert_{W_{K_1}}$ denotes the restriction of $\sigma$ to $W_{K_1}.$ 
\end{enumerate}
\end{defn}
The maps $\delta_1$ and $\delta_2$ are linear and satisfy \( \delta_2 B_{H_1} = B_{H_2} (\delta_1 \times \delta_1) \), and so the pair \( (\delta_1, \delta_2) \) is a morphism between \( B_{H_1} \) and \( B_{H_2} \). This is \cite[(3.3)]{johari5}, and the resulting functor from $\mathcal N_2$ to $\mathcal{ALT}$ is \cite[Theorem~3.4]{johari5}. 
The maps $\sigma_1$ and $\sigma_2$ are linear and satisfy $\sigma_2 B_{K_1}= B_{K_2}(\sigma_1 \times \sigma_1 )$ and so the pair $(\sigma_1, \sigma_2 )$ is a morphism between $B_{K_1}$ and $B_{K_2}$. The next remark contrasts the ordinary pair functor with the enriched realization.

\begin{rem}\label{rem:s2-pair-functor}
With arbitrary Lie homomorphisms as morphisms and the codomain restricted to alternating maps with $W\ne0$, that pair functor is full and essentially surjective and reflects isomorphisms, but it is not faithful. Indeed, $(u,w)\mapsto(u,w+t(u))$ and the identity of $L_B$ (Definition~\ref{alt:def:realization}) induce the same ordinary pair for any nonzero linear map $t:U\to W$. The enriched category of Definition~\ref{alt:def:enriched} retains this component. Over any ground field, the coordinate realization $B\mapsto L_B$, $(\alpha,\beta,t)\mapsto((u,w)\mapsto(\alpha u,\beta w+t(u)))$ is fully faithful: all Lie homomorphisms have this unique form because they preserve the derived subalgebra. It is essentially surjective by choosing a complement to the derived subalgebra. Thus the enriched category restricted to $W\ne0$ is equivalent to $\mathcal N_2$; if abelian Lie algebras are included on the Lie side, the equivalence also includes zero codomains. The finite-field case is proved in detail in Section~\ref{sec3}.
\end{rem}

We recall the construction of the Lie algebra associated with an alternating map.
\begin{defn}\label{alt:def:realization}
Given an object \( B : U \times U \to W \) in the category \( \mathcal{ALT} \), the corresponding Lie algebra \( L_B \) of nilpotency class at most two can be described as follows:

Put $d=\dim U$ and $m=\dim W$. Choose a basis \( \{u_1, \dots, u_{d}\} \) for \( U \) and a basis \( \{w_1, \dots, w_m\} \) for \( W \). Thus the set \( \{(u_i,0):1\leq i\leq d\}\cup\{(0,w_j):1\leq j\leq m\} \) is a basis for the vector space \( L_B = U \oplus W \). We define a bracket \([ \cdot, \cdot ]: L_B \times L_B \to L_B \) given by 
\[
[(x, w), (y, w')] = (0, B(x, y)),
\]
where \( x, y \in U, w, w' \in W \). We have  
\begin{align}\label{e34}
L_B = U \oplus W \cong \langle u_i, w_r  &\mid 
[u_i, u_j] = B(u_i, u_j),  [w_r, w_s] = [u_i, w_r] = 0, \\ & 1 \leq i, j \leq d, 1 \leq r, s \leq m \rangle\nonumber. 
\end{align}

Since $B$ is spanning, $\gamma_2(L_B)=0\oplus W$, and the bracket gives $Z(L_B)=\operatorname{rad}(B)\oplus W$. Thus $L_B$ belongs to $\mathcal N_2$ when $W\ne0$ and is abelian when $W=0$. See \cite[(3.4)]{johari5}.
\end{defn}

Over $\mathbb F_p$, we similarly construct the group associated with an alternating map.
\begin{defn}\label{def:s2-GB}
   For a given object $B : U \times U\rightarrow W$ of rank $ m $ ($m>0$) and dimension $d$ in the category $\mathcal{ALT}_p,$ by \cite[Remark 5.3]{mazur}, the corresponding $p$-group $ G_B $ in $\mathcal{EX}_p$  can be described as follows:
 \\
   Choose a basis $\{x_1, \ldots, x_{d} \}$ for $U$  and a basis $ \{w_1,\ldots,w_m\} $ for $ W. $ Thus 
   \[ B = B_1w_1 + \dots + B_mw_m,\] where
$B_1,\ldots,    B_m$ are alternating bilinear forms on $ U.$ Set $a_{ijk}=B_k(x_i,x_j)\in\mathbb F_p$, interpreting these coefficients in group powers by integer representatives modulo $p$.
    We have
\begin{align}\label{gm}
G_B =\langle  x_i, q_r|
x^p_i=q^p_r=1, &[q_r,q_s]=[x_i,q_s]=1, [x_i, x_j] =\prod_{k=1}^m q_k^{a_{ijk}},\\&1\leq i,j\leq d,1\leq r,s\leq m\rangle.\nonumber
\end{align}
The same group is obtained on the set $U\oplus W$ with the multiplication
\begin{equation}\label{eq:s2-coordinate-law}
(u,w)*(v,z)=\Bigl(u+v,\ w+z+\tfrac12\,B(u,v)\Bigr),
\end{equation}

which is the coordinate law of $G_B$.
Clearly, $ G_B $ is of class two. Indeed the coordinate group on $U\oplus W$ with multiplication \eqref{eq:s2-coordinate-law} satisfies the displayed relations and is generated by the basis vectors. Associativity follows from bilinearity, and the presentation collects into at most $p^{\dim U+m}$ normal words. Thus this presentation defines the coordinate group, whose derived subgroup is $W$ and whose exponent is $p$.
\end{defn}

\subsection{Schur multipliers, tensor squares and capability}\label{subsec:s2-schur}
We fix the notation for the Schur multiplier, the nonabelian tensor and exterior squares, and the epicenter. The first part concerns groups and Lie algebras; the second part concerns alternating maps and the criteria of Mazur and of Blackburn and Evens. We begin with the linear tensor and exterior squares of vector spaces.

\begin{defn}\label{def:s2-vsq}
For an $\mathbb F$-vector space $V$, let $V\otimes_{\mathbb F} V$ denote its ordinary (linear) tensor square over the field $\mathbb F$ (written $\otimes_{\mathbb F_p}$ when $\mathbb F=\mathbb F_p$), and put $\nabla(V)=\langle x\otimes_{\mathbb F} x\mid x\in V\rangle_{\mathbb F}$, so that $V\wedge V=(V\otimes_{\mathbb F} V)/\nabla(V)$.
We also write $\bigwedge^2V=V\wedge V$. Throughout, $\otimes_{\mathbb F}$ (or $\otimes_{\mathbb F_p}$) always denotes the linear tensor product over the ground field, whereas for groups and Lie algebras the unadorned symbols $\otimes$ and $\wedge$ denote the nonabelian constructions of Definitions~\ref{def:s2-gsq} and~\ref{def:s2-lsq}.
\end{defn}

We next recall the Schur multiplier for groups and Lie algebras.
\begin{defn}\label{def:s2-schur}
The Schur multiplier of a group $G$ with free presentation $F/R$ is isomorphic to the abelian factor group  $ (R \cap \gamma_2(F))/[R, F] $ (for more information, see \cite{bl,sch}). Similarly, the Schur multiplier of a Lie algebra $L$ is defined as 
\[
\mathcal{M}(L) \cong \frac{R \cap \gamma_2(F)}{[R,F]},
\]
where $F/R$ is a free presentation of $L$ (\cite[Theorems 1.12 and 3.6]{bat}; see also \cite[Section~2]{johari5}).
\end{defn}

We now recall the nonabelian tensor and exterior squares of a group.
\begin{defn}\label{def:s2-gsq}
Let $G$ be a group, and let ${}^g h = ghg^{-1}$ and $[g,h]=ghg^{-1}h^{-1}$ for all $g,h\in G$.
The nonabelian tensor product $G \otimes G$ of Brown and Loday \cite{Brown} is defined as the group generated by the symbols
$g \otimes h$ $(g,h\in G)$ subject to the relations
\[
gh \otimes k = ({}^{g}h \otimes {}^{g}k)\,(g \otimes k)
\quad \text{and} \quad
g \otimes hk = (g \otimes h)\,({}^{h}g \otimes {}^{h}k).
\]
By construction, there exists a natural epimorphism
\[
\kappa : G \otimes G \longrightarrow \gamma_2(G),
\qquad \kappa(g \otimes h) = [g,h],
\]
for all $g,h \in G$. Let $J_2(G)$ denote the kernel of $\kappa$, and let $\nabla(G)$ be the normal central subgroup of
$G \otimes G$ generated by all elements of the form $g \otimes g$, for $g \in G$.
The quotient group $(G \otimes G)/\nabla(G)$ is called the nonabelian exterior square of $G$ and is denoted by
$G \wedge G$. 
\end{defn}
Since $\kappa$ vanishes on $\nabla(G)$, it factors through the quotient and induces an epimorphism
$\kappa' : G \wedge G \longrightarrow \gamma_2(G).$
By known results, the kernel of $\kappa'$ is naturally isomorphic
to the Schur multiplier $\mathcal{M}(G)$ (see \cite{Brown}). The corresponding constructions for a Lie algebra are recalled next.

\begin{defn}\label{def:s2-lsq}
Let $L$ be a Lie algebra and let $L\otimes L$ be its nonabelian tensor square in the sense of Ellis~\cite{Ellis}.
Following \cite{Ellis}, let $\nabla(L)$ denote the submodule of $L\otimes L$ generated by $l\otimes l$ ($l\in L$). This notation agrees with that for the diagonal subgroup of the group tensor square. By construction, there exists a natural epimorphism
\[
\kappa : L \otimes L \longrightarrow \gamma_2(L),
\qquad \kappa(l \otimes l') = [l,l'],
\]
for all $l,l' \in L$. Let $J_2(L)$ denote the kernel of $\kappa$.
As in \cite{Ellis}, $\nabla(L)$ is contained in the center of $L \otimes L$, and the exterior square is
$L \wedge L = (L \otimes L)/\nabla(L).$
The exterior center is $Z^\wedge(L)=\{x\in L:x\wedge y=0\text{ for all }y\in L\}$.
\end{defn}
Ellis \cite{Ellis} proved that the Schur multiplier $\mathcal{M}(L)$ of $L$ is naturally isomorphic to the kernel of the epimorphism
\[
L \wedge L \longrightarrow \gamma_2(L), \qquad l \wedge l' \longmapsto [l,l'].
\]

The next lemma describes the exterior square, the tensor square and $J_2$
of an object of $\mathcal{EX}_p(n,m)$ as vector spaces.
\begin{lem}\label{ten}
Let $G\in\mathcal{EX}_p(n,m)$. Then the groups $G\wedge G$,
$G\otimes G$ and $J_2(G)$ are elementary abelian $p$-groups and,
as $\mathbb F_p$-vector spaces,
\[
\begin{aligned}
G\wedge G&\cong\mathcal M(G)\oplus \gamma_2(G),\\
G\otimes G&\cong\nabla(G/\gamma_2(G))\oplus(G\wedge G),\\
J_2(G)&\cong\mathcal M(G)\oplus\nabla(G/\gamma_2(G)).
\end{aligned}
\]
\end{lem}
\begin{proof}
Since $G$ has nilpotency class two, its nonabelian tensor square
$G\otimes G$ is abelian by \cite[Lemma 2.12]{HatuiKakkarYadav}.
Moreover, Moravec's theorem \cite[Theorem 2]{Moravec}, valid
for finite nilpotent groups of class at most three, gives
$\exp(G\otimes G)\mid\exp(G)=p$ (where $\exp(H)$ denotes the exponent of a finite group $H$). Hence $G\otimes G$, its subgroup $J_2(G)$, and its
quotient $G\wedge G$ are elementary abelian. The exact sequence
\[
0\longrightarrow\mathcal M(G)\longrightarrow G\wedge G
\longrightarrow \gamma_2(G)\longrightarrow0
\]
therefore splits as a sequence of $\mathbb F_p$-vector spaces.
Since $G\otimes G$ is an $\mathbb F_p$-vector space, the subspace
$\nabla(G)$ has a complement $C$, and the quotient map
$\pi:G\otimes G\to G\wedge G$ maps $C$ isomorphically onto $G\wedge G$.
The quotient $G/\gamma_2(G)$ has no element of order two, so
\cite[Proposition~2.2(iii)]{Blyth} gives
$\nabla(G)\cong\nabla(G/\gamma_2(G))$. Hence
\(G\otimes G\cong\nabla(G/\gamma_2(G))\oplus(G\wedge G)\).
The commutator map $\kappa$ equals $\kappa'\circ\pi$. It vanishes on
$\nabla(G)$ and has kernel isomorphic to $\mathcal M(G)$ on $C$. Therefore
$J_2(G)=\ker\kappa\cong\nabla(G/\gamma_2(G))\oplus\mathcal M(G)$.
\end{proof}

If $G\in\mathcal{EX}_p(n,m)$ has $d=n-m$ minimal generators, then $V=G/\gamma_2(G)\cong\mathbb F_p^d$. The diagonal subspace $\nabla(V)$ has basis $v_i\otimes_{\mathbb F_p} v_i$ and $v_i\otimes_{\mathbb F_p} v_j+v_j\otimes_{\mathbb F_p} v_i$ for $i<j$, where $(v_i)$ is a basis of $V$. Thus Lemma~\ref{ten} gives
\[
G\otimes G\cong (G\wedge G)\oplus\mathbb Z_p^{(\binom{d+1}{2})},\qquad
J_2(G)\cong\mathcal M(G)\oplus\mathbb Z_p^{(\binom{d+1}{2})},
\]
as elementary abelian $p$-groups regarded as vector spaces.

The next lemma is the Lie algebra counterpart of Lemma~\ref{ten} in class two.
\begin{lem}[{\cite[Proposition~2.9]{j1n}; see also \cite{Ellis}}]\label{les}
Let $L$ be a class two Lie algebra over $\mathbb F_p$ with
$\dim_{\mathbb F_p}(L/\gamma_2(L))=d$. Then, as
$\mathbb F_p$-vector spaces,
\[
\begin{aligned}
L\otimes L&\cong (L\wedge L)\oplus\nabla(L/\gamma_2(L)),\\
J_2(L)&\cong\mathcal M(L)\oplus\nabla(L/\gamma_2(L)),\\
\dim_{\mathbb F_p}\nabla(L/\gamma_2(L))&=\binom{d+1}{2}.
\end{aligned}
\]
\end{lem}

 \begin{defn}\label{subsp}
Let $B : U\times U\rightarrow W$ be an object of $\mathcal{ALT}.$ We define $X_B$ as the subspace of $U\otimes_{\mathbb F} W$ spanned by all elements of the form \[a \otimes_{\mathbb F} B(b, c) + b \otimes_{\mathbb F} B(c, a)+c \otimes_{\mathbb F} B(a, b),\] where $ a, b, c \in U.$ For the group case, see \cite[Section~5, p.~18]{mazur}; for the Lie algebra case, see \cite[Definition~4.1]{johari5}.
\end{defn}

We next recall the Schur multiplier of an alternating bilinear map.
\begin{defn}\label{def:s2-schur-B}
Let $B:U\times U\to W$ belong to $\mathcal{ALT}$, so that the values of $B$ span $W$. In particular, the induced linear map
\[
\xi_B:U\wedge U\longrightarrow W,\qquad u\wedge v\longmapsto B(u,v)
\]
is surjective. We write
\[
K_B=\ker\xi_B,\qquad C_B=(U\otimes_{\mathbb F} W)/X_B,
\]
where $X_B$ is specified in Definition~\ref{subsp}. We retain the definitions of the Schur multiplier and epicenter from \cite[Definitions~4.2 and~4.4]{johari5},
\[
\mathcal M(B)=K_B\oplus C_B.
\]
The epicenter $Z^*(B)$ is given by Definition~\ref{25}.
\end{defn}

\par
The tensor product and exterior square of the abelianization in the following sequence are the ordinary constructions on vector spaces over $\mathbb F_p$ of Definition~\ref{def:s2-vsq} (for elementary abelian $p$-groups, $\otimes_{\mathbb F_p}$ coincides with $\otimes_{\mathbb Z}$). The following result was established by Blackburn and Evens \cite{bl}.
\begin{thm}[{\cite[Theorem~3.1]{bl}}]\label{301j} Let $G$ be a $p$-group in $\mathcal{EX}_p.$ Then the sequence 
\begin{equation}\label{afg}
0\rightarrow X_{B_G} \rightarrow    (G/\gamma_2(G)) \otimes_{\mathbb F_p} \gamma_2(G)\overset{\beta}{\rightarrow} \mathcal{M}(G) \overset{\zeta}{\rightarrow} (G/\gamma_2(G) )\wedge (G/\gamma_2(G))\overset{\xi}{\rightarrow}  \gamma_2(G) \rightarrow 0 
\end{equation}  is exact. Moreover,  \[ X_{B_G}=\langle  z\gamma_2(G)\otimes_{\mathbb F_p}[x,y]+x\gamma_2(G)\otimes_{\mathbb F_p}[y,z]+y\gamma_2(G)\otimes_{\mathbb F_p}[z,x]|x, y, z \in G\rangle.\] 
 \end{thm}
 Here $\xi(g\gamma_2(G)\wedge h\gamma_2(G))=[g,h]$. Since $G$ has exponent $p$ and $p$ is odd, Lemma~\ref{ten} implies that $\mathcal M(G)$ is elementary abelian. The sequence therefore yields a split short exact sequence of $\mathbb F_p$-vector spaces (with no canonical splitting asserted). Using Theorem~\ref{301j}, we have
 \begin{equation}\label{eqqm}
 \mathcal{M}(G)\cong  \dfrac{(G/\gamma_2(G))\otimes_{\mathbb F_p}  \gamma_2(G)}{X_{B_G}}\oplus \ker \xi.
 \end{equation}  
Equation~\eqref{eqqm} is a noncanonical vector space isomorphism. The next remark records the analogous exact sequence and decomposition for the Schur multiplier of a class-two Lie algebra.

\begin{rem}\label{rem:lie-schur-2021}
Let $L$ be a finite-dimensional nilpotent Lie algebra of class two over $\mathbb F$ of characteristic different from two. We reproduce the sequence and maps in the notation of this paper: $L^2$ in the cited result is written as $\gamma_2(L)$. By \cite[Theorem~2.2, equation~(2.3)]{johari5}, there is an exact sequence
\[
0\longrightarrow\ker\beta\longrightarrow (L/\gamma_2(L))\otimes_{\mathbb F} \gamma_2(L)
\xrightarrow{\beta}\mathcal M(L)\xrightarrow{\zeta}\mathcal M(L/\gamma_2(L))
\xrightarrow{\xi}\gamma_2(L)\longrightarrow 0.
\]
With respect to a free presentation $0\to R\to F\xrightarrow{\pi}L\to0$, the map $\beta$ of \cite[(2.2)]{johari5} sends $(l+\gamma_2(L))\otimes_{\mathbb F} x$ to $[\widetilde l,\widetilde x]+[R,F]$, where $\pi(\widetilde l)=l$ and $\pi(\widetilde x)=x$, and $\zeta$ is induced by the quotient $L\to L/\gamma_2(L)$. By the same theorem,
\begin{align*}
\ker\beta=\big\langle &(z+\gamma_2(L))\otimes_{\mathbb F}[x,y]+(x+\gamma_2(L))\otimes_{\mathbb F}[y,z]\\
&+(y+\gamma_2(L))\otimes_{\mathbb F}[z,x]\mid x,y,z\in L\big\rangle=X_{B_L}.
\end{align*}
Since $L/\gamma_2(L)$ is abelian, $\mathcal M(L/\gamma_2(L))\cong (L/\gamma_2(L))\wedge(L/\gamma_2(L))$. Under this identification, the map $\xi$ becomes the map
\[
\begin{aligned}\xi_1:(L/\gamma_2(L))\wedge(L/\gamma_2(L))&\longrightarrow \gamma_2(L),\\ (x+\gamma_2(L))\wedge(y+\gamma_2(L))&\longmapsto[x,y].\end{aligned}
\]
Hence \cite[(2.5)]{johari5} gives the exact sequence
\begin{equation}\label{eq:lie-schur-sequence-2021}
0\longrightarrow\ker\beta\longrightarrow (L/\gamma_2(L))\otimes_{\mathbb F} \gamma_2(L)
\xrightarrow{\beta}\mathcal M(L)\xrightarrow{\zeta}
(L/\gamma_2(L))\wedge(L/\gamma_2(L))\xrightarrow{\xi_1}\gamma_2(L)\longrightarrow 0.
\end{equation}
By \cite[(2.6)]{johari5}, as $\mathbb F$-vector spaces,
\[
\mathcal M(L)\cong\frac{(L/\gamma_2(L))\otimes_{\mathbb F} \gamma_2(L)}{\ker\beta}\oplus\ker\xi_1.
\]
In particular, if $B:U\times U\to W$ is a spanning alternating bilinear map and $L_B=U\oplus W$ is its associated Lie algebra, then $\ker\beta=X_B$ and $\xi_1$ identifies with $\xi_B:\bigwedge^2 U\to W$, given by $\xi_B(u\wedge v)=B(u,v)$. Thus \cite[Proposition~4.3]{johari5} yields
\begin{equation}\label{eq:lie-schur-2021}
 \mathcal M(L_B)\cong\frac{U\otimes_{\mathbb F} W}{X_B}\oplus\ker\xi_B.
\end{equation}
The direct sum is a decomposition of vector spaces and is not asserted to be natural in $B$. The same formula holds when $W=0$, since $L_B$ is then abelian, $X_B=0$, and $\ker\xi_B=\bigwedge^2 U$.

\end{rem}

 \begin{defn}\label{25}
Let $B : U\times U\rightarrow W$ be an object of $\mathcal{ALT}.$ We define  the epicenter of $ B $ as follows:
 \[Z^* (B)=\{w\in W\mid  u\otimes_{\mathbb F} w\in X_B \ \text{for all} \ u\in U\}.\]
 Note that for a subspace $ I $ of $ W, $ we have $ I\subseteq  Z^*(B)$ if and only if $ U\otimes_{\mathbb F} I\subseteq  X_B.$ See \cite[Definition~5.6]{mazur} and \cite[Definition~4.4]{johari5}.
\end{defn}

We next recall capability and the epicenter for groups, Lie algebras, and alternating maps.
\begin{defn}\label{def:s2-capable}
A group (respectively Lie algebra) $H$ is called capable if $H\cong E/Z(E)$ for some group (respectively Lie algebra) $E$. The epicenter $Z^*(H)$ of $H$ is the intersection of the subgroups (respectively ideals) $\varphi(Z(E))$ taken over all central extensions $\varphi:E\to H$, that is, over all surjective homomorphisms $\varphi$ with $\ker\varphi\le Z(E)$ \cite{BFS}.
An alternating map is capable if its epicenter is zero.
\end{defn}

Mazur's criterion identifies the epicenter of a group with that of its associated alternating map.
\begin{prop}[{\cite[Theorem~5.5]{mazur}}]\label{50}
Let $G\in\mathcal{EX}_p$. Then
\[
Z^*(G)=\{w\in\gamma_2(G): U_G\otimes_{\mathbb F_p}\langle w\rangle\subseteq X_{B_G}\}
= Z^*(B_G),
\]
as subsets of $W_G$ and as $\mathbb F_p$-vector spaces. In particular, $G$ is capable if and only if $Z^*(B_G)=0$. The latter assertion follows from the epicenter criterion for capability \cite{BFS}.
\end{prop}

The next remark states the corresponding epicenter criterion for Lie algebras of class two.
\begin{rem}\label{rem:lie-epicenter-2021}
Let $L$ be a finite-dimensional nonabelian Lie algebra of class two
and put $U_L=L/\gamma_2(L)$ and $W_L=\gamma_2(L)$. For its associated alternating map
$B_L:U_L\times U_L\to W_L$, we have
\begin{equation}\label{eq:lie-epicenter-2021}
Z^*(L)=Z^*(B_L)
 =\{w\in W_L\mid u\otimes_{\mathbb F} w\in X_{B_L}
                      \text{ for every }u\in U_L\}.
\end{equation}
The equality is understood inside $W_L=\gamma_2(L)$.
This is the criterion of \cite[Corollary~2.4 and Proposition~4.5]{johari5},
which follows from the Lie algebra multiplier sequence in
\cite[Theorem~2.2]{johari5}. Thus the group criterion of
Proposition~\ref{50} and the Lie algebra criterion
\eqref{eq:lie-epicenter-2021} have the same expression in terms
of $B$ and $X_B$.
\end{rem}

The following remark clarifies the case $W=0$ in capability comparisons.
\begin{rem}\label{rem:s2-W0}
The capability comparisons with Lie algebras are asserted for $W\ne0$. In the extended category, the zero map on a one-dimensional space has zero epicenter as an alternating map, although its one-dimensional abelian Lie algebra realization is not $c$-capable for any $c\ge1$. Indeed, if $H/Z_c(H)$ is generated by one element, all brackets of length $c+1$ in $H$ vanish, because each entry can be taken modulo $Z_c(H)$; hence $H=Z_c(H)$. The established comparisons with the corresponding Lie algebra are recalled in Remarks~\ref{rem:lie-epicenter-2021} and~\ref{rem:lie-schur-2021}; they are not claimed as new. In what follows, we allow $W=0$ except where a nonzero derived subspace is explicitly required.
\end{rem}

The next proposition shows that isomorphisms of objects of $\mathcal{ALT}$ respect $X_B$ and the epicenter.
\begin{prop}\label{prop:epicenter-equivariance}
Let $B:U\times U\to W$ and $B':U'\times U'\to W'$ be objects of $\mathcal{ALT}$, and let $(\alpha,\beta):B\to B'$ be an isomorphism. Thus $\alpha:U\to U'$ and $\beta:W\to W'$ are linear isomorphisms with $\beta B(u,v)=B'(\alpha u,\alpha v)$. Then
\[
(\alpha\otimes_{\mathbb F}\beta)(X_B)=X_{B'},\qquad
\beta\bigl(Z^*(B)\bigr)=Z^*(B').
\]
\end{prop}
\begin{proof}
The space $X_B$ is spanned by the elements
\(u\otimes_{\mathbb F} B(v,w)+v\otimes_{\mathbb F} B(w,u)+w\otimes_{\mathbb F} B(u,v)\) with \(u,v,w\in U\).
The relation $\beta B(u,v)=B'(\alpha u,\alpha v)$
shows that $\alpha\otimes_{\mathbb F}\beta$ maps each such element to
\[
\alpha u\otimes_{\mathbb F} B'(\alpha v,\alpha w)
+\alpha v\otimes_{\mathbb F} B'(\alpha w,\alpha u)
+\alpha w\otimes_{\mathbb F} B'(\alpha u,\alpha v).
\]
As $\alpha$ is invertible, these images span $X_{B'}$.
For $z\in W$, Definition~\ref{25} gives
$z\in Z^*(B)$ if and only if $u\otimes_{\mathbb F} z\in X_B$
for every $u\in U$. Since $\alpha$ and $\beta$
are invertible, the first identity implies
that $z\in Z^*(B)$ if and only if
$\beta(z)\in Z^*(B')$. This proves the second identity.
\end{proof}

\subsection{Special \texorpdfstring{$p$}{p}-groups and generalized Heisenberg Lie algebras}\label{subsec:s2-special}
We recall special $p$-groups and generalized Heisenberg Lie algebras, their relation with nondegenerate alternating maps, and the classification of the capable ones of rank two together with the Schur multipliers of the Lie algebras in this list.

\begin{defn}\label{def:s2-special}
A finite $p$-group $G$ is called special of rank $k\ge 1$ if $Z(G)=\gamma_2(G)=\Phi(G)\cong\mathbb Z_p^{(k)}$ (note that $Z(G)=\gamma_2(G)\cong\mathbb Z_p^{(k)}$ already implies $G^p\le Z(G)$ and hence $\Phi(G)=\gamma_2(G)$), and a special group of rank one is called extraspecial. A finite-dimensional Lie algebra $H$ is called a generalized Heisenberg Lie algebra of rank $k\ge 1$ if $\gamma_2(H)=Z(H)$ and $\dim\gamma_2(H)=k$; rank one gives a Heisenberg Lie algebra \cite[Section~2]{johari5}.
We denote by $E_1$ the extraspecial $p$-group of order $p^3$ and exponent $p$, where $p$ is odd.
\end{defn}

The next paragraph relates these objects to alternating maps.
By \cite[Proposition 3.8]{mazur}, every object $G$ in $\mathcal{EX}_p$ is a direct product $H\times A$, where $A$ is elementary abelian and $H$ is a special $p$-group of exponent $p$. The corresponding alternating map is nondegenerate precisely when $G$ is special. For Lie algebras, \cite[Theorem~2.7]{johari5} says that every $L\in\mathcal N_2$ has the form $H\oplus A(k)$ with $H$ generalized Heisenberg and $Z^*(L)=Z^*(H)$, and \cite[Remark~3.8]{johari5} says that generalized Heisenberg Lie algebras of rank $m$ correspond to nondegenerate objects of rank $m$.

Throughout this paper, groups are described via presentations relative to chosen generating sets, and any relations that are trivial, specifically commutator relations of the form $[x,y]=1$, are suppressed whenever $x$ and $y$ are elements of the group.
Throughout this paper, each Lie algebra is presented by its multiplication table with respect to a fixed basis, and all trivial products of the form $[x,y]=0$ are omitted whenever $x$ and $y$ are elements of the Lie algebra.

Using \cite{h,j} and \cite[Theorem 1.4$ (c)$]{ha}, we may obtain the following lemma.
\begin{lem}\label{sp}
Let $G$ be a special $p$-group of rank two and exponent $p$, where $p$ is an odd prime. Then $G$ is capable if and only if $G$ is isomorphic to one of the following $p$-groups:
\begin{align*}
G_1=\Phi_4(15)
&=\langle a,a_1,a_2,b_1,b_2\mid [a_i,a]=b_i,\ a^p=a_i^p=b_i^p=1,\ 1\leq i\leq 2\rangle,\\
G_2=\Phi_{12}(16)
&\cong E_1\times E_1,\\
G_3=\Phi_{13}(16)
&=\langle a_i,b_j\mid [a_1,a_3]=[a_2,a_4]=b_1,\ [a_1,a_4]=b_2,\\
&\qquad a_i^p=b_j^p=1,\ 1\leq i\leq 4,\ 1\leq j\leq 2\rangle,\\
G_4=\Phi_{15}(16)
&=\langle a_i,b_j\mid [a_1,a_3]=[a_2,a_4]=b_1,\ [a_1,a_4]=b_2,\\
&\qquad [a_2,a_3]=b_2^t,\ a_i^p=b_j^p=1,\ 1\leq i\leq 4,\ 1\leq j\leq 2\rangle,\\
G_5=T
&=\langle a_i,b_j\mid [a_1,a_2]=[a_3,a_4]=b_1,\\
&\qquad [a_2,a_3]=[a_4,a_5]=b_2,\ a_i^p=b_j^p=1,\\
&\qquad 1\leq i\leq 5,\ 1\leq j\leq 2\rangle.
\end{align*}
Here $t$ is a quadratic nonresidue modulo $p$, and the labels $\Phi_4(15)$, $\Phi_{12}(16)$, $\Phi_{13}(16)$, and $\Phi_{15}(16)$ follow the isoclinism family notation of James~\cite{j}. In these presentations, $b_1$ and $b_2$ are central, and all unspecified basic commutators are trivial.
\end{lem}

By using \cite[Theorem 3.6]{jo2},  we have the following result.
\begin{lem}\label{he}
Let $L$ be a generalized Heisenberg Lie algebra of rank two over $\mathbb{F}_p$, where $p$ is an odd prime. Then $L$ is capable if and only if $L$ is isomorphic to one of the following Lie algebras:
\begin{align*}
L_{5,8} &= \langle x_i \mid [x_1,x_2]=x_4,\ [x_1,x_3]=x_5,\ 1\leq i\leq 5\rangle,\\
L_{6,22}(\varepsilon) &= \langle x_i \mid [x_1,x_2]=[x_3,x_4]=x_5,\ [x_1,x_3]=x_6,\\
&\qquad [x_2,x_4]=\varepsilon x_6,\ 1\leq i\leq 6\rangle,\qquad \varepsilon\in\{0,1,t\},\\
L_1 &= \langle x_i \mid [x_1,x_2]=x_6=[x_3,x_4],\ [x_1,x_5]=x_7=[x_2,x_3],\ 1\leq i\leq 7\rangle.
\end{align*}
Here all omitted brackets between basis elements are zero, and $t$ is a fixed quadratic nonresidue in $\mathbb{F}_p^*$. The three values $\varepsilon\in\{0,1,t\}$ represent the
zero and the two classes of nonzero elements modulo squares in $\mathbb F_p^*$.
\end{lem}
The list follows from \cite[Theorems~2.7 and~3.6]{jo2}. The classification in \cite[Theorem~3.1(I), Section~3, item (4/1), and Section~5]{CicaloDeGraafSchneider2012} identifies $L_{6,22}(\varepsilon)$ and $L_{6,22}(\nu)$ precisely when $\varepsilon=\gamma^2\nu$ for some $\gamma\in\mathbb F_p^*$. Since $p$ is odd, the squares have index two in $\mathbb F_p^*$, giving the three representatives $0,1,t$.
The next lemma records the Schur multipliers of the capable Lie algebras of Lemma~\ref{he}.
\begin{lem}[{\cite[Proposition~1.12]{j1n}}]\label{mca1}
With the notation of Lemma~\ref{he},
\[
\mathcal M(L_{5,8})\cong A(6),\qquad
\mathcal M(L_{6,22}(\varepsilon))\cong A(8),\qquad
\mathcal M(L_1)\cong A(9).
\]
\end{lem}

The next lemma gives the Schur multiplier of a noncapable generalized
Heisenberg Lie algebra of rank two.
\begin{lem}[{\cite[Proposition~2.2]{j1n}}]\label{mca}
If $H$ is a noncapable generalized Heisenberg Lie algebra of
rank two with $\dim H=n$, then
\[
\dim\mathcal M(H)\in
\left\{\frac{(n-3)(n-2)}2-2,\ \frac{(n-3)(n-2)}2\right\}.
\]
\end{lem}

\subsection{The Lazard correspondence}\label{subsec:s2-lazard}
We recall Lie rings, the BCH operations, and the categorical properties of the Lazard correspondence used in Section~\ref{sec5}.

\begin{defn}\label{def:s2-liering}
A Lie ring $L$ is an additive abelian group equipped with a (generally nonassociative)
biadditive operation $[\cdot,\cdot]$ such that $[x,x]=0$ for all $x \in L$ and the Jacobi identity holds.
\end{defn}

We next recall the Baker--Campbell--Hausdorff (BCH) formula and its inverse.
\begin{defn}\label{def:s2-bch}
Let $L$ be a Lie ring of $p$-power order and nilpotency class $c<p$.
The Baker--Campbell--Hausdorff (BCH) formula equips $L$ with a group structure, denoted by
$\mathrm{Grp}(L)$. More precisely, if $a$ and $b$ are two elements of $L$, we define
a group product $*$ on $L$ and the group commutator $[\,,\,]_{\mathrm{Grp}(L)}$ by setting
\[
a * b = \mathrm{BCH}(a,b) = z(a,b) = a + b + \frac{1}{2}[a,b] + \frac{1}{12}[a,[a,b]] + \frac{1}{12}[b,[b,a]] + \cdots,
\]
\[
[a,b]_{\mathrm{Grp}(L)} = w(a,b) = [a,b] + \frac{1}{2}[a,[a,b]] + \frac{1}{2}[b,[a,b]] + \cdots .
\]
Conversely, let $G$ be a finite $p$-group of nilpotency class $c<p$. The inverse BCH
formulas induce a Lie ring structure $\mathrm{Lie}(G)$ on $G$. Now we can define a Lie addition $+$
and a Lie bracket $[\,,\,]_{\mathrm{Lie}(G)}$ on $G$ by setting
\[
g + h = h_1(g,h) = gh[g,h]^{-\frac{1}{2}} \cdots,
\]
\[
[g,h]_{\mathrm{Lie}(G)} = h_2(g,h) = [g,h][g,[g,h]]^{-\frac{1}{2}}[h,[g,h]]^{-\frac{1}{2}} \cdots .
\]
Here the group commutator convention is $[g,h]=ghg^{-1}h^{-1}$. The omitted terms in $z$, $w$ and $h_2$ have weight at least four, and those in $h_1$ have weight at least three. Only terms of weight at most $c$ are retained; their denominators are invertible on the relevant finite $p$-groups or Lie rings. In a finite $p$-group, a fractional power with denominator prime to $p$ is interpreted using the inverse of that denominator modulo the exponent of the group. In particular, the weight-three terms are omitted when $c<3$, including the case $p=3$. For a positive integer $k$, we write $x^{*k}$ for the $k$-fold product of $x$ with itself under $*$. For more details, we refer to \cite{Cica,eick}.
\end{defn}

The following standard consequences of the Lazard correspondence record its functoriality and inverse constructions. For effective conversion of presentations and structure constants, see \cite[Section~7]{Cica}.
\begin{lem}\label{lem:functoriality-lie1}
Let $G,H$ be finite $p$-groups and $L,M$ finite Lie rings of $p$-power order, all of nilpotency class less than $p$. Every group homomorphism $f:G\to H$ induces a Lie ring homomorphism $\mathrm{Lie}(f):\mathrm{Lie}(G)\to\mathrm{Lie}(H)$ given by the same map on the underlying sets, and every Lie ring homomorphism $\psi:L\to M$ induces a group homomorphism $\mathrm{Grp}(\psi):\mathrm{Grp}(L)\to\mathrm{Grp}(M)$ given by the same map on the underlying sets. Both assignments preserve composition and identities. See \cite{Cica,eick,Lazard1954}.
\end{lem}

Moreover, the BCH and inverse BCH constructions are mutually inverse.
\begin{prop}\label{lem:bch-recovers-group}
Under the same Lazard class bound, the BCH and inverse BCH constructions satisfy
\[
\mathrm{Grp}(\mathrm{Lie}(G))=G,\qquad
\mathrm{Lie}(\mathrm{Grp}(L))=L
\]
as groups and Lie rings, respectively, on the same underlying sets. These identities are natural. See \cite{Cica,Lazard1954}; for exponent $p$, see also \cite[Fact~2.13]{DElbee2025}.
\end{prop}

\begin{lem}\label{lem:lie-ring-to-lie-algebra}
A Lie ring $L$ with $px=0$ for every $x\in L$ is naturally a Lie algebra over $\mathbb F_p$.
\end{lem}
\begin{proof}
The additive group of $L$ is an $\mathbb F_p$-vector space with scalar multiplication induced by repeated addition. Biadditivity makes its bracket $\mathbb F_p$-bilinear.
\end{proof}

The next definition records the Lie algebra homomorphism induced by a group homomorphism of class two, which is used in the equivalence of categories.
\begin{defn}\label{def:s2-full-morphism}
Let $K_1$ and $K_2$ be objects of $\mathcal{EX}_p(n,m)$ and let $\sigma:K_1\to K_2$ be a homomorphism, with $\sigma_1$ and $\sigma_2$ as in \eqref{ep}.
By  \cite[(3.4)]{johari5}, we have 
\[L_{B_{K_1}}=U_{K_1}\oplus W_{K_1}~\text{and}~ L_{B_{K_2}}=U_{K_2}\oplus W_{K_2}.\]
For each $G$, fix a linear section $s_G:U_G\to\mathrm{Lie}(G)$ of the quotient by $W_G$. The class-two inverse BCH operations are $g+h=gh[g,h]^{-1/2}$ and $[g,h]_{\mathrm{Lie}}=[g,h]$, so $W_G$ is the derived ideal and the quotient is $U_G$. For a group homomorphism $\sigma:K_1\to K_2$, define the central linear map
\[
t_\sigma(u)=\mathrm{Lie}(\sigma)(s_{K_1}(u))-s_{K_2}(\sigma_1(u))\in W_{K_2}.
\]
Define the Lie algebra homomorphism
\begin{equation}
\widetilde{\sigma}: L_{B_{K_1}} \rightarrow L_{B_{K_2}}\quad\text{given by}\quad
(u,w)\mapsto (\sigma_1(u),\sigma_2(w)+t_\sigma(u)),
\label{eq:full-morphism}
\end{equation}
where $\sigma_i$ is defined as in (\ref{ep}). The section is fixed once for each object; the difference defining $t_\sigma$ is linear and lies in the derived ideal. The same construction for a Lie algebra homomorphism $\delta:L_1\to L_2$ in $\mathcal{N}_2(n,m,p)$ uses fixed linear sections $s_L:U_L\to L$ and defines $t_\delta=\delta s_{L_1}-s_{L_2}\delta_1$.
\end{defn}

\subsection{Free alternating maps, \texorpdfstring{$c$}{c}-nilpotent multipliers, and \texorpdfstring{$c$}{c}-capability}\label{subsec:s2-free}
We define the free alternating map of a vector space, the tensor and exterior square invariants of an alternating map, and the $c$-nilpotent multipliers and $c$-epicenters that are used in Theorems~A--E.

The exterior square of a vector space gives the following free alternating map; its universal property is proved in Section~\ref{sec:alternating-invariants}.

\begin{defn}\label{alt:def:free}
For a finite-dimensional vector space $V$, define the alternating map
\[
B_V^{\mathrm{fr}}:V\times V\longrightarrow V\wedge V,
\qquad (v,v')\longmapsto v\wedge v'.
\]
\end{defn}

The quotient $C_B$ and the ordinary tensor and exterior squares of $U$ lead to the following definitions.

\begin{defn}\label{alt:def:squares}
For every $B:U\times U\to W$ in $\mathcal{ALT}$, define the following abelian Lie algebras:
\[
\mathcal T(B)=(U\otimes_{\mathbb F} U)\oplus C_B,\qquad
\mathcal E(B)=(U\wedge U)\oplus C_B.
\]
These are the tensor square and exterior square invariants of $B$. The symbols $\mathcal T(B)$ and $\mathcal E(B)$ avoid confusing these invariants with ordinary tensor or exterior products of vector spaces.
\end{defn}

The commutator map of the tensor square gives rise to an additional invariant.

\begin{defn}\label{alt:def:j2}
For $B:U\times U\to W$ in $\mathcal{ALT}$, let $b_B:U\otimes_{\mathbb F} U\to W$ be the linear map $b_B(u\otimes_{\mathbb F} v)=B(u,v)$. Define
\[
J_2(B)=\ker b_B\oplus C_B.
\]
For a morphism $f:B\to B'$ in either category, the induced maps on $J_2$ and $\mathcal M$ are the restrictions of the maps on $\mathcal T$ and $\mathcal E$, respectively, as will be defined and proved functorial in Section~\ref{subsec:proof-B} (Theorem~B(6)).
\end{defn}

We recall the $c$-nilpotent multiplier and $c$-capability before introducing their counterparts for alternating maps.
\begin{defn}\label{def:s2-cmult}
For a group or Lie algebra $H$ and $i\ge 1$, $Z_i(H)$ is the preimage of $Z(H/Z_{i-1}(H))$ under the natural quotient map.
For a subspace $P$ of a Lie algebra $F$, we write $[P,{}_0F]=P$ and $[P,{}_{i+1}F]=[[P,{}_iF],F]$. The same notation with a subspace $U\subseteq F$ in place of $F$ denotes the linear span of the corresponding left-normed brackets with entries in $U$. Recall the standard formula for a free presentation $L=F/R$,
\[
\mathcal M^{(c)}(L)=\frac{R\cap\gamma_{c+1}(F)}{[R,{}_cF]},
\]
as in \cite{JohariHigher}. A Lie algebra $L$ is $c$-capable if $L\cong H/Z_c(H)$ for some Lie algebra $H$.
The $c$-epicenter $Z_c^*(L)$ is the smallest ideal $I$ of $L$ for which $L/I$ is $c$-capable \cite{JohariHigher}; its existence and agreement with the epicenter for $c=1$ will be established in Lemma~\ref{alt:lem:epicenter} (Section~\ref{subsec:proof-D}).
For $c=1$ the displayed formula is the one in Definition~\ref{def:s2-schur}. For groups, use the same formula with a free group presentation and iterated group commutators; a group $G$ is $c$-capable if $G\cong H/Z_c(H)$ for some group $H$. The corresponding definitions for groups and Lie rings of the $c$-epicenter and the criterion based on a free presentation are recalled in Section~\ref{subsec:higher}; see also \cite{BurnsEllis1997}.
\end{defn}
The following definition uses the graded free Lie algebra on $U$.

\begin{defn}\label{alt:def:higher}
For every integer $c\geq1$ and every $B:U\times U\to W$ in $\mathcal{ALT}$, let $F=\mathfrak F(U)$ be the free Lie algebra on $U$, graded by bracket degree as $F=\bigoplus_{i\ge1}F_i$, and put $R_B=K_B+\gamma_3(F)$, identifying $F_2$ with $U\wedge U$. The ideal $R_B$ is homogeneous with respect to the bracket degree. The free presentation will be established in Section~\ref{subsec:proof-A} (Theorem~A(3)). Define
\[
\mathcal M^{(c)}(B)=
\frac{R_B\cap\gamma_{c+1}(F)}{[R_B,{}_cF]},
\qquad
D_c(B)=[K_B,{}_cU]\subseteq F_{c+2}.
\]
\end{defn}

Analogous to the epicenter of Definition~\ref{25}, we define the $c$-epicenter of an alternating map.

\begin{defn}\label{alt:def:epicenter}
For $B:U\times U\to W$ in $\mathcal{ALT}$, $c\ge1$, and $w\in W$, let $\widetilde w\in F_2$ be any preimage under $\xi_B:F_2\to W$. Define
\[
Z_c^*(B)=\{w\in W:[\widetilde w,{}_cU]\subseteq D_c(B)\}.
\]
This definition is independent of the choice of $\widetilde w$: any two choices differ by an element of $K_B$, whose brackets with $c$ entries from $U$ lie in $D_c(B)$. We call $B$ $c$-capable if $Z_c^*(B)=0$. For $c=1$, the degree-three identification in \eqref{alt:eq:degree3} (Section~\ref{subsec:proof-C}) will show that $Z_1^*(B)=Z^*(B)$.
\end{defn}

Finally, we distinguish the automorphism groups of the ordinary and enriched categories.

Write $\operatorname{GL}(V)$ for the group of invertible linear maps on $V$, and $\operatorname{GL}(d,p)=\operatorname{GL}(\mathbb F_p^d)$.
\begin{defn}\label{alt:def:aut}
For $B:U\times U\to W$ in $\mathcal{ALT}$, write
\[
\operatorname{Aut}(B)=\{(\alpha,\beta)\in\operatorname{GL}(U)\times\operatorname{GL}(W):
\beta B(u,v)=B(\alpha u,\alpha v)\text{ for all }u,v\in U\}.
\]
Its automorphism group in $\mathcal{ALT}^+$ is\[\operatorname{Aut}_{+}(B)=\{(\alpha,\beta,t):(\alpha,\beta)\in\operatorname{Aut}(B),\ t\in\operatorname{Hom}_{\mathbb F}(U,W)\}.\]
\end{defn}

\section{Invariants of alternating bilinear maps}\label{sec:alternating-invariants}
This section contains the proofs of Theorems~A--E. We first establish the universal properties and free presentations associated with alternating bilinear maps. We then use these constructions to describe tensor and exterior squares, $c$-nilpotent multipliers, $c$-epicenters, and automorphism groups. We use the definitions and notation of Section~\ref{sec2} and introduce additional notation as needed.

\subsection{Free objects and free presentations}\label{subsec:proof-A}
We begin with the universal property of the free alternating map in Definition~\ref{alt:def:free}. It supplies the free presentations used in the later computations.

\begin{proof}[Proof of Theorem A]
\medskip\noindent\textit{(1) The free alternating map.}
Given a linear map $a:V\to U$, define $b:V\wedge V\to W$ by
\[
b=\xi_B\circ(a\wedge a),\qquad b(v\wedge v')=B(a(v),a(v')).
\]
Here $a\wedge a:V\wedge V\to U\wedge U$ is the linear map induced by $a$. The universal property of the exterior square gives a well-defined linear map $b$. The pair $(a,b)$ is a morphism from $B_V^{\mathrm{fr}}$ to $B$. If $(a,b')$ is another such morphism, then $b'(v\wedge v')=B(a(v),a(v'))$ for all $v,v'\in V$. Since these exterior products span $V\wedge V$, we have $b'=b$. The correspondence is therefore bijective and commutes with compositions in both variables. With $V\mapsto B_V^{\mathrm{fr}}$ acting on a linear map $h:V'\to V$ by $(h,h\wedge h)$ in $\mathcal{ALT}$ (and $(h,h\wedge h,0)$ in $\mathcal{ALT}^+$), the morphism associated with $ah$ is $(ah,b(h\wedge h))$, and for $(\alpha,\beta):B\to B'$, the morphism associated with $\alpha a$ is $(\alpha a,\beta b)$. These are precisely the precomposition and postcomposition maps, respectively. The free object has nonzero codomain if and only if $\dim V\ge2$; for $\mathbb F=\mathbb F_p$ with $p$ odd it then belongs to $\mathcal{ALT}_p$.

For a finite set $S$, taking $V$ to be the vector space with basis $S$ gives the corresponding free object on $S$. The inclusion of zero codomains permits free objects on sets with at most one element.

\medskip\noindent\textit{(2) The free Lie realization and the enriched universal property.}
Let $\mathfrak F(V)$ be the unrestricted free Lie algebra on $V$, so that linear maps from $V$ to a Lie algebra extend uniquely to Lie homomorphisms. The Lie realization of $B_V^{\mathrm{fr}}$ is $V\oplus(V\wedge V)$ with bracket $[(v,a),(v',a')]=(0,v\wedge v')$. For a Lie algebra $H$ of class at most two and a linear map $f:V\to H$, define
\[
\widetilde f(v,a)=f(v)+f_2(a),\qquad
f_2(v_1\wedge v_2)=[f(v_1),f(v_2)].
\]
Alternation gives a well-defined linear map $f_2:V\wedge V\to H$, whose image is central. Thus $\widetilde f$ preserves brackets. Since $V$ generates $V\oplus(V\wedge V)$ as a Lie algebra, this extension is unique. Every homomorphism from $\mathfrak F(V)$ to a Lie algebra of class at most two kills $\gamma_3(\mathfrak F(V))$, so the quotient has the same universal property. Consequently $L_{B_V^{\mathrm{fr}}}$ and $\mathfrak F(V)/\gamma_3(\mathfrak F(V))$ satisfy the same universal property, and are therefore isomorphic as Lie algebras.

For the enriched category, a linear map $V\to U\oplus W$ has the form $v\mapsto(a(v),t(v))$. Part~(1) gives a unique $b=\xi_B(a\wedge a)$ with $(a,b)$ an ordinary morphism, so $(a,b,t)$ is the unique enriched morphism with these first and third entries. For $h:V'\to V$, precomposition with $(h,h\wedge h,0)$ gives $(ah,b(h\wedge h),th)$. For an enriched morphism $g=(\alpha,\beta,s):B\to B'$, postcomposition gives $(\alpha a,\beta b,s a+\beta t)$, whose first and third entries are the components of $g_L\circ(a,t)$, where $g_L(u,w)=(\alpha u,\beta w+s(u))$ is the Lie homomorphism realizing $g$ on the underlying vector space $U\oplus W$ of $L_B$. This verifies naturality in both variables.

\medskip\noindent\textit{(3) The unrestricted free presentation.}
Put $F=\mathfrak F(U)$. Apply part~(1) to the identity of $U$, giving $(\mathrm{id}_U,\xi_B):B_U^{\mathrm{fr}}\to B$. The corresponding surjective Lie homomorphism $U\oplus(U\wedge U)\to U\oplus W$ has kernel $0\oplus K_B$. By part~(2), its composition with $F\to F/\gamma_3(F)$ has kernel $K_B+\gamma_3(F)$. The isomorphism of part~(2), which preserves the generators, identifies $F_2$ with $U\wedge U$ via $[u,v]\leftrightarrow u\wedge v$. Thus $R_B=K_B+\gamma_3(F)$ is an ideal, being the kernel of the composite surjective homomorphism, and $L_B\cong F/R_B$. This proves the assertion.
\end{proof}

\begin{rem}
The free Lie algebra in Theorem~A(2) is the free object in the variety of Lie algebras of class at most two, obtained from the unrestricted free Lie algebra by factoring out $\gamma_3(\mathfrak F(V))$. An ordinary morphism of alternating bilinear maps does not record a central component of a Lie homomorphism. For example, an endomorphism of $L_B$ acting by $(u,w)\mapsto(u,w+t(u))$ induces the identity ordinary pair. Retaining $t$ gives the enriched category and the full Lie realization. Thus the ordinary and enriched categories have the distinct universal properties established in Theorem~A.
\end{rem}

\subsection{Tensor and exterior squares}\label{subsec:proof-B}
We next compare the invariants in Definitions~\ref{alt:def:squares} and~\ref{alt:def:j2} with those of the corresponding Lie algebra.

\begin{proof}[Proof of Theorem B]
\medskip\noindent\textit{(1) The tensor square.}
Write $L=L_B$, identifying $U$ and $W$ with their respective subspaces in $L$. Throughout this proof, $\otimes$ denotes the nonabelian tensor product of Lie algebras, whereas $\otimes_{\mathbb F}$ denotes the ordinary tensor product over $\mathbb F$. In addition to bilinearity, the defining relations of the nonabelian tensor square~\cite{Ellis} are
\begin{align}
[x,y]\otimes z&=x\otimes[y,z]-y\otimes[x,z],\label{alt:eq:t1}\\
x\otimes[y,z]&=[z,x]\otimes y-[y,x]\otimes z,\label{alt:eq:t2}\\
[x\otimes y,z\otimes t]&=-[y,x]\otimes[z,t].\label{alt:eq:t3}
\end{align}
For $a,b\in U$ and $w\in W\subseteq Z(L)$, equation~\eqref{alt:eq:t1} gives $B(a,b)\otimes w=0$. Since the values of $B$ span $W$, it follows that $w'\otimes w=0$ for all $w',w\in W$. Equation~\eqref{alt:eq:t3} now shows that $L\otimes L$ is abelian.

For $u,v,s\in U$, put $e_1=u\otimes B(v,s)$, $e_2=v\otimes B(s,u)$, and $e_3=s\otimes B(u,v)$. Equation~\eqref{alt:eq:t1} gives
\[
B(v,s)\otimes u=e_2+e_3,\quad
B(s,u)\otimes v=e_3+e_1,\quad
B(u,v)\otimes s=e_1+e_2.
\]
Using equation~\eqref{alt:eq:t2}, we obtain
\[
e_1=B(s,u)\otimes v-B(v,u)\otimes s=(e_3+e_1)+(e_1+e_2).
\]
Hence $e_1+e_2+e_3=0$. In particular, $B(v,s)\otimes u=-u\otimes B(v,s)$. By the spanning condition, we have established
\begin{equation}\label{alt:eq:relations}
w\otimes w'=0,\qquad w\otimes u=-u\otimes w,\qquad
u\otimes B(v,s)+v\otimes B(s,u)+s\otimes B(u,v)=0
\end{equation}
for all $u,v,s\in U$ and $w,w'\in W$.

Define $\Phi_B:L_B\otimes L_B\to\mathcal T(B)$ on the generating symbols by
\[
\Phi_B((u,w)\otimes(v,z))=\bigl(u\otimes_{\mathbb F} v,\overline{u\otimes_{\mathbb F} z-v\otimes_{\mathbb F} w}\bigr).
\]
Here and below, $\otimes$ denotes the nonabelian tensor product of $L_B$, $\otimes_{\mathbb F}$ denotes the linear tensor product over the field $\mathbb F$, and a bar denotes the class in $C_B$. Relation~\eqref{alt:eq:t3} expresses any bracket of two generating symbols as a generating symbol; consequently the symbols span $L\otimes L$ as a vector space. The defining formula is bilinear in the two arguments. To verify equation~\eqref{alt:eq:t1}, write $x=(u,w)$, $y=(v,z)$, and $x'=(s,h)$. The image of $[x,y]\otimes x'$ is $(0,-\overline{s\otimes_{\mathbb F} B(u,v)})$, and the image of $x\otimes[y,x']-y\otimes[x,x']$ is $(0,\overline{u\otimes_{\mathbb F} B(v,s)-v\otimes_{\mathbb F} B(u,s)})$. These images agree by the definition of $X_B$. Similarly, equation~\eqref{alt:eq:t2} reduces to the identity
\[
\overline{u\otimes_{\mathbb F} B(v,s)}
=\overline{v\otimes_{\mathbb F} B(u,s)-s\otimes_{\mathbb F} B(u,v)},
\]
which again holds modulo $X_B$. Both images in equation~\eqref{alt:eq:t3} are zero since $\mathcal T(B)$ is abelian. Thus $\Phi_B$ is a well-defined Lie algebra homomorphism.

Define the linear map $\Psi_B:\mathcal T(B)\to L\otimes L$ by
\[
\Psi_B(u\otimes_{\mathbb F} v,0)=(u,0)\otimes(v,0),\qquad
\Psi_B(0,\overline{u\otimes_{\mathbb F} w})=(u,0)\otimes(0,w).
\]
It is well-defined by the last relation in \eqref{alt:eq:relations}, and is a Lie algebra homomorphism since both Lie algebras are abelian. On generating elements, $\Phi_B\Psi_B=\mathrm{id}_{\mathcal T(B)}$. Conversely, equations~\eqref{alt:eq:relations} give
\[
(u,w)\otimes(v,z)=(u,0)\otimes(v,0)+(u,0)\otimes(0,z)-(v,0)\otimes(0,w)
=\Psi_B\Phi_B((u,w)\otimes(v,z)).
\]
Hence $\Phi_B$ and $\Psi_B$ are inverse isomorphisms.

\medskip\noindent\textit{(2) The exterior square.}
The diagonal ideal $\nabla(L_B)$ of $L_B\otimes L_B$ is generated by $x\otimes x$, where $x\in L_B$. Under the isomorphism of part~(1),
\[
\Phi_B((u,w)\otimes(u,w))=(u\otimes_{\mathbb F} u,0).
\]
Since $\mathcal T(B)$ is abelian, the ideal generated by these images is their linear span. Thus the image of the diagonal ideal is $\langle u\otimes_{\mathbb F} u:u\in U\rangle\oplus0$. Factoring out the diagonal ideal and its image under $\Phi_B$ gives
\[
L_B\wedge L_B
\cong
\frac{U\otimes_{\mathbb F} U}{\langle u\otimes_{\mathbb F} u:u\in U\rangle}\oplus C_B
\cong (U\wedge U)\oplus C_B,
\]
with the map
\[
\Phi_B^\wedge((u,w)\wedge(v,z))=\bigl(u\wedge v,\overline{u\otimes_{\mathbb F} z-v\otimes_{\mathbb F} w}\bigr).\]

\medskip\noindent\textit{(3)--(5) Commutator kernels and exact sequences.}
Define $\kappa_B:\mathcal T(B)\to W$ and $\kappa_B^\wedge:\mathcal E(B)\to W$ by $\kappa_B(a,c)=b_B(a)$ and $\kappa_B^\wedge(a,c)=\xi_B(a)$, respectively. In the first formula $a\in U\otimes_{\mathbb F}U$, in the second $a\in U\wedge U$, and in both $c\in C_B$. By Definitions~\ref{alt:def:j2} and~\ref{def:s2-schur-B}, their kernels are exactly $J_2(B)$ and $\mathcal M(B)$.
Under the identifications $\Phi_B$ and $\Phi_B^\wedge$ (together with $\gamma_2(L_B)=0\oplus W\cong W$), the commutator maps $L_B\otimes L_B\to\gamma_2(L_B)$ and $L_B\wedge L_B\to\gamma_2(L_B)$ send $(u,w)\otimes(v,z)$ and $(u,w)\wedge(v,z)$ to $B(u,v)$, and therefore identify with $\kappa_B$ and $\kappa_B^\wedge$. By the definitions of $J_2(L_B)$ and the standard exterior square sequence for the Schur multiplier~\cite{Ellis}, taking kernels yields the asserted isomorphisms. The second identification also recovers \cite[Proposition~4.3]{johari5}. Surjectivity of both maps follows from the spanning condition on $B$.
More explicitly, $J_2(L_B)$ and $\mathcal M(L_B)$ are the kernels of the two commutator maps (Definition~\ref{def:s2-lsq} and the exterior square sequence of Ellis~\cite{Ellis}). The isomorphisms in (3) and (4) are the restrictions of $\Phi_B$ and $\Phi_B^\wedge$ to these kernels. The inclusions of the kernels are injective, exactness in the middle follows from their definitions, and the spanning condition gives exactness at $W$. This proves both sequences in (5), with the epimorphisms explicitly given by $\kappa_B$ and $\kappa_B^\wedge$.

\medskip\noindent\textit{(6) Naturality.}
For an ordinary pair $(\alpha,\beta):B\to B'$, the relation $\beta B(u,v)=B'(\alpha u,\alpha v)$ implies $(\alpha\otimes_{\mathbb F}\beta)(X_B)\subseteq X_{B'}$, by applying $\alpha\otimes_{\mathbb F}\beta$ to each generator of $X_B$ in Definition~\ref{subsp}. Let $\overline{\alpha\otimes_{\mathbb F}\beta}:C_B\to C_{B'}$ be the induced map. Bars over tensors in the target denote classes in $C_{B'}$. Define
\[
\mathcal T(\alpha,\beta)=(\alpha\otimes_{\mathbb F}\alpha)\oplus\overline{\alpha\otimes_{\mathbb F}\beta},\qquad
\mathcal E(\alpha,\beta)=(\alpha\wedge\alpha)\oplus\overline{\alpha\otimes_{\mathbb F}\beta}.
\]
These preserve identities and composition. The Lie realization of $(\alpha,\beta)$ is the homomorphism $f_0(u,w)=(\alpha u,\beta w)$. Formula~\eqref{alt:eq:relations} and part~(1) give
\begin{align*}
\Phi_{B'}((f_0\otimes f_0)((u,w)\otimes(v,z)))
&=\bigl(\alpha u\otimes_{\mathbb F}\alpha v,
\overline{\alpha u\otimes_{\mathbb F}\beta z-\alpha v\otimes_{\mathbb F}\beta w}\bigr)\\
&=\mathcal T(\alpha,\beta)\Phi_B((u,w)\otimes(v,z)).
\end{align*}
The exterior comparison follows by factoring out the diagonal ideal.

Now let $f=(\alpha,\beta,t)$ be an enriched morphism. Its Lie realization is $f_L(u,w)=(\alpha u,\beta w+t(u))$. Define
\begin{align*}
\mathcal T(f)(u\otimes_{\mathbb F} v,0)&=
\bigl(\alpha u\otimes_{\mathbb F}\alpha v,\overline{\alpha u\otimes_{\mathbb F} t(v)-\alpha v\otimes_{\mathbb F} t(u)}\bigr),\\
\mathcal T(f)(0,\overline{u\otimes_{\mathbb F} w})&=(0,\overline{\alpha u\otimes_{\mathbb F}\beta w}).
\end{align*}
Both formulas are well-defined: the first is bilinear, and the second respects $X_B$ as above. The images under $\Phi_B$ of $(u,0)\otimes(v,0)$ and $(u,0)\otimes(0,w)$ span $\mathcal T(B)$, and since $\Phi_B$ is an isomorphism, these two families span $L_B\otimes L_B$; thus it suffices to check these two families. Direct substitution shows $\mathcal T(f)\Phi_B=\Phi_{B'}(f_L\otimes f_L)$. The assignment $f\mapsto f_L$ preserves identities and composition by Definition~\ref{alt:def:enriched}. Since $\Phi_B$ is an isomorphism and the maps on tensor squares induced by Lie homomorphisms are functorial, the assignment $f\mapsto\mathcal T(f)$ preserves identities and composition. Similarly, factoring out the diagonal ideal yields $\mathcal E(f)$, with
\begin{align*}
\mathcal E(f)(u\wedge v,0)&=
\bigl(\alpha u\wedge\alpha v,\overline{\alpha u\otimes_{\mathbb F} t(v)-\alpha v\otimes_{\mathbb F} t(u)}\bigr),\\
\mathcal E(f)(0,\overline{u\otimes_{\mathbb F} w})&=(0,\overline{\alpha u\otimes_{\mathbb F}\beta w}).
\end{align*}
The first formula is alternating, so it respects the exterior product. These assignments give the required natural isomorphisms. Finally, $\kappa_{B'}\mathcal T(f)=\beta\kappa_B$ and $\kappa_{B'}^\wedge\mathcal E(f)=\beta\kappa_B^\wedge$, as is seen on the generating tensors and exterior products. Hence the maps restrict to $J_2(B)$ and $\mathcal M(B)$, proving naturality of the kernel comparisons.
In particular, on either category we define $J_2(f)=\mathcal T(f)|_{J_2(B)}$ and $\mathcal M(f)=\mathcal E(f)|_{\mathcal M(B)}$, with targets $J_2(B')$ and $\mathcal M(B')$, respectively. These restrictions preserve identities and composition because the maps on the squares do.
\end{proof}

Taking dimensions gives the following formulas.

\begin{cor}\label{alt:cor:dimensions}
Let $B:U\times U\to W$ be an object of $\mathcal{ALT}$. If $d=\dim U$, $m=\dim W$, and $r=\dim X_B$, then
\begin{align*}
\dim\mathcal M(B)&=\binom d2-m+dm-r,\\
\dim\mathcal E(B)&=\binom d2+dm-r,\\
\dim\mathcal T(B)&=d^2+dm-r,\\
\dim J_2(B)&=d^2-m+dm-r.
\end{align*}
In addition, $J_2(B)\cong\mathcal M(B)\oplus S^2U$, where $S^2U$ denotes the symmetric square.
\end{cor}

\begin{proof}
The dimension identities follow from Theorem~B(3)--(5). Since $\operatorname{char}\mathbb F\ne2$, the ordinary tensor square splits into its alternating and symmetric parts, $U\otimes_{\mathbb F} U\cong (U\wedge U)\oplus S^2U$. The map $b_B$ is zero on the symmetric part and induces $\xi_B$ on the alternating part under the usual normalized antisymmetrization. This gives $\ker b_B\cong K_B\oplus S^2U$ and the final assertion. Indeed, $J_2(B)=\ker b_B\oplus C_B\cong K_B\oplus S^2U\oplus C_B\cong\mathcal M(B)\oplus S^2U$. The dimension formulas use $\dim K_B=\binom d2-m$ and $\dim C_B=dm-r$.
\end{proof}

In particular, writing $q:\mathcal T(B)\to\mathcal E(B)$ for the projection onto the exterior square in the first component and the identity in the second, and using the same symbol for its restriction to $J_2(B)$, we obtain a commutative diagram with exact rows
\[
\begin{array}{ccccccccc}
0&\longrightarrow&J_2(B)&\longrightarrow&\mathcal T(B)&
\xrightarrow{\kappa_B}&W&\longrightarrow&0\\
&&\downarrow q&&\downarrow q&&\Vert&&\\
0&\longrightarrow&\mathcal M(B)&\longrightarrow&\mathcal E(B)&
\xrightarrow{\kappa_B^\wedge}&W&\longrightarrow&0.
\end{array}
\]
Both maps denoted by $q$ are surjective and have kernel isomorphic to $S^2U$.
To verify the assertions, let $\rho:U\otimes_{\mathbb F} U\to U\wedge U$ be the exterior projection. Then $q=\rho\oplus\mathrm{id}_{C_B}$ and $\kappa_B^\wedge q=\kappa_B$, since $\xi_B\rho=b_B$. The map $q$ on the squares is onto; if $(a,c)\in\mathcal M(B)$, choose any lift $a_0\in U\otimes_{\mathbb F} U$ of $a$. Since $b_B(a_0)=\xi_B(a)=0$, the element $(a_0,c)$ belongs to $J_2(B)$ and maps to $(a,c)$. Finally, $\ker q=\ker\rho\oplus0\cong S^2U$, and this subspace lies in $J_2(B)$, so the kernel of the restricted map is the same.

\begin{rem}
The central component can contribute to the $C_{B'}$ summand even when the two induced linear maps are identities. In particular, the direct sums in Theorem~B(1) and Theorem~B(2) should not be interpreted as componentwise decompositions of every enriched morphism. In fact, the induced maps are block triangular; their off-diagonal component is the mixed term $\overline{\alpha u\otimes_{\mathbb F} t(v)-\alpha v\otimes_{\mathbb F} t(u)}$. They are block diagonal precisely when this component vanishes identically.
\end{rem}

As a further application of Theorem~B, the multiplier formula also gives the second cohomology of a Lie algebra of class two in terms of $B$ and $X_B$.
In particular, the vector space formula below is the dual of the multiplier formula of \cite[Proposition~4.3]{johari5}. We include a direct cohomological proof in the notation of alternating maps.

\begin{prop}\label{prop:h2-from-B}
Let $\mathbb F$ be a field of characteristic different from $2$, let $B:U\times U\to W$ be an object of $\mathcal{ALT}$ with $W\ne0$, and
let $L_B=U\oplus W$ be the associated finite-dimensional Lie algebra of class two over $\mathbb F$,
where $W=\gamma_2(L_B)$ and the values of $B$ span $W$.
Here $\mathrm H^2(L_B,\mathbb F)$ denotes Chevalley--Eilenberg cohomology
with coefficients in the trivial $L_B$-module $\mathbb F$;
it is dual to the second Chevalley--Eilenberg homology $\mathrm H_2(L_B,\mathbb F)\cong\mathcal M(L_B)$, not canonically identical to it.
For a vector space $V$, write $V^*=\operatorname{Hom}_{\mathbb F}(V,\mathbb F)$ for its dual, and identify $\bigwedge^2U$ with $U\wedge U$. With $\xi_B:\bigwedge^2U\to W$ induced by $B$ and
$X_B\subseteq U\otimes_{\mathbb F} W$ generated by
$u\otimes_{\mathbb F} B(v,w)+v\otimes_{\mathbb F} B(w,u)+w\otimes_{\mathbb F} B(u,v)$,
there is an isomorphism of vector spaces
\[
 \mathrm H^2(L_B,\mathbb F)\cong
 (\ker\xi_B)^*\oplus\bigl((U\otimes_{\mathbb F} W)/X_B\bigr)^*.
\]
Consequently, for $d=\dim_{\mathbb F} U$ and $m=\dim_{\mathbb F} W$,
\[
 \dim_{\mathbb F} \mathrm H^2(L_B,\mathbb F)=\binom d2-m+dm-\dim_{\mathbb F}X_B.
\]
The direct sum is given relative to the chosen vector space
splitting.
\end{prop}
\begin{proof}
Decompose the space of alternating $2$-cochains as
$\bigwedge^2(U^*)\oplus(U\otimes_{\mathbb F} W)^*\oplus\bigwedge^2(W^*)$.
Here we use the natural identifications $\bigwedge^2(U^*)\cong(\bigwedge^2U)^*$ and $\bigwedge^2(W^*)\cong(\bigwedge^2W)^*$, valid in finite dimension.
For a closed cochain $\omega$, the cocycle identity on
$(u,v,w)$ with $u,v\in U$ and $w\in W$ yields
$\omega(B(u,v),w)=0$. Since the values of $B$ span $W$,
the component of $\omega$ on $\bigwedge^2W$ vanishes.
On three elements of $U$, the cocycle identity says that
the component on $U\otimes_{\mathbb F} W$ annihilates $X_B$.
On any triple with at least two entries in $W$, all brackets vanish because $W$ is central, so the cocycle identity holds automatically; the component on $\bigwedge^2U$ is therefore unrestricted.
Writing $d$ for the Chevalley--Eilenberg differential in this proof, for any $1$-cochain $\lambda\in L_B^*=U^*\oplus W^*$, the $2$-coboundary $(d\lambda)(x,y)=-\lambda([x,y])$ vanishes whenever $x$ or $y$ lies in $W$, and on $U\times U$ it is determined by the restriction of $\lambda$ to $W$. Hence all $2$-coboundaries arise from the map
$\xi_B^*:W^*\to\bigwedge^2(U^*)$, which is injective
because $\xi_B$ is surjective.
Dualizing the exact sequence $0\to\ker\xi_B\to\bigwedge^2U\xrightarrow{\xi_B}W\to0$ yields
\[
0\to W^*\xrightarrow{\xi_B^*}(\bigwedge^2U)^*\to(\ker\xi_B)^*\to0.
\]
Thus $(\bigwedge^2U)^*/\operatorname{im}\xi_B^*\cong(\ker\xi_B)^*$, and the annihilator of $X_B$ in $(U\otimes_{\mathbb F} W)^*$ is naturally $((U\otimes_{\mathbb F} W)/X_B)^*$. Quotienting the space of
cocycles by these coboundaries proves the first formula;
the dimension formula follows by counting dimensions.
\end{proof}

\subsection{\texorpdfstring{$c$}{c}-nilpotent multipliers}\label{subsec:proof-C}
We now use the graded free presentation to compute $\mathcal M^{(c)}(B)$, first identifying the homogeneous components of the Hopf quotient.

\begin{proof}[Proof of Theorem C]
Use $F=\mathfrak F(U)$ and $R_B=K_B+\gamma_3(F)$ from Theorem~A(3). Since $F=\bigoplus_{i\ge1}F_i$, where $F_i$ is the homogeneous component of degree $i$, is freely generated in degree one, $\gamma_j(F)=\bigoplus_{i\ge j}F_i$. Because $\gamma_{c+1}(F)\subseteq\gamma_3(F)$ for $c\ge2$,
\[
R_B\cap\gamma_{c+1}(F)=\gamma_{c+1}(F).
\]
For every $c\ge1$, we have $[\gamma_3(F),{}_cF]=\gamma_{c+3}(F)$ by the recursive definition of the lower central series. By the definition of the lower central series,
\[
[R_B,{}_cF]=[K_B,{}_cF]+\gamma_{c+3}(F).
\]
The least possible degree of $[K_B,{}_cF]$ is $c+2$. Its component in that degree is exactly $[K_B,{}_cU]$, since $K_B$ is homogeneous of degree two and every remaining entry has degree at least one. If any of the $c$ remaining entries has degree at least two, the total bracket degree is at least $c+3$; all such terms are absorbed by $\gamma_{c+3}(F)$. Homogeneous brackets with all $c$ remaining entries of degree one give exactly $D_c(B)$. Therefore
\begin{equation}\label{alt:eq:denom}
[R_B,{}_cF]=D_c(B)+\gamma_{c+3}(F).
\end{equation}
For $c\ge2$, the quotient is therefore $F_{c+1}\oplus(F_{c+2}/D_c(B))$, since every summand of degree at least $c+3$ is killed. For every $c\ge1$, Theorem~A(3) identifies $F/R_B$ with $L_B$ as an unrestricted free presentation. The defining quotient for $\mathcal M^{(c)}(B)$ in Definition~\ref{alt:def:higher} is thus exactly the Hopf quotient for $\mathcal M^{(c)}(L_B)$ (Definition~\ref{def:s2-cmult}; see \cite{JohariHigher}).

For $c=1$, since $R_B\subseteq\gamma_2(F)$, the numerator is $R_B=K_B+\gamma_3(F)$ and \eqref{alt:eq:denom} gives $[R_B,F]=[K_B,U]+\gamma_4(F)$. Thus the quotient is isomorphic to $K_B\oplus (F_3/[K_B,U])$. The standard degree-three presentation of the free Lie algebra identifies $F_3/[K_B,U]$ with $C_B$ as follows. The map $U\otimes_{\mathbb F}(U\wedge U)\to F_3$, $u\otimes_{\mathbb F}(v\wedge s)\mapsto[u,[v,s]]$, is surjective with kernel generated by the cyclic Jacobi expressions. To prove the kernel assertion, put $J=\langle u\otimes_{\mathbb F}(v\wedge s)+v\otimes_{\mathbb F}(s\wedge u)+s\otimes_{\mathbb F}(u\wedge v):u,v,s\in U\rangle$. Jacobi implies that $J$ lies in the kernel. Consider the graded vector space
\[
P=U\oplus(U\wedge U)\oplus\bigl((U\otimes_{\mathbb F}(U\wedge U))/J\bigr).
\]
Define an alternating bracket by $[u,v]=u\wedge v$, $[u,a]=u\otimes_{\mathbb F} a+J$ and $[a,u]=-[u,a]$ for $u,v\in U$ and $a\in U\wedge U$, setting all brackets of total degree at least four to zero. On three degree-one entries, the Jacobi identity is precisely the relation defining $J$; on any other homogeneous triple all terms vanish by degree. Thus $P$ is a Lie algebra of class at most three generated by $U$. The universal property gives a surjective graded homomorphism $F/\gamma_4(F)\to P$ extending the identity on $U$. On degree three, the composite of the surjective map $(U\otimes_{\mathbb F}(U\wedge U))/J\to F_3$ induced by $u\otimes_{\mathbb F}(v\wedge s)\mapsto[u,[v,s]]$ with this homomorphism is the identity. Hence the induced map is injective as well. Since $\xi_B$ is surjective with kernel $K_B$, the map $\mathrm{id}_U\otimes_{\mathbb F}\xi_B$ has kernel $U\otimes_{\mathbb F} K_B$, and sends the cyclic Jacobi expressions onto the generators of $X_B$. The image of $U\otimes_{\mathbb F} K_B$ in $F_3$ is $[U,K_B]=[K_B,U]$. For $w\in W$, choose a lift $\widetilde w\in F_2$ with $\xi_B(\widetilde w)=w$, using the identification $F_2\cong U\wedge U$. Factoring out these subspaces yields
\begin{equation}\label{alt:eq:degree3}
C_B=(U\otimes_{\mathbb F} W)/X_B\xrightarrow{\ \cong\ }F_3/[K_B,U],\qquad
\overline{u\otimes_{\mathbb F} w}\longmapsto[u,\widetilde w]+[K_B,U].
\end{equation}
The formula is independent of the lift $\widetilde w$ because any two lifts differ by an element of $K_B$. Hence $\mathcal M^{(1)}(B)\cong\mathcal M(B)$, as claimed.
\end{proof}

We also record the direct exterior square form of the Hopf formula arising from the same free presentation, recovering the general formula for the exterior square of \cite{Ellis} directly for $L_B$.

\begin{prop}\label{alt:prop:hopf-direct}
Let $B:U\times U\to W$ be an object of $\mathcal{ALT}$, and put $F=\mathfrak F(U)$ and $R_B=K_B+\gamma_3(F)$ as in Theorem~A(3). There is an isomorphism
\[
L_B\wedge L_B\cong\frac{\gamma_2(F)}{[R_B,F]},
\]
given by $x\wedge y\mapsto[\widetilde x,\widetilde y]+[R_B,F]$, where $\widetilde x$ and $\widetilde y$ are arbitrary lifts under $F\to L_B$. In particular, the kernel of the commutator map is
\[
\mathcal M(L_B)\cong\frac{R_B\cap\gamma_2(F)}{[R_B,F]}.
\]
\end{prop}

\begin{proof}
In $F/[R_B,F]$ the image of $R_B$ is central, so the indicated commutator is independent of both lifts. Bilinearity, alternation and the Jacobi identity show that it respects the defining relations of the exterior square; the bracket relation is satisfied since $[\gamma_2(F),\gamma_2(F)]\subseteq\gamma_4(F)\subseteq[R_B,F]$. The resulting homomorphism is surjective because $\gamma_2(F)$ is spanned by commutators. By \eqref{alt:eq:denom} with $c=1$, its codomain is the direct sum
\[
F_2\oplus F_3/[K_B,U].
\]
The degree-two map is $u\wedge v\mapsto[u,v]$, and the degree-three map is $\overline{u\otimes_{\mathbb F} w}\mapsto[u,\widetilde w]+[K_B,U]$, for $\xi_B(\widetilde w)=w$. Under the exterior square isomorphism of Theorem~B(2), these are precisely the two isomorphisms $U\wedge U\cong F_2$ and $C_B\cong F_3/[K_B,U]$ established in part~(2) of Theorem~A and in \eqref{alt:eq:degree3}. Hence the homomorphism is injective. The commutator map corresponds to the restriction of $F/[R_B,F]\to F/R_B$ to its derived subalgebra. Taking its kernel gives the stated formula.
\end{proof}

The next remark clarifies the role of unrestricted free presentations and their finite-dimensional truncations.
\begin{rem}
Theorem~A(2) identifies the free alternating map with the free Lie algebra in the class-two variety. The Hopf formula for the Schur multiplier uses a free presentation in the unrestricted category of Lie algebras, so one cannot replace $F$ by $F/\gamma_3(F)$ without accounting for the lost relations. Theorem~A(3) supplies the unrestricted presentation and Theorem~C computes its denominator. Equivalently, \eqref{alt:eq:denom} shows that one may carry out the computation in the finite-dimensional free nilpotent Lie algebra
\[
F^{[c+2]}=F/\gamma_{c+3}(F).
\]
If $\overline R_B$ denotes the image of $R_B$ there, projection induces an isomorphism
\[
\frac{R_B\cap\gamma_{c+1}(F)}{[R_B,{}_cF]}
\cong
\frac{\overline R_B\cap\gamma_{c+1}(F^{[c+2]})}
{[\overline R_B,{}_cF^{[c+2]}]}.
\]
Indeed, the kernel $\gamma_{c+3}(F)$ is contained in the denominator and the two numerator terms are the corresponding images under projection. This proves that the truncation does not change the multiplier.
\end{rem}

The Witt formula now gives the dimension of the multiplier.

\begin{cor}\label{alt:cor:higher-dim}
Let $B:U\times U\to W$ be an object of $\mathcal{ALT}$. For $c\ge2$ and $d=\dim U$, put
\[
w_j(d)=\frac1j\sum_{e\mid j}\mu(e)d^{j/e},
\]
where $\mu$ is the M\"obius function. Then
\[
\dim\mathcal M^{(c)}(B)=w_{c+1}(d)+w_{c+2}(d)-\dim D_c(B).
\]
In particular,
\[
\dim\mathcal M^{(2)}(B)=
\frac{d^3-d}{3}+\frac{d^4-d^2}{4}
-\dim[[K_B,U],U].
\]
\end{cor}

\begin{proof}
Apply the Witt dimension formula $\dim F_j=w_j(d)$ to Theorem~C. The values for $j=3,4$ give the displayed special case.
\end{proof}

\subsection{\texorpdfstring{$c$}{c}-epicenters and \texorpdfstring{$c$}{c}-capability}\label{subsec:proof-D}
We next turn to the $c$-epicenter introduced in Definition~\ref{alt:def:epicenter} and obtain a criterion for $c$-capability.

We first recall the characterization of the $c$-epicenter via a free $c$-central extension.

\begin{lem}\label{alt:lem:epicenter}
Let $c\ge1$, let $X=F/R$ be a free presentation of a Lie algebra $X$, and let $\pi:Q=F/[R,{}_cF]\to X$ be the induced projection. Then
\[
Z_c^*(X)=\pi(Z_c(Q)).
\]
Consequently, $X$ is $c$-capable if and only if $\pi(Z_c(Q))=0$.
\end{lem}

\begin{proof}
The kernel of $\pi$ is contained in $Z_c(Q)$. Hence $X/\pi(Z_c(Q))\cong Q/Z_c(Q)$ is $c$-capable. To prove minimality, let $I$ be an ideal of $X$ such that $X/I\cong H/Z_c(H)$ for some Lie algebra $H$. Lift the free generators of $F$ to $H$ along the composite epimorphism $F\to X\to X/I\cong H/Z_c(H)$. The resulting map $F\to H$ has the image of $R$ in $Z_c(H)$, so it induces a map $\bar\varphi:Q\to H$. Its image $A=\bar\varphi(Q)$ satisfies $H=A+Z_c(H)$. An iterated bracket of length $c+1$ is unchanged if any of its entries is changed by an element of $Z_c(H)$. For a left-normed bracket, this follows from the usual inclusion $[\gamma_i(H),Z_j(H)]\subseteq Z_{j-i}(H)$ with $Z_s(H)=0$ for $s\le0$. Indeed, if an entry in position $i\ge2$ lies in $Z_c(H)$, the preceding bracket lies in $\gamma_{i-1}(H)$, so the bracket through position $i$ lies in $Z_{c-i+1}(H)$ and the remaining $c+1-i$ brackets give zero. If the first entry lies in $Z_c(H)$, the subsequent $c$ brackets give zero directly. Therefore, for $q\in Z_c(Q)$ and arbitrary $h_1,\dots,h_c\in H$, writing each $h_r=\bar\varphi(q_r)+z_r$ with $q_r\in Q$ and $z_r\in Z_c(H)$ yields $[\bar\varphi(q),h_1,\dots,h_c]=\bar\varphi([q,q_1,\dots,q_c])=0$. Hence $\bar\varphi$ sends $Z_c(Q)$ into $Z_c(H)$, and $\pi(Z_c(Q))\subseteq I$. It follows that $\pi(Z_c(Q))$ is the smallest ideal of $X$ with $c$-capable quotient, which is the definition of $Z_c^*(X)$ in \cite{JohariHigher}. The last assertion is immediate. For $c=1$, this also agrees with Definition~\ref{def:s2-capable}: $Q\to X$ is a central extension, and for every central extension $E\to X$ the free lift $Q\to E$ sends $Z(Q)$ into $Z(E)$ by the same argument. Thus $\pi(Z(Q))$ is precisely the intersection of the images of these centers.
\end{proof}

The inclusion $Z_c^*(L_B)\subseteq\gamma_2(L_B)$ for nonabelian Lie algebras of class two also follows from \cite[Proposition~4.2]{JohariHigher}. The following proof obtains this inclusion directly from the graded free presentation and gives the explicit criterion on $B$.

\begin{proof}[Proof of Theorem D]
\medskip\noindent\textit{(1) The epicenter comparison and capability criterion.}
Let $Q_B=F/[R_B,{}_cF]$ and $\pi_B:Q_B\to L_B$ be the induced projection. Lemma~\ref{alt:lem:epicenter} shows that $Z_c^*(L_B)=\pi_B(Z_c(Q_B))$. By \eqref{alt:eq:denom},
\[
Q_B=F/(D_c(B)+\gamma_{c+3}(F)).
\]
Since $D_c(B)+\gamma_{c+3}(F)$ is a homogeneous ideal concentrated in degrees at least $c+2$, the quotient $Q_B$ inherits the grading of $F$, and an element of $Q_B$ maps into $0\oplus W$ under $\pi_B$ if and only if its component of degree one vanishes. Suppose $q\in Z_c(Q_B)$ has nonzero homogeneous component of degree one $u$. Since $W\ne0$, we have $\dim U\ge2$. Choose $v\in U$ independent of $u$. The degree-$c+1$ component of $[q,v,\ldots,v]$ is $[u,v,\ldots,v]$ with $c$ copies of $v$. This is nonzero in the free Lie algebra: in its embedding in the tensor algebra, the coefficient of the word $uv^c$ in the tensor algebra is one after extending $u,v$ to a basis. It remains nonzero in $Q_B$, since the defining relations have degrees at least $c+2$. This contradicts $q\in Z_c(Q_B)$. Consequently, $\pi_B(Z_c(Q_B))\subseteq0\oplus W$.

For $w\in W$, let $\widetilde w\in F_2$ be a chosen preimage. All preimages of $(0,w)$ in $Q_B$ differ from the image of $\widetilde w$ by elements of $\ker\pi_B\subseteq Z_c(Q_B)$. Thus $(0,w)$ belongs to $\pi_B(Z_c(Q_B))$ if and only if the image of $\widetilde w$ is in $Z_c(Q_B)$. It suffices to test its brackets against $c$ entries in $U$: replacing any entry by a homogeneous element of degree at least two gives a bracket of degree at least $c+3$, which is zero in $Q_B$. Since the remaining brackets are of degree $c+2$, they vanish in $Q_B$ precisely when they belong to $D_c(B)$. Therefore
\[
\pi_B(Z_c(Q_B))=0\oplus
\{w\in W:[\widetilde w,{}_cU]\subseteq D_c(B)\}
=0\oplus Z_c^*(B).
\]
This agrees with Definition~\ref{alt:def:epicenter} and proves part~(1), including the capability equivalence.

\medskip\noindent\textit{(2) The linear criterion.}
Consider the linear map $\Theta_c$ given in part~(2). If $\widetilde w$ is changed by $k\in K_B$, the value changes by $[k,u_1,\ldots,u_c]\in D_c(B)$, so it is independent of the lift. A linear section of $\xi_B$ can be chosen, showing linearity in $w$, and multilinearity in the $c$ remaining entries gives the induced map on $U^{\otimes c}$. Its kernel consists exactly of the elements satisfying the defining condition of $Z_c^*(B)$. Thus $Z_c^*(B)=\ker\Theta_c$, which vanishes if and only if $\Theta_c$ is injective.
\end{proof}

The next remark recovers the epicenter criterion from Theorem~B(2).
\begin{rem}
The criterion for $Z^*(B)$ was established in \cite[Proposition~4.5 and Corollary~4.6]{johari5}. It can also be recovered directly using Theorem~B(2). Assume $W\ne0$. We use the exterior center from Definition~\ref{def:s2-lsq}. An element $(u,w)\in L_B$ belongs to the exterior center if and only if
\[
u\wedge v=0,\qquad u\otimes_{\mathbb F} z-v\otimes_{\mathbb F} w\in X_B
\quad\text{for all }v\in U,\ z\in W.
\]
Since $W\ne0$ implies $\dim U\ge2$, the first condition forces $u=0$. The second then says $w\in Z^*(B)$. Thus $Z^\wedge(L_B)=0\oplus Z^*(B)$, recovering the known epicenter and capability comparison. By \eqref{alt:eq:degree3}, $Z_1^*(B)=Z^*(B)$; hence Theorem~D(1) also identifies this exterior center with $Z^*(L_B)$.
\end{rem}

\begin{rem}
The proofs of the tensor and exterior square comparisons, the free object constructions, and the $c$-nilpotent multiplier and $c$-epicenter formulas do not use division by two. With the standard convention for alternating brackets, these particular arguments also apply in characteristic two: the relations of the squares use only bilinearity, alternation and the Jacobi identity; the free graded constructions and the argument based on the nonzero coefficient do not divide by any field element. We make no assertion in characteristic two about the group applications. The symmetric square direct sum in Corollary~\ref{alt:cor:dimensions} and its use as a splitting require characteristic different from two, which is the standing assumption here.
\end{rem}

The following example illustrates the formulas for the invariants and the $c$-capability criterion on the free alternating map of dimension two.

\begin{example}\label{alt:ex:free2}
Let $U=\langle x,y\rangle$ and $W=\langle w\rangle$, with $B(x,y)=w$. Then $L_B\cong H(1)$, the three-dimensional Heisenberg Lie algebra. The map $\xi_B$ is an isomorphism, so $K_B=0$. Since the cyclic expression defining $X_B$ is alternating in three entries of the two-dimensional space $U$, we have $X_B=0$. Consequently,
\[
\dim\mathcal M(B)=2,\quad
\dim\mathcal E(B)=3,\quad
\dim\mathcal T(B)=6,\quad
\dim J_2(B)=5.
\]
For $c\ge2$, Theorem~C gives
\[
\mathcal M^{(c)}(B)\cong F_{c+1}\oplus F_{c+2},
\]
where $F=\mathfrak F(U)$. In particular, Corollary~\ref{alt:cor:higher-dim} gives $\dim\mathcal M^{(2)}(B)=w_3(2)+w_4(2)=2+3=5$.
For every $c\ge1$, the element $\Theta_c(w)(y^{\otimes c})$ (where $y^{\otimes c}=y\otimes_{\mathbb F}\cdots\otimes_{\mathbb F} y\in U^{\otimes c}$) is the image of $[x,y,\ldots,y]$ with $c+1$ copies of $y$. This bracket is nonzero, since its expansion in the free associative algebra contains the word $xy^{c+1}$ with coefficient one. As $D_c(B)=0$, the map $\Theta_c$ is injective on the one-dimensional space $W$. Thus $B$ and its Lie realization $L_B\cong H(1)$ are $c$-capable for every $c\ge1$.
\end{example}

\subsection{Automorphism groups}\label{subsec:v28-aut}
We compare the automorphism groups in Definition~\ref{alt:def:aut} with that of the Lie realization.

\begin{proof}[Proof of Theorem E]
For every $(\alpha,\beta,t)\in\operatorname{Aut}_{+}(B)$, define
\[
\varphi_{\alpha,\beta,t}(u,w)=(\alpha(u),\beta(w)+t(u)).
\]
Then
\begin{align*}
[\varphi_{\alpha,\beta,t}(u,w),\varphi_{\alpha,\beta,t}(v,z)]
&=(0,B(\alpha u,\alpha v))\\
&=(0,\beta B(u,v))\\
&=\varphi_{\alpha,\beta,t}([(u,w),(v,z)]).
\end{align*}
Since $\alpha$ and $\beta$ are invertible (as $(\alpha,\beta,t)$ is invertible in $\mathcal{ALT}^+$), $\varphi_{\alpha,\beta,t}$ is a Lie algebra automorphism. Conversely, every Lie algebra automorphism $\varphi$ of $L_B$ (together with $\varphi^{-1}$) preserves its derived subalgebra $0\oplus W$. Consequently $\varphi$ has the displayed block form relative to $L_B=U\oplus W$ for unique linear maps $\alpha$, $\beta$, and $t$, where the restriction $\beta$ to $W$ and the induced map $\alpha$ on $L_B/(0\oplus W)\cong U$ are invertible. Bracket preservation implies $\beta B=B(\alpha\times\alpha)$. The composition of these block maps is precisely the composition of enriched triples. Thus the assignment is a group isomorphism
\[
\operatorname{Aut}_{+}(B)\cong\operatorname{Aut}(L_B).
\]

The homomorphism
\[
\pi:\operatorname{Aut}_{+}(B)\longrightarrow\operatorname{Aut}(B),
\qquad (\alpha,\beta,t)\longmapsto(\alpha,\beta)
\]
is surjective and its kernel consists of the triples $(\mathrm{id}_U,\mathrm{id}_W,t)$, with $t\in\operatorname{Hom}_{\mathbb F}(U,W)$. Composition on this kernel is addition of the central linear components. The map
\[
s:\operatorname{Aut}(B)\to\operatorname{Aut}_{+}(B),
\qquad s(\alpha,\beta)=(\alpha,\beta,0)
\]
is a homomorphic section of $\pi$. Hence the sequence in Theorem~E is split exact and the semidirect product follows. Conjugation by $s(\alpha,\beta)$ sends $(\mathrm{id}_U,\mathrm{id}_W,t)$ to $(\mathrm{id}_U,\mathrm{id}_W,\beta t\alpha^{-1})$, giving the stated action.
\end{proof}

\section{Equivalence of categories and its consequences}\label{sec3}
In this section, we establish the categorical equivalences, compare the corresponding automorphism groups, and describe the correspondence between special $p$-groups and generalized Heisenberg Lie algebras. Throughout this section, $p$ is an odd prime and $n>m\ge1$ are integers with $m\le\binom{n-m}{2}$.

\subsection{Equivalence of categories} The equivalences in this subsection involve the enriched category $\mathcal{ALT}_p^+$ rather than the ordinary category $\mathcal{ALT}_p$ with pairs as morphisms.
The construction associating an alternating bilinear map with a group is the case $P(G)=\gamma_2(G)$ of the correspondence recalled in \cite[Section~3.1, Definition~3.1]{DElbee2025}, following Baudisch. For the Lie algebra construction, see \cite[Theorems~3.4 and~3.6]{johari5}. In proving Theorem~F below, we retain the central component of arbitrary homomorphisms in addition to the two induced linear maps. The use of enriched morphisms is consistent with the block description of the Lie realization in the proof of Theorem~E (Subsection~\ref{subsec:v28-aut}); here we verify the equivalences for all homomorphisms of the categories with fixed parameters $n$ and $m$.
We prove Theorem~F in two steps. In Step~1, we show that $\mathcal{EX}_p(n,m)$ and $\mathcal{ALT}_p^+(n-m,m)$ are equivalent.
In Step~2, we show that $\mathcal{ALT}_p^+(n-m,m)$ and $\mathcal{N}_2(n,m,p)$ are equivalent.
Hence $\mathcal{EX}_p(n,m)$ and $\mathcal{N}_2(n,m,p)$ are equivalent.
We denote by $d(G)$ the minimum number of generators of $G$.

\begin{proof}[Proof of Theorem F]
\textbf{Step 1} ($\mathcal{EX}_p(n,m)\simeq\mathcal{ALT}_p^+(n-m,m)$). For every object $G$ of $\mathcal{EX}_p(n,m)$, the associated alternating map $B_G$ has rank $m$ and domain dimension $n-m$ and belongs to $\mathcal{ALT}_p^+(n-m,m)$. Let $\sigma:K_1\rightarrow K_2$ be a morphism in $\mathcal{EX}_p (n,m).$ 
Since $B_{K_1}$ and $B_{K_2}$ are two objects in the category $ \mathcal{ALT}_p^+(n-m,m),$ it follows that 
$(\sigma_1,\sigma_2,t_\sigma)$ is a morphism in $ \mathcal{ALT}_p^+(n-m,m).$ Indeed, $\sigma$ preserves commutators, so $\sigma_2 B_{K_1}=B_{K_2}(\sigma_1\times\sigma_1)$, where $\sigma_1\times\sigma_1$ acts on the product of the two domain spaces, and $t_\sigma$ is linear by Definition~\ref{def:s2-full-morphism}. 
Define   the  functor $\mathfrak{B}_p $   from the category $\mathcal{EX}_p (n,m)$ to the category $\mathcal{ALT}_p^+(n-m,m)$  by
\begin{align*}
&G\longmapsto B_G~\qquad\quad\qquad\text{for each object}~G ~\text{in}~\mathcal{EX}_p(n,m), \\
&\sigma\longmapsto  (\sigma_1, \sigma_2,t_\sigma)\qquad\qquad \text{for each morphism}~\sigma :K_1 \rightarrow K_2 ~\text{in}~\mathcal{EX}_p (n,m),
  \end{align*}
  where the triple $  (\sigma_1, \sigma_2,t_\sigma) $ is defined by \eqref{ep} and Definition~\ref{def:s2-full-morphism} (see also \eqref{eq:full-morphism}) and the map
  $ B_G $ is defined as in \eqref{e11}. 
  To establish Step~1, we show that the following statements hold:
\begin{itemize}
 \item [$(1)$] The functor $ \mathfrak{B}_p $  is  an equivalence between the categories $\mathcal{ALT}_p^+ (n-m,m)$ and $\mathcal{EX}_p (n,m)$.
\item [$(2)$]   A morphism $\delta : H\rightarrow K$ is an isomorphism in $\mathcal{EX}_p (n,m)$ if and only if $\mathfrak{B}_p
(\delta)$ is an isomorphism in $\mathcal{ALT}_p^+ (n-m,m)$.
\end{itemize}

Proof of (1). To prove that the functor $ \mathfrak{B}_p$  is  an equivalence of categories, it is sufficient to show that the following properties hold:
\begin{itemize}
\item [$(i)$] The functor $ \mathfrak{B}_p $ is full.
 \item [$(ii)$]The functor $ \mathfrak{B}_p$ is essentially surjective.
\item [$(iii)$]The functor $ \mathfrak{B}_p$ is faithful.
\end{itemize}
Fullness and essential surjectivity for pairs follow from \cite[Proposition 5.2$(i)$ and $(ii)$]{mazur}. For the enriched functor, let $K_1,K_2$ be two objects, with $U_i=K_i/\gamma_2(K_i)$ and $W_i=\gamma_2(K_i)$ of dimensions $n-m$ and $m$. The chosen sections give coordinates $s_{K_i}(u)+w$ in $\mathrm{Lie}(K_i)$; in these coordinates the group multiplication is $(u,w)*(v,z)=(u+v,w+z+\tfrac12B_{K_i}(u,v))$. Hence every compatible triple $(\alpha,\beta,t)$ defines a group homomorphism by $(u,w)\mapsto(\alpha(u),\beta(w)+t(u))$, proving $(i)$. The objects have not changed, so $(ii)$ follows as before.

For completeness, write $d=n-m$ and $B_i=B_{K_i}$ for $i=1,2$. The coordinate map $\kappa_i:U_i\oplus W_i\to K_i$ is $\kappa_i(u,w)=s_{K_i}(u)+w$, where addition is taken in $\mathrm{Lie}(K_i)$ (not to be confused with the tensor commutator map of Section~\ref{sec2}; on underlying sets, $\kappa_i$ coincides with the isomorphism $\theta_{K_i}$ introduced below). It is a bijection, because $s_{K_i}$ is a linear section and $W_i$ is the kernel of the quotient map. The BCH formula for groups of class two gives the stated multiplication in these coordinates.

For the fixed objects $K_1$ and $K_2$, the functor $\mathfrak{B}_p$ induces the following map, denoted by $\mathfrak{B}_2$:
\begin{align*}
\mathfrak{B}_2:\operatorname{Hom}_{\mathcal{EX}_p(n,m)}(K_1,K_2)
&\longrightarrow \operatorname{Hom}_{\mathcal{ALT}_p^+(n-m,m)}(B_1,B_2),\\
\sigma&\longmapsto(\sigma_1,\sigma_2,t_\sigma).
\end{align*}
To prove fullness and faithfulness, we show that this map is surjective and injective, respectively. Notice that $\mathfrak{B}_2$ retains the central component, which is essential for injectivity.

To verify $(i)$ explicitly, let $(\alpha,\beta,t):B_1\to B_2$ be an arbitrary morphism, so that $\beta B_1(u,v)=B_2(\alpha(u),\alpha(v))$. Set $f(u,w)=(\alpha(u),\beta(w)+t(u))$. For $(u,w),(v,z)\in U_1\oplus W_1$, we have
\begin{align*}
f((u,w)*(v,z))
 &=\bigl(\alpha(u+v),\beta(w+z)+\tfrac12\beta B_1(u,v)+t(u+v)\bigr)\\
 &=\bigl(\alpha(u)+\alpha(v),\beta(w)+t(u)+\beta(z)+t(v)
       +\tfrac12 B_2(\alpha(u),\alpha(v))\bigr)\\
 &=f(u,w)*f(v,z).
\end{align*}
Thus $\sigma=\kappa_2\circ f\circ\kappa_1^{-1}$ is a group homomorphism. Its induced maps on the quotient and on the derived subgroup are $\alpha$ and $\beta$, respectively, and the definition of the central component gives $t_\sigma=t$. Consequently $\mathfrak{B}_p(\sigma)=(\alpha,\beta,t)$.

For $(ii)$, take any object $B:U\times U\to W$ in $\mathcal{ALT}_p^+(n-m,m)$. The coordinate group $G_B$ constructed in Section~\ref{sec2} has order $p^{d+m}=p^n$, exponent $p$, and derived subgroup $\{0\}\oplus W$, because the commutators are $(0,B(u,v))$ and their values span $W$. Its quotient by the derived subgroup identifies with $U$. Under these identifications, $B_{G_B}$ is precisely $B$. Hence $\mathfrak{B}_p(G_B)$ is isomorphic to $B$ (with zero central component), establishing essential surjectivity.

For $(iii)$, suppose $\mathfrak{B}_p(\theta)=\mathfrak{B}_p(\xi)$ for two homomorphisms $K_1\to K_2$. Let $x_i=s_{K_1}(u_i)$ for a basis $(u_i)_{i=1}^{n-m}$ of $U_1$. Since $K_1$ is a finite $p$-group of exponent $p$, its Frattini subgroup is
\[
\Phi(K_1)=K_1^p\gamma_2(K_1)=\gamma_2(K_1).
\]
By the Burnside basis theorem, the images of the $x_i$ form a basis of $K_1/\Phi(K_1)$, so the $x_i$ form a minimal generating set of $K_1$. In particular,
\[
d(K_1)=\dim_{\mathbb F_p}(K_1/\gamma_2(K_1))=n-m=d.
\]
Thus agreement on these generators already implies agreement on the whole group. We also verify this directly using the normal words below. Then $\theta(x_i)$ and $\xi(x_i)$ have the same quotient coordinate and the same central coordinate $t_\theta(u_i)=t_\xi(u_i)$; hence they are equal. More explicitly, put $y_i=\theta(x_i)$ and $z_i=\xi(x_i)$. Since $\theta_1=\xi_1$, there exists $w_i\in W_2$ such that $y_i=z_iw_i$. As $W_2$ is central, multiplication by $w_i$ is addition by $w_i$ in $\mathrm{Lie}(K_2)$. Therefore $w_i=t_\theta(u_i)-t_\xi(u_i)=0$ in $W_2$ (the identity in $K_2$), and $y_i=z_i$. Also $\theta(w)=\xi(w)$ for $w\in W_1$ by equality of the second components. Every element is uniquely expressible as $wx_1^{r_1}\cdots x_{n-m}^{r_{n-m}}$ with $0\leq r_i<p$ and $w\in W_1$, so $\theta=\xi$. In fact, writing $k=wx_1^{r_1}\cdots x_d^{r_d}$, the uniqueness of the normal word follows by first passing to $U_1$ to determine the $r_i$, and then determining $w$. Hence
\[
\theta(k)=\theta(w)y_1^{r_1}\cdots y_d^{r_d}
=\xi(w)z_1^{r_1}\cdots z_d^{r_d}=\xi(k).
\]
This proves faithfulness.

Finally, we verify that $\mathfrak{B}_p$ preserves composition and identities. For composable homomorphisms $\sigma:K_1\to K_2$ and $\rho:K_2\to K_3$, since $\mathrm{Lie}(\rho)$ is linear by Lemma~\ref{lem:functoriality-lie1} and restricts to $\rho_2$ on $W_{K_2}$, Definition~\ref{def:s2-full-morphism} gives
\[
t_{\rho\circ\sigma}(u)=\mathrm{Lie}(\rho)\bigl(s_{K_2}(\sigma_1(u))+t_\sigma(u)\bigr)-s_{K_3}(\rho_1\sigma_1(u))
=t_\rho(\sigma_1(u))+\rho_2(t_\sigma(u)),
\]
so the central component of the composition is
\[
t_{\rho\circ\sigma}=t_\rho\sigma_1+\rho_2t_\sigma,
\]
while the first two coordinates are $\rho_1\sigma_1$ and $\rho_2\sigma_2$. This is exactly the composition law of $\mathcal{ALT}_p^+$, and the identity has triple $(\mathrm{id}_U,\mathrm{id}_W,0)$.

Proof of (2). This follows from \cite[Proposition 5.2$(iii)$]{mazur} for pairs; a triple is invertible precisely when its first two components are invertible, by its triangular coordinate formula. If $(\alpha,\beta,t)$ is such a triple, its inverse is $(\alpha^{-1},\beta^{-1},-\beta^{-1}t\alpha^{-1})$, which is again compatible with the alternating maps. The corresponding coordinate homomorphism is therefore invertible. Conversely, an isomorphism of groups induces isomorphisms on both the derived subgroup and the quotient, since its inverse induces their inverses. This proves $(2)$.

\medskip
\textbf{Step 2} ($\mathcal{ALT}_p^+(n-m,m)\simeq\mathcal{N}_2(n,m,p)$). Let $L$ be an object of $\mathcal{N}_2(n,m,p)$. Then $\dim U_L=n-m$ and $\dim W_L=m$, so $B_L$ in \eqref{3.2} is an object of $\mathcal{ALT}_p^+(n-m,m)$. A homomorphism $\delta:H_1\to H_2$ in $\mathcal{N}_2(n,m,p)$ gives the morphism $(\delta_1,\delta_2,t_\delta)$ from $B_{H_1}$ to $B_{H_2}$ defined using the fixed linear sections in Section~\ref{sec2}. This defines a functor $\mathfrak{A}:\mathcal{N}_2(n,m,p)\to\mathcal{ALT}_p^+(n-m,m)$. If $B:U\times U\to W$ is an object of $\mathcal{ALT}_p^+(n-m,m)$, then $L_B=U\oplus W$ in \eqref{e34} is an object of $\mathcal{N}_2(n,m,p)$ and $B_{L_B}\cong B$, so $\mathfrak{A}$ is essentially surjective. The remaining properties, namely that $\mathfrak{A}$ is full and faithful and that a morphism $\delta$ is an isomorphism if and only if $\mathfrak{A}(\delta)$ is an isomorphism, are proved in the same way as in Step~1, using the bracket $[(u,w),(v,z)]=(0,B_L(u,v))$ in place of the group product. To make this argument explicit, choose the fixed sections $s_{H_i}:U_{H_i}\to H_i$ and use the Lie algebra isomorphisms $\lambda_i:L_{B_{H_i}}\to H_i$, $\lambda_i(u,w)=s_{H_i}(u)+w$. Given a compatible triple $(\alpha,\beta,t)$, the map $f(u,w)=(\alpha(u),\beta(w)+t(u))$ is linear and satisfies
\begin{align*}
f([(u,w),(v,z)])&=(0,\beta B_{H_1}(u,v))\\
&=(0,B_{H_2}(\alpha(u),\alpha(v)))\\
&=[f(u,w),f(v,z)].
\end{align*}
Thus $\lambda_2\circ f\circ\lambda_1^{-1}$ is a Lie algebra homomorphism inducing exactly the prescribed triple, which proves fullness. Conversely, every Lie algebra homomorphism $\delta$ has this coordinate form with $(\alpha,\beta,t)=(\delta_1,\delta_2,t_\delta)$, so equality of triples implies equality of homomorphisms, proving faithfulness. The composition and inverse formulas are the same as in Step~1. This verifies all the remaining claims without relying on an equivalence with the ordinary pair category. For the underlying pair construction for Lie algebras, see \cite[Theorem~3.4(1), parts (i) and (iii)]{johari5} and \cite[Theorem~3.4(2) and Theorem~3.6(2)]{johari5}, and, for the corresponding object constructions, see \cite[Theorem~3.6 and Corollary~3.7]{johari5}.

\medskip
For clarity, the equivalence in Step~2 can also be realized in the opposite direction by the functor $F:\mathcal{ALT}_p^+(n-m,m)\to\mathcal{N}_2(n,m,p)$, where $F$ denotes a functor rather than the free Lie algebra of Section~\ref{sec:alternating-invariants}, given by $F(B)=L_B$ and $F(\alpha,\beta,t)(u,w)=(\alpha(u),\beta(w)+t(u))$. Indeed, the bracket on $L_B$ is bilinear and alternating, and the Jacobi identity holds because $\{0\}\oplus W$ is central. Since the values of $B$ span $W$, we have $\gamma_2(L_B)=\{0\}\oplus W$, $\dim L_B=n$ and $\dim\gamma_2(L_B)=m$. The bracket computation above shows that $F$ sends morphisms to Lie algebra homomorphisms. For two composable triples, direct substitution gives
\[
F(\alpha_2,\beta_2,t_2)\circ F(\alpha_1,\beta_1,t_1)
=F(\alpha_2\alpha_1,\beta_2\beta_1,t_2\alpha_1+\beta_2t_1),
\]
and $F(\mathrm{id}_U,\mathrm{id}_W,0)=\mathrm{id}_{L_B}$.

To see explicitly that $F$ is full and faithful, let $f:L_{B_1}\to L_{B_2}$ be a Lie algebra homomorphism. Since $f$ maps the derived ideal into the derived ideal, there is a unique linear map $\beta:W_1\to W_2$ such that $f(0,w)=(0,\beta(w))$. Writing $f(u,0)=(\alpha(u),t(u))$ defines unique linear maps $\alpha:U_1\to U_2$ and $t:U_1\to W_2$. By linearity,
\[
f(u,w)=(\alpha(u),\beta(w)+t(u)).
\]
Applying $f$ to $[(u,0),(v,0)]$ gives $(0,\beta B_1(u,v))=(0,B_2(\alpha(u),\alpha(v)))$. Thus the recovered triple is compatible and $f=F(\alpha,\beta,t)$. Uniqueness follows by evaluating on $(u,0)$ and $(0,w)$, proving both fullness and faithfulness. Finally, for any $L\in\mathcal{N}_2(n,m,p)$, put $W=\gamma_2(L)$ and choose a vector space complement $U$ of $W$ in $L$. The alternating map $B:U\times U\to W$, $B(u,v)=[u,v]$, has values spanning $W$ because $W$ is central and $[L,L]=W$. The map $L_B\to L$, $(u,w)\mapsto u+w$, is a linear bijection preserving brackets, which proves essential surjectivity of $F$.

\medskip
\textbf{Conclusion.} By Step~1 and Step~2, the categories $\mathcal{EX}_p(n,m)$ and $\mathcal{N}_2(n,m,p)$ are both equivalent to $\mathcal{ALT}_p^+(n-m,m)$, and hence they are equivalent to each other.

For the ordinary category $\mathcal{ALT}_p(n-m,m)$, compose these functors with the forgetful functor $(\alpha,\beta,t)\mapsto(\alpha,\beta)$. The resulting functors are full, essentially surjective and reflect isomorphisms, since a triangular map is invertible exactly when $\alpha$ and $\beta$ are invertible. They induce bijections on isomorphism classes: fullness lifts a pair isomorphism, and reflection of isomorphisms makes its lift invertible. They are not faithful: take $\mathbb F_p$-vector spaces $U$ and $W$ of dimensions $n-m$ and $m$; since $1\le m\le\binom{n-m}{2}=\dim(U\wedge U)$, there exists a surjective linear map $U\wedge U\to W$, so $\mathcal{ALT}_p^+(n-m,m)$ contains an object $B:U\times U\to W$ with $\dim U=n-m>0$ and $\dim W=m>0$, and a nonzero $t:U\to W$ gives distinct triples $(\mathrm{id}_U,\mathrm{id}_W,t)$ and $(\mathrm{id}_U,\mathrm{id}_W,0)$ with the same pair. Thus the ordinary pair functors do not give categorical equivalences. We record the resulting equivalence explicitly.

Define the functor $\mathfrak{T}:\mathcal{EX}_p(n,m)\to\mathcal{N}_2(n,m,p)$ on objects and morphisms by
\begin{align*}
G\longmapsto L_{B_G}~\qquad\qquad \qquad\ \ \ \ \  \text{for each object}~G ~\text{in}~\mathcal{EX}_p(n,m), \\
 \sigma \longmapsto  \widetilde{\sigma}~\qquad \text{for each morphism}~\sigma :K_1 \rightarrow K_2 ~\text{in}~\mathcal{EX}_p(n,m),
  \end{align*}
  where $ \widetilde{\sigma} $ is defined in  \eqref{eq:full-morphism}. As in Section~\ref{sec2}, we write $L_G=L_{B_G}$ and $G_L=G_{B_L}$. Then 
the functor $ \mathfrak{T} $  is  an equivalence between the categories  $\mathcal{EX}_p(n,m)$ and $ \mathcal{N}_2(n,m,p).$
 This follows from Step~1 and Step~2. More explicitly, with the fixed sections of Section~\ref{sec2}, let $\theta_G:L_{B_G}\to\mathrm{Lie}(G)$ be given by $\theta_G(u,w)=s_G(u)+w$. This is a Lie algebra isomorphism by Theorem~\ref{thm:lazard-realization}(1), whose proof is independent of Theorem~F, and \eqref{eq:full-morphism} gives
\[
\widetilde{\sigma}=\theta_{K_2}^{-1}\circ\mathrm{Lie}(\sigma)\circ\theta_{K_1}.
\]
The inverse BCH sum $gh[g,h]^{-1/2}$ and BCH product $x+y+\tfrac12[x,y]$ recover one another in class two, and preserve the underlying maps on morphisms (Section~\ref{sec5}). Consequently $\mathfrak{T}$ is naturally isomorphic to the restriction of the Lazard functor $\mathrm{Lie}$. The inverse equivalence can therefore be taken to be the restriction of $\mathrm{Grp}$: for $L\in\mathcal{N}_2(n,m,p)$ the BCH group has order $p^n$, exponent $p$ and derived subgroup of order $p^m$, since its commutator is the Lie bracket and $x^{*k}=kx$. For a Lie algebra homomorphism $\psi$, the identity $\psi(x*y)=\psi(x)*\psi(y)$ follows from linearity and bracket preservation. Conversely, group homomorphisms preserve the inverse BCH operations. The mutually inverse formulas give $\mathrm{Grp}(\mathrm{Lie}(G))\cong G$ and $\mathrm{Lie}(\mathrm{Grp}(L))\cong L$ naturally, since the identifications are the identity on underlying sets.
\end{proof}
For two objects $ L_1 $ and $ L_2 $ of $ \mathcal{N}_2(n,m,p)$ with   a  homomorphism $\delta :L_1 \rightarrow L_2,$ consider 
$ U_{L_i}=L_i/\gamma_2(L_i)$ and  $ W_{L_i}=\gamma_2(L_i) $ as $\mathbb{F}_p$-vector spaces for each $ i=1,2.$ By  \eqref{gm}, with the structure constants $a_{ijk}$ defined in Section~\ref{sec2}, we have
\begin{align*} G_{B_{L_1}} =\langle  x_i, q_r|&
x^p_i=q^p_r=1, [q_r,q_s]=[x_i,q_s]=1,\\& [x_i, x_j] =\prod_{k=1}^m q_k ^{a_{ijk}},1\leq i,j\leq n-m,1\leq r,s\leq m\rangle.\end{align*}
Identify each $G_{B_L}$ with the coordinate group on $U_L\oplus W_L$ with product $(u,w)*(v,z)=(u+v,w+z+\tfrac12B_L(u,v))$ by sending the presentation generators $x_i$ and $q_r$ to the corresponding basis vectors of $U_L$ and $W_L$, respectively. Using the fixed sections $s_L$, we define the following group homomorphism:
\begin{align*}
\overline{\delta}:G_{B_{L_1}}&\to G_{B_{L_2}},\\
(u,w)&\mapsto(\delta_1(u),\delta_2(w)+t_\delta(u)).
\end{align*}
It preserves products by compatibility with $B_{L_i}$. Equivalently, on normal words it is determined by the images of the generators and of $W_{L_1}$.
More explicitly, put $d=n-m$ and let $u_1,\ldots,u_d$ be the basis of $U_{L_1}$ corresponding to the presentation generators $x_i=(u_i,0)$. Write any element of $G_{B_{L_1}}$ in its unique normal form $g=wx_1^{r_1}\cdots x_d^{r_d}$, where $w\in W_{L_1}$ is identified with $(0,w)$ and $0\leq r_i<p$. Since $\overline{\delta}$ preserves the coordinate group product, its value in terms of the normal form is
\[
\overline{\delta}(g)=(0,\delta_2(w))*
\prod_{i=1}^{d}(\delta_1(u_i),t_\delta(u_i))^{*r_i},
\]
where the ordered product and powers are taken in the target coordinate group $G_{B_{L_2}}$. This follows by applying $\overline{\delta}$ to each factor, and it is well-defined by the uniqueness of the normal form. In particular, the coordinates include the central component and the products are evaluated with the BCH correction, rather than by treating Lie addition as group multiplication.
The following functor provides a quasi-inverse. 
\begin{thm}\label{thm:quasi-inverse}
Define   the  functor $ \mathfrak{T}_1 $   from the category $ \mathcal{N}_2(n,m,p)$ to the category $\mathcal{EX}_p(n,m)$  by 
\begin{align*}
 L\longmapsto G_{B_L}~\qquad\qquad\qquad\text{for each object}~L ~\text{in}~\mathcal{N}_2(n,m,p), \\
  ~\qquad\delta \longmapsto  \overline{\delta}\qquad \text{for each morphism}~\delta :L_1 \rightarrow L_2 ~\text{in}~\mathcal{N}_2(n,m,p),
  \end{align*}
  where $ \overline{\delta} $ is  defined as above. Then $ \mathfrak{T}_1 $ is  an equivalence between the categories $\mathcal{EX}_p(n,m)$ and $ \mathcal{N}_2(n,m,p).$ 
  \end{thm}
  \begin{proof}
   The argument follows the coordinate construction used in the proof of Theorem~F. Indeed, in the fixed coordinates a Lie algebra homomorphism is exactly a map $(u,w)\mapsto(\delta_1(u),\delta_2(w)+t_\delta(u))$ with $\delta_2B_{L_1}=B_{L_2}(\delta_1\times\delta_1)$. The same condition characterizes homomorphisms of the coordinate groups, by their displayed product and the inverse BCH sum. The coordinate maps therefore give bijections on all Hom-sets, preserve composition and identities, and every group $G\in\mathcal{EX}_p(n,m)$ is isomorphic to $G_{B_G}$ by the coordinate construction in Step~1; taking $L=L_G=L_{B_G}\in\mathcal{N}_2(n,m,p)$ gives $B_{L_G}\cong B_G$ and hence $\mathfrak{T}_1(L_G)=G_{B_{L_G}}\cong G_{B_G}\cong G$. Hence $\mathfrak{T}_1$ is fully faithful and essentially surjective.
   In fact, $\mathfrak{T}_1$ is a quasi-inverse of $\mathfrak{T}$. For each $L$, the map $\eta_L:G_{B_L}\to\mathrm{Grp}(L)$ given in the fixed coordinates by $\eta_L(u,w)=s_L(u)+w$ is a group isomorphism: the BCH product on $L$ is the coordinate product displayed above. For a Lie algebra homomorphism $\delta:L_1\to L_2$, the definition of $t_\delta$ gives
   \[
   \eta_{L_2}\circ\mathfrak{T}_1(\delta)=\mathrm{Grp}(\delta)\circ\eta_{L_1}.
   \]
   Thus $\mathfrak{T}_1\cong\mathrm{Grp}$ naturally on these categories. The natural isomorphism $\mathfrak{T}\cong\mathrm{Lie}$ established in the proof of Theorem~F, together with the mutually inverse Lazard constructions (Section~\ref{sec5}), now gives
   \[
   \mathfrak{T}_1\circ\mathfrak{T}\cong\operatorname{Id}_{\mathcal{EX}_p(n,m)},\qquad
   \mathfrak{T}\circ\mathfrak{T}_1\cong\operatorname{Id}_{\mathcal{N}_2(n,m,p)}.
   \]
  \end{proof}
\subsection{Automorphism groups}
  We now examine the isomorphisms between automorphism groups induced by the equivalence of $\mathcal{EX}_p(n,m)$ and $\mathcal{N}_2(n,m,p)$. Let $G\in \mathcal{EX}_p(n,m)$ and $\sigma\in \operatorname{Aut}(G).$ Then $\sigma$ induces the following linear isomorphisms:
\begin{align}\label{au}
\sigma_1 &: U_G = G/\gamma_2(G)\to U_G, \ \sigma_1(g\gamma_2(G)) = \sigma(g)\gamma_2(G),\nonumber\\
\sigma_2 &: W_G = \gamma_2(G) \to W_G,\ \sigma_2(w) = \sigma(w).
  \end{align}
The following lemma describes the induced automorphism of $L_G$, including its central component.
\begin{lem}\label{aut}
Let $G\in \mathcal{EX}_p(n,m)$ and $\sigma\in \operatorname{Aut}(G)$, and let $\sigma_1:U_G\to U_G$ and $\sigma_2:W_G\to W_G$ be the induced linear maps on $G/\gamma_2(G)$ and $\gamma_2(G)$, respectively. Define
$\widetilde{\sigma}: L_G \to L_G$ by $(u,w)\mapsto (\sigma_1(u),\sigma_2(w)+t_\sigma(u))$, where $t_\sigma$ is defined in Definition~\ref{def:s2-full-morphism}.
Then $\widetilde{\sigma}\in \operatorname{Aut}(L_G)$. Moreover, the assignment $\Phi:\operatorname{Aut}(G)\to \operatorname{Aut}(L_G)$ given by $\sigma\mapsto \widetilde{\sigma}$ is a group homomorphism.

\end{lem}

\begin{proof}
By construction, the associated Lie algebra $L_G:=U_G\oplus W_G$ in $\mathcal{N}_2(n,m,p)$ has bracket
$[(u,w),(u',w')] = (0,\,B_G(u,u')).$ Let  $\sigma\in \operatorname{Aut}(G)$. Define
\[
\widetilde{\sigma} : L_G = U_G \oplus W_G \to U_G \oplus W_G, \qquad \widetilde{\sigma}(u,w) = (\sigma_1(u), \sigma_2(w)+t_\sigma(u)).
\]
The triangular form of $\widetilde{\sigma}$, together with the linearity of its components and the invertibility of $\sigma_1$ and $\sigma_2$, ensures that it is a linear bijection. It remains to check bracket preservation:
\[
\widetilde{\sigma}([(u,w),(u',w')])=(0,\sigma_2(B_G(u,u'))),
\]
while
\[
[\widetilde{\sigma}(u,w),\widetilde{\sigma}(u',w')] = (0, B_G(\sigma_1(u),\sigma_1(u'))).
\]
Because $B_G(u,u')=[g,h]$ for representatives $u=g\gamma_2(G)$ and $u'=h\gamma_2(G)$, and $\sigma$ preserves commutators, we have
\[
\sigma_2(B_G(u,u'))=\sigma([g,h])=[\sigma(g),\sigma(h)]=B_G(\sigma_1(u),\sigma_1(u')).
\]
Hence $\widetilde{\sigma}$ is a Lie algebra automorphism. Now, we show that $\Phi$  is a homomorphism. For $\sigma, \tau \in \operatorname{Aut}(G)$, the induced maps satisfy
\[
(\sigma \circ \tau)_1 = \sigma_1 \circ \tau_1, \qquad (\sigma \circ \tau)_2 = \sigma_2 \circ \tau_2.
\]
Moreover, $t_{\sigma\circ\tau}=t_\sigma\tau_1+\sigma_2t_\tau$ by the composition rule for triples. Thus, for all $(u,w) \in L_G$,
\[
\widetilde{\sigma \circ \tau}(u,w)
= (\sigma_1\tau_1(u),\sigma_2\tau_2(w)+\sigma_2t_\tau(u)+t_\sigma\tau_1(u))
= (\widetilde{\sigma} \circ \widetilde{\tau})(u,w),
\]
and hence
\[
\widetilde{\sigma \circ \tau} = \widetilde{\sigma} \circ \widetilde{\tau}.
\]
Therefore $\Phi$ is a group homomorphism.
\end{proof}

We now show that the equivalence between these categories induces an isomorphism between the corresponding automorphism groups.

Under the classical Lazard correspondence, the equality of the corresponding automorphism groups on the common underlying set is recorded in \cite[Fact~2.14(5)]{DElbee2025}. Here we obtain the isomorphism for $L_G$ from Theorem~F using the full morphism data.

\begin{thm}\label{thm:automorphism-equivalence}
 Let $G \in \mathcal{EX}_p(n,m).$ Then 
$\operatorname{Aut}(G) \;\cong\; \operatorname{Aut}_{+}(B_G)\;\cong\; \operatorname{Aut}(L_G).$
\end{thm}

\begin{proof}
Consider the group homomorphism $ \Phi:\operatorname{Aut}(G)\to \operatorname{Aut}(L_G),$ where $\sigma \mapsto \widetilde{\sigma}$ in Lemma~\ref{aut}.
We now show that it is bijective. The map $\widetilde{\sigma}$ of Lemma~\ref{aut} is exactly $\mathfrak{T}(\sigma)$, by \eqref{eq:full-morphism}. In particular, the central component $t_\sigma$ is retained. If it were omitted, the resulting map $\sigma\mapsto(\sigma_1,\sigma_2)$ would have kernel isomorphic to the additive group $\operatorname{Hom}_{\mathbb F_p}(U_G,W_G)$, of order $p^{(n-m)m}$, and would miss the nontrivial central shears.
Since the functor $\mathfrak{T }: \mathcal{EX}_p(n,m) \to \mathcal{N}_2(n,m,p)$ from the proof of Theorem~F is an equivalence of categories (hence fully faithful), the induced map
\begin{align*}
    \operatorname{Hom}_{\mathcal{EX}_p(n,m)}(G,G) &\to \operatorname{Hom}_{\mathcal{N}_2(n,m,p)}(L_G,L_G)
    \end{align*}
is bijective. Restricting this bijection to the invertible morphisms yields a bijection between the automorphism sets. Moreover, as $\mathfrak{T}$ preserves composition and identities, this restriction is in fact a group isomorphism. Consequently,
\[
\operatorname{Aut}(G) \cong \operatorname{Aut}(L_G),
\]
and the map $\sigma \mapsto \widetilde{\sigma}$ is a group isomorphism, as claimed.

The identification with $\operatorname{Aut}_+(B_G)$ in Theorem~\ref{thm:automorphism-equivalence} follows by restricting the fully faithful functor $\mathfrak{B}_p$ of Theorem~F to the automorphisms of $G$. This restriction is a group isomorphism by the same argument.

More explicitly, put $U=U_G$, $W=W_G$ and $B=B_G$, and let $\kappa_G:U\oplus W\to G$ be the coordinate bijection in Step~1 of the proof of Theorem~F. The two isomorphisms in Theorem~\ref{thm:automorphism-equivalence} are
\begin{align*}
\operatorname{Aut}(G)&\longrightarrow\operatorname{Aut}_+(B),
&\sigma&\longmapsto(\sigma_1,\sigma_2,t_\sigma),\\
\operatorname{Aut}_+(B)&\longrightarrow\operatorname{Aut}(L_G),
&(\alpha,\beta,t)&\longmapsto f_{\alpha,\beta,t},
\end{align*}
where $f_{\alpha,\beta,t}(u,w)=(\alpha(u),\beta(w)+t(u))$. The inverse of the first map sends a triple to $\kappa_G\circ f_{\alpha,\beta,t}\circ\kappa_G^{-1}$: compatibility with $B$ gives product preservation by the calculation in Step~1, and the invertibility of $\alpha$ and $\beta$ gives the inverse coordinate map $f_{\alpha^{-1},\beta^{-1},-\beta^{-1}t\alpha^{-1}}$. The inverse of the second map recovers $\alpha,t$ from the two components of $f(u,0)$ and $\beta$ from $f(0,w)=(0,\beta(w))$, as in Theorem~E. Both maps preserve composition by the triple composition rule; their composite is precisely $\Phi$ of Lemma~\ref{aut}. This proves Theorem~G(1) with the middle group explicitly identified.
\end{proof}

For $G\in\mathcal{EX}_p(n,m)$, write $U=U_G$, $W=W_G$, and $B=B_G$. Theorem~E also gives the split exact sequence
\[
1\longrightarrow\operatorname{Hom}_{\mathbb F_p}(U,W)
\longrightarrow\operatorname{Aut}(G)
\longrightarrow\operatorname{Aut}(B)\longrightarrow1,
\]
where $\operatorname{Hom}_{\mathbb F_p}(U,W)$ is regarded as an additive group, the first map sends $t$ to the central shear in the fixed coordinates and the last map sends $\sigma$ to $(\sigma_1,\sigma_2)$. The section is obtained from $(\alpha,\beta,0)$ by the inverse of the first isomorphism above. Consequently,
\[
\operatorname{Aut}(G)\cong\operatorname{Aut}_+(B)\cong\operatorname{Aut}(L_G)
\cong\operatorname{Hom}_{\mathbb F_p}(U,W)\rtimes\operatorname{Aut}(B),
\qquad
|\operatorname{Aut}(G)|=p^{(n-m)m}|\operatorname{Aut}(B)|.
\]
The action in the semidirect product is $(\alpha,\beta)\cdot t=\beta t\alpha^{-1}$, as in Theorem~E. In particular, the ordinary pair group $\operatorname{Aut}(B)$ is a quotient, not the full automorphism group of $G$. Since $n-m$ and $m$ are positive here, its order is strictly smaller.

The coordinate description depends on the chosen linear section. If $s'_G=s_G+h$, with $h:U\to W$ linear, the central component of the same automorphism becomes $t'_\sigma=t_\sigma+\sigma_2h-h\sigma_1$. Indeed, since $\mathrm{Lie}(\sigma)$ coincides with $\sigma$ on the underlying set, $\mathrm{Lie}(\sigma)(s'_G(u))-s'_G(\sigma_1(u))=t_\sigma(u)+\sigma_2h(u)-h(\sigma_1(u))$ in $\mathrm{Lie}(G)$. Thus the two coordinate descriptions are conjugate by a central shear (the coordinate change $(u,w)\mapsto(u,w+h(u))$ from the new coordinates to the old ones). The isomorphism type is unchanged; neither the chosen splitting nor the coordinate identification with $L_G$ is asserted to be independent of the section.

\subsection{Special groups and generalized Heisenberg Lie algebras}
Within the categories considered here, special $p$-groups correspond to generalized Heisenberg Lie algebras and vice versa. For the Lie algebra side, compare \cite[Remark~3.8]{johari5}.
In class two, the group commutator agrees with the corresponding Lie bracket by \cite[Fact~2.14(1)--(2)]{DElbee2025}. The corollary below describes the derived subgroups and derived subalgebras, together with the corresponding quotients explicitly using the alternating maps.

\begin{cor}\label{cor:derived-special}The following statements hold:
\begin{enumerate}
       \item   Let $ G$ be an object in $\mathcal{EX}_p(n,m).$ Then there is an object $ L_G $ in $\mathcal{N}_2(n,m,p)$  such that $L_G/\gamma_2(L_G)\cong G/\gamma_2(G)$ and $ \gamma_2(L_G)\cong \gamma_2(G) $ as $\mathbb{F}_p$-vector spaces. Moreover, $G$ is special if and only if $L_G$ is generalized Heisenberg. Equivalently, $B_G$ is nondegenerate.
\item
  Let $ L $ be an object in $\mathcal{N}_2(n,m,p).$ Then there is an object $ G_L $ in $\mathcal{EX}_p(n,m)$ such that $ G_L/\gamma_2(G_L)\cong L/\gamma_2(L) $ and $ \gamma_2(G_L)\cong \gamma_2(L) $ as $\mathbb{F}_p$-vector spaces. Moreover, $L$ is generalized Heisenberg if and only if $G_L$ is special. Equivalently, $B_L$ is nondegenerate.
\end{enumerate}

    \end{cor}

\begin{proof}
\begin{enumerate}
    \item For every $G\in\mathcal{EX}_p(n,m)$ we show the stated isomorphisms of vector spaces; in particular, a special group of rank $m$ corresponds to a generalized Heisenberg Lie algebra of rank $m$.
Consider  the $\mathbb{F}_p$-vector spaces $U_G = G/\gamma_2(G)$ and  $W_G=\gamma_2(G)$  and also the alternating bilinear map $B_G : U_G \times U_G\rightarrow W_G$ given by $B_G(g\gamma_2(G), h\gamma_2(G)) = [g, h].$ By construction, $L_G/\gamma_2(L_G)\cong U_G$ and $\gamma_2(L_G)=\{0\}\oplus W_G\cong W_G$, since the image of $B_G$ spans $W_G$. Also $\operatorname{rad}(B_G)=Z(G)/\gamma_2(G)$, so $B_G$ is nondegenerate precisely when $G$ is special. Since $G\in\mathcal{EX}_p(n,m)$ has class two and exponent $p$, we automatically have $\Phi(G)=\gamma_2(G)\le Z(G)$ and $\gamma_2(G)\cong\mathbb Z_p^{(m)}$. Thus Definition~\ref{def:s2-special} reduces to $Z(G)/\gamma_2(G)=0$. Indeed, $g\gamma_2(G)\in\operatorname{rad}(B_G)$ if and only if $[g,h]=1$ for every $h\in G$, which is equivalent to $g\in Z(G)$. Since $ B_G \in \mathcal{ALT}_p(n-m,m),$ by \eqref{e34},  there is a Lie algebra $L_G$ in $\mathcal{N}_2(n,m,p)$ with the following presentation, where the $u_i$ and $w_r$ are basis elements of $U_G$ and $W_G$, respectively:
\begin{align*}
 L_G=U_G\oplus W_G\cong \langle
   u_i,w_r\mid&[u_i,u_j]=B_G (u_i,u_j),[w_r,w_s]=[u_i,w_r]=0,\\ &1\leq i,j\leq n-m,1\leq r,s\leq m\rangle.  \end{align*}
   Since $Z(L_G)=\operatorname{rad}(B_G)\oplus W_G$, the equivalence between the two conditions follows. The center formula follows directly from the bracket of $L_G$: the pair $(u,w)$ is central if and only if $B_G(u,v)=0$ for every $v\in U_G$.
   \item The argument for the converse direction uses the corresponding coordinate group $G_{B_L}$. In the coordinate group $G_{B_L}$ for $B_L$, the derived subgroup is $\{0\}\oplus W_L\cong W_L$ and the quotient is $U_L$; since the coordinate commutator is $[(u,w),(v,z)]=(0,B_L(u,v))$, an element $(u,w)$ is central if and only if $u\in\operatorname{rad}(B_L)$, so the center is $\operatorname{rad}(B_L)\oplus W_L$. Thus the stated isomorphisms and the equivalence of the special and generalized Heisenberg conditions follow.
\end{enumerate}
\end{proof}

In both directions the centers are identified through the radical: for any $B$ over $\mathbb F_p$ in the categories with fixed parameters $n$ and $m$,
\[
Z(G_B)=\operatorname{rad}(B)\oplus W=Z(L_B)
\quad\text{in the coordinate realizations}.
\]
The group center in these coordinates has the ordinary additive law, since $B$ vanishes whenever one argument is in $\operatorname{rad}(B)$. In particular $Z(G_B)/\gamma_2(G_B)$ and $Z(L_B)/\gamma_2(L_B)$ both identify with $\operatorname{rad}(B)$. This explains why the special and generalized Heisenberg conditions are exactly nondegeneracy of $B$, and why the equivalence restricts to the full subcategories of these objects and the nondegenerate enriched alternating maps. Explicitly, take the full subcategories of $\mathcal{EX}_p(n,m)$ on special groups, $\mathcal{N}_2(n,m,p)$ on generalized Heisenberg Lie algebras, and $\mathcal{ALT}_p^+(n-m,m)$ on maps with zero radical. The equivalences preserve and reflect these conditions by Corollary~\ref{cor:derived-special}; their restrictions are fully faithful, and every object of each restricted category has a corresponding object in the others (note that these restricted subcategories can be empty for some pairs $(n,m)$, for instance when $m=1$ and $n-1$ is odd).
\section{The Lazard correspondence and algebraic invariants of finite \texorpdfstring{\lowercase{$p$}}{p}-groups}\label{sec5}

This section shows that the equivalence of Theorem~F is compatible with the Lazard correspondence \cite{Lazard1954}. We first summarize the correspondence in functorial terms, following \cite{Cica,eick}, and identify its realizations. We then prove the comparisons of Schur multipliers, tensor and exterior squares, commutator kernels, epicenters, capability, and their indexed counterparts where defined in Theorem~G and apply the Schur multiplier and square formulas to groups of rank two.

For groups of exponent $p$, the inverse constructions and their compatibility with endomorphisms are recalled in \cite[Facts~2.13 and~2.14(5)]{DElbee2025}. We record the functors for the categories used in this paper.

\subsection{The Lazard correspondence and its realizations}
\begin{prop}\label{prop:lazard_functors}
Fix an integer $1\le c<p$. Let $\mathcal{EX}$ be the category of finite $p$-groups
of nilpotency class at most $c<p$ and exponent dividing $p$, with group homomorphisms as morphisms, and let $\mathcal{L}$ be the category of finite Lie rings of nilpotency class at most $c<p$
and exponent dividing $p$. Here the objects of $\mathcal L$ have additive exponent dividing $p$, and the morphisms are Lie ring homomorphisms. There exist functors
\begin{align*}
\mathrm{Lie}& : \mathcal{EX} \longrightarrow \mathcal{L},\\
&G\longmapsto \mathrm{Lie}(G)\qquad\text{for each object}~G ~\text{in}~\mathcal{EX}, \\
&\sigma\longmapsto  \mathrm{Lie}(\sigma)\qquad\qquad \text{for each morphism}~\sigma :K_1 \rightarrow K_2 ~\text{in}~\mathcal{EX},
  \end{align*}
such that $\mathrm{Lie}(\sigma):\mathrm{Lie}(K_1) \rightarrow \mathrm{Lie}(K_2)$ is a morphism in $\mathcal{L}$.
\begin{align*}
\mathrm{Grp}& :\mathcal{L}\longrightarrow \mathcal{EX} ,\\
&L\longmapsto \mathrm{Grp}(L)\qquad\text{for each object}~L ~\text{in}~\mathcal{L}, \\
&\psi\longmapsto  \mathrm{Grp}(\psi)\qquad\qquad \text{for each morphism}~\psi :M_1 \rightarrow M_2 ~\text{in}~\mathcal{L},
  \end{align*}
  such that $\mathrm{Grp}(\psi):\mathrm{Grp}(M_1) \rightarrow \mathrm{Grp}(M_2)$ is a morphism in $\mathcal{EX}$.
In particular, $\mathcal{EX}$ and $\mathcal{L}$ are equivalent categories.
\end{prop}
\begin{proof}
By Definition~\ref{def:s2-bch}, the inverse BCH operations on the underlying set of $G$ are $g+h=h_1(g,h)$ and $[g,h]_{\mathrm{Lie}}=h_2(g,h)$; on the underlying set of $L$ the group product is $x*y=\mathrm{BCH}(x,y)$. The correspondence preserves nilpotency class \cite{Cica,Lazard1954}. The BCH product of scalar multiples of one element contains no bracket terms, so $x^{*j}=jx$ for every positive integer $j$; dually the $j$-fold Lie sum of $g$ is $g^j$ (since powers of $g$ commute, all commutator terms in $h_1$ vanish). Thus $g^p=1$ gives $pg=0$, and $px=0$ gives $x^{*p}=0$. The additive zero corresponds to the group identity in each construction. The constructions therefore land in the indicated categories, including the trivial group or ring. By Lemma~\ref{lem:functoriality-lie1}, the assignments on morphisms are the same underlying maps and preserve identities and composition. Proposition~\ref{lem:bch-recovers-group} supplies the natural identities $\mathrm{Grp}(\mathrm{Lie}(G))=G$ and $\mathrm{Lie}(\mathrm{Grp}(L))=L$ on the underlying sets. Consequently the functors are quasi-inverse and the categories are equivalent. In particular, for each group homomorphism $\sigma$ and Lie ring homomorphism $\psi$, the recovery maps satisfy $\mathrm{Grp}(\mathrm{Lie}(\sigma))=\sigma$ and $\mathrm{Lie}(\mathrm{Grp}(\psi))=\psi$ on the underlying sets, so the two recovery identities are natural.
\end{proof}

\noindent
The next theorem states that the explicit constructions $G \mapsto L_G$ and $L \mapsto G_L$
agree up to isomorphism with the Lazard correspondence, yielding mutually inverse assignments on isomorphism classes of
groups in $\mathcal{EX}_p(n,m)$ and Lie algebras in $\mathcal{N}_2(n,m,p)$.

The mutually inverse constructions of the classical Lazard correspondence are recalled in \cite[Fact~2.13]{DElbee2025}. The following theorem identifies the outputs of these classical constructions with the realizations obtained from alternating bilinear maps.

\begin{thm}\label{thm:lazard-realization}The following statements hold:
\begin{enumerate}
    \item Let $G \in \mathcal{EX}_p(n,m) $ be a group, and let $L_G\in \mathcal{N}_2(n,m,p)$ be the Lie algebra constructed
from $G$. Then the Lie algebra associated with $G$ under the Lazard correspondence, namely
$\mathrm{Lie}(G)$, is isomorphic to $L_G$.
    \item Let $L \in \mathcal{N}_2(n,m,p)$ be a Lie algebra, and let $G_L \in \mathcal{EX}_p(n,m)$ be the group constructed
from $L$. Then the group associated with $L$ under the Lazard correspondence, namely
$\mathrm{Grp}(L)$, is isomorphic to $G_L$.

\end{enumerate}

\end{thm}

\begin{proof}
\begin{enumerate}
    \item Let $U_G:=G/\gamma_2(G)$ and $W_G:=\gamma_2(G)$, viewed as $\mathbb{F}_p$-vector spaces.
Define the alternating bilinear map
\[
B_G: U_G \times U_G \longrightarrow W_G, \qquad
(g\gamma_2(G), h\gamma_2(G)) \longmapsto [g,h]_{\mathrm{Grp}}.
\]
By construction, the Lie algebra $L_G$ associated with $B_G$ is
\[
L_G = U_G \oplus W_G,
\]
with Lie bracket given by
\[
[(u,w),(u',w')] = (0, B_G(u,u')),
\]
and $W_G$ central. Hence $L_G$ is a Lie algebra of class two over $\mathbb{F}_p$.

On the other hand, since $G$ has nilpotency class $2 < p$ and exponent $p$, the Lazard
correspondence applies. The inverse BCH formulas endow the
underlying set of $G$ with a Lie ring structure $\mathrm{Lie}(G)$, whose operations are given by
universal expressions in the group product and commutators. In nilpotency class two,
all commutators of weight at least three vanish, so these formulas reduce to
\[
g + h = gh[g,h]_{\mathrm{Grp}}^{-\frac12}, \qquad [g,h]_{\mathrm{Lie}} = [g,h]_{\mathrm{Grp}}.
\]
Here $1/2$ in the exponent is the inverse of $2$ modulo $p$. Since $[g,h]_{\mathrm{Grp}}$ is central, the inverse BCH addition is commutative. Moreover, the $k$-fold Lie sum of $g$ equals $g^k$, since $[g,g]_{\mathrm{Grp}}=1$.
It follows that the additive group of $\mathrm{Lie}(G)$ is an elementary abelian $p$-group, hence
a vector space over $\mathbb{F}_p$, and
\[
\gamma_2(\mathrm{Lie}(G)) = \gamma_2(G) = W_G.
\]
Choose the fixed linear section $s_G:U_G\to\mathrm{Lie}(G)$ of the quotient map. This gives the following isomorphism of vector spaces:
\[
\mathrm{Lie}(G) \cong G/\gamma_2(G) \oplus \gamma_2(G) = U_G \oplus W_G.
\]
Indeed, the inverse BCH sum reduces to the original product modulo $W_G$ and on $W_G$ itself. Thus the quotient map $\pi:\mathrm{Lie}(G)\to U_G$ is linear with kernel $W_G$. The image $V=s_G(U_G)$ is a vector space complement of $W_G$, since $\pi\circ s_G=\mathrm{id}_{U_G}$. Every element of $\mathrm{Lie}(G)$ has a unique expression $s_G(u)+ w$ with $u\in U_G$ and $w\in W_G$.
Moreover, under this identification, the Lie bracket on $\mathrm{Lie}(G)$ is given by
\[
[(u,0),(u',0)] = (0, [\tilde u, \tilde u']_{\mathrm{Grp}}) = (0, B_G(u,u')),
\]
where $\tilde u, \tilde u'$ are representatives in $G$. Thus the Lie bracket coincides
with the one defining $L_G$.

Consequently, the map (denoted by $\theta_G$ in Section~4)
\[
\theta: L_G \longrightarrow \mathrm{Lie}(G), \qquad \theta(u,w) = s_G(u) + w
\]
is a Lie algebra isomorphism. Its linearity and bijectivity follow from the direct sum decomposition just established. Since $W_G$ is central, for arbitrary $(u,w),(u',w')\in L_G$ we have
\begin{align*}
[\theta(u,w),\theta(u',w')]_{\mathrm{Lie}}
&=[s_G(u),s_G(u')]_{\mathrm{Lie}}
=[s_G(u),s_G(u')]_{\mathrm{Grp}}\\
&=B_G(u,u')=\theta(0,B_G(u,u'))\\
&=\theta([(u,w),(u',w')]),
\end{align*}
where we used $s_G(u)\gamma_2(G)=u$ and $s_G(u')\gamma_2(G)=u'$. This verifies bracket preservation for all elements. Hence the Lie algebra associated with $G$ under the Lazard
correspondence is isomorphic to $L_G$, with the isomorphism depending on the chosen section.
\item 
Put $W=\gamma_2(L)$ and choose a linear complement $U$ via the fixed section $s_L:U_L\to L$. Write $L=U\oplus W$, with dimensions $n-m$ and $m$, respectively. Let
\[
B : U \times U \longrightarrow W
\]
be the alternating bilinear map defining the Lie bracket on $L$, so that
\[
[(u,w),(u',w')] = (0, B(u,u')).
\]
Choose a basis $\{x_1,\ldots,x_{n-m}\}$ of $U$ and a basis $\{w_1,\ldots,w_m\}$ of $W$. Write
\[
B = B_1 w_1 + \cdots + B_m w_m,
\]
where each $B_k$ is an alternating bilinear form on $U$, and set
\[
a_{ijk} = B_k(x_i,x_j).
\]
With respect to these data, the group associated with $B$ is given by the presentation below, where the group generators $x_i$ and $q_r$ correspond to the basis vectors $x_i$ and $w_r$, respectively. The exponents $a_{ijk}$ are interpreted using integer representatives modulo $p$.
\begin{align}\label{eq:GB}
G_B = \langle x_i, q_r \mid\ 
&x_i^p = q_r^p = 1,\ [q_r,q_s]=[x_i,q_s]=1,\\
&[x_i,x_j] = \prod_{k=1}^m q_k^{a_{ijk}},\ 
1\le i,j\le n-m,\ 1\le r,s\le m \rangle. \nonumber
\end{align}
It follows that $G_B$ has nilpotency class two. Here $m\geq1$ because $L$ has class two, and the values of $B$ span the nonzero space $W$. The presentation has class at most two because its commutators lie in the central subgroup generated by the $q_r$; it has class exactly two by the coordinate construction in Section~\ref{sec2}.

On the other hand, by the Lazard correspondence (for $p$ odd and class $<p$), the group
$\mathrm{Grp}(L)$ is obtained by equipping the underlying set of $L$ with the truncated
BCH product
\[
x \ast y = x + y + \tfrac{1}{2}[x,y],
\]
since $L$ has nilpotency class two and all iterated Lie brackets of weight at least three vanish. Writing elements
of $L$ as pairs $(u,w)$ with $u\in U$ and $w\in W$, this gives
\[
(u,w) \ast (u',w') = \big(u+u',\ w+w' + \tfrac{1}{2}B(u,u')\big).
\]
From this formula one checks directly that the resulting group is generated by the
elements corresponding to the basis vectors $x_i \in U$ and $w_r \in W$, and that the
defining relations coincide with those in \eqref{eq:GB}. In particular, the commutators
satisfy
\[
[(x_i,0),(x_j,0)]_{\mathrm{Grp}} = (0, B(x_i,x_j)) = \prod_{k=1}^m (0,w_k)^{*a_{ijk}},
\]
where the product and powers are taken under $*$ in $\mathrm{Grp}(L)$, and all elements corresponding to $W$ are central of order dividing $p$. The BCH powers of each $(x_i,0)$ and $(0,w_r)$ are their scalar multiples, so the power relations hold as well. The assignment $x_i\mapsto(x_i,0)$ and $q_r\mapsto(0,w_r)$ therefore extends to a group homomorphism $\varphi:G_B\to\mathrm{Grp}(L)$. The images span $U$ modulo $W$ and generate $W$, so $\varphi$ is surjective. The displayed relations collect every word into a normal word with at most $p^n$ possibilities, and the coordinate group has $p^n$ elements, so the surjective map given by the generators is an isomorphism. Explicitly, a collected word has the form $x_1^{e_1}\cdots x_{n-m}^{e_{n-m}}q_1^{f_1}\cdots q_m^{f_m}$ with all exponents between $0$ and $p-1$. Hence $p^n=|\mathrm{Grp}(L)|\le |G_B|\le p^{n-m+m}=p^n$. Therefore, the group obtained via the BCH product is isomorphic to $G_B$. In particular, $G_B$ has exponent $p$, since $\mathrm{Grp}(L)$ has exponent $p$ by the BCH power identity $x^{*k}=kx$.

Moreover, the linear section $s_L:U_L\xrightarrow{\sim} U$ induces an isomorphism $B_L\cong B$ in $\mathcal{ALT}_p$, whence $G_L=G_{B_L}\cong G_B$. Consequently, the group associated with $L$ under the Lazard correspondence, namely
$\mathrm{Grp}(L)$, is isomorphic to $G_L\cong G_B$, as claimed.
\end{enumerate}
\end{proof}

\subsection{Schur multipliers, tensor and exterior squares, and capability}
We now compare the Schur multipliers, tensor and exterior squares, commutator kernels, epicenters, and capability of the three realizations, using the invariants of alternating bilinear maps defined in Section~\ref{sec2} and computed in Theorem~B. For $B\in\mathcal{ALT}_p$, retain the notation $K_B=\ker\xi_B$ and $C_B=(U\otimes_{\mathbb F_p} W)/X_B$, including the decomposition involving the symmetric square of Corollary~\ref{alt:cor:dimensions}. No natural splitting with respect to all enriched morphisms is asserted. In particular, for any spanning alternating map $B:U\times U\to W$ over $\mathbb F_p$, the formula $\mathcal M(L_B)\cong K_B\oplus C_B$ follows from Remark~\ref{rem:lie-schur-2021}, \cite[Theorem~2.2, equation~(2.6) and Proposition~4.3]{johari5}, and Theorem~B. Here $X_B$ is as in Definition~\ref{subsp}.
For groups of nilpotency class less than $p-1$, the multiplier and epicenter comparisons are established in \cite{eick}. The canonical comparison of the exterior squares and Schur multipliers, including the boundary class $p-1$ for finite $p$-groups, also follows from \cite[Theorem~39.3]{Naik2013} on the Lie ring side. In class two, we give a proof for every odd prime using the group and Lie algebra descriptions in terms of the same alternating map, including the Lie algebra formula of \cite[Proposition~4.3]{johari5}.

For $B=B_G$, the map $\xi$ in Theorem~\ref{301j} is identified with $\xi_B$ under the identifications of the quotients and derived subspaces.
\begin{thm}\label{lllf}
Let $p$ be odd. The following comparisons are isomorphisms of $\mathbb F_p$-vector spaces.
\begin{enumerate}
\item For $G\in\mathcal{EX}_p(n,m)$,
\[
\mathcal M(G)\cong\mathcal M(B_G)\cong\mathcal M(L_G).
\]
\item For the same $G$,
\[
Z^*(G)\cong Z^*(B_G)\cong Z^*(L_G).
\]
In particular, capability of any one of the three objects is equivalent to capability of the other two.
\item Conversely, for $L\in\mathcal N_2(n,m,p)$ and its associated group $G_L$,
\[
\mathcal M(L)\cong\mathcal M(B_L)\cong\mathcal M(G_L),
\qquad Z^*(L)\cong Z^*(B_L)\cong Z^*(G_L).
\]
Again, capability is equivalent for the three objects.
\end{enumerate}
\end{thm}
\begin{proof}
For (1) and (2), write $U=G/\gamma_2(G)$ and $W=\gamma_2(G)$. By construction, $L_G=L_{B_G}=U\oplus W$. Hence the bracket
of $L_G$ is given by $B_G$, and $G$ and $L_G$ have the same spaces $U$ and $W$, the same
map $\xi_B$ and the same subspace $X_B$, where $B=B_G$.

(1) The Blackburn--Evens exact sequence
(Theorem~\ref{301j}) yields the short exact sequence
\[
0\longrightarrow (U\otimes_{\mathbb F_p} W)/X_B
\longrightarrow \mathcal M(G)
\longrightarrow \ker\xi_B\longrightarrow 0,
\]
identifying $\mathcal M(G)$ with an extension
of $\ker\xi_B$ by $(U\otimes_{\mathbb F_p} W)/X_B$. By Lemma~\ref{ten}, $\mathcal M(G)$ is elementary abelian, so this
extension splits as a sequence of $\mathbb F_p$-vector spaces. The resulting splitting is not asserted to be canonical. Hence
\(\mathcal M(G)\cong\ker\xi_B\oplus(U\otimes_{\mathbb F_p} W)/X_B\).
On the Lie algebra side, the exact sequence \eqref{eq:lie-schur-sequence-2021} and the formula of \cite[(2.6) and Proposition~4.3]{johari5}, recalled in Remark~\ref{rem:lie-schur-2021} and identified with $\mathcal M(B)$ by Theorem~B, give the same expression. More explicitly, by Corollary~\ref{cor:derived-special} and the identifications above, we have
\[
\begin{aligned}
\mathcal M(G)&\cong
\frac{(G/\gamma_2(G))\otimes_{\mathbb F_p}\gamma_2(G)}{X_{B_G}}\oplus\ker\xi_B\\
&\cong\frac{(L_G/\gamma_2(L_G))\otimes_{\mathbb F_p}\gamma_2(L_G)}{X_{B_{L_G}}}\oplus\ker\xi_{B_{L_G}}
\cong\mathcal M(L_G).
\end{aligned}
\]
This proves (1), including the intermediate space associated with the alternating map.

(2) Proposition~\ref{50} gives $Z^*(G)=Z^*(B_G)$ inside $W$.
Remark~\ref{rem:lie-epicenter-2021}
and equation~\eqref{eq:lie-epicenter-2021} give $Z^*(L_G)=Z^*(B_{L_G})$, and $B_{L_G}=B_G$ under the natural identifications $L_G/\gamma_2(L_G)\cong U$ and $\gamma_2(L_G)\cong W$, since the bracket of $L_G$
is given by $B_G$. Thus $Z^*(G)$ and $Z^*(L_G)$ agree inside $W$.
In particular, $G$ is capable if and only if $Z^*(B_G)=0$ if and only if $L_G$ is capable.

(3) Write $B=B_L$. By construction, $G_L=G_B$, and the generators in \eqref{gm} give an isomorphism $B\to B_{G_L}$ in $\mathcal{ALT}_p$. Consequently, $L_{G_L}=L_{B_{G_L}}\cong L_B\cong L$.
For the multiplier comparison, apply part~(1) just proved to $G_L$. Since $L_{G_L}\cong L$ and the Schur multiplier is invariant under isomorphism, one has $\mathcal M(G_L)\cong\mathcal M(L_{G_L})\cong\mathcal M(L)$. The isomorphism $B\to B_{G_L}$ and Theorem~B(6) also identify the intermediate multiplier $\mathcal M(B_L)$ with $\mathcal M(B_{G_L})$.
For the epicenter comparison, by Remark~\ref{rem:lie-epicenter-2021}, $Z^*(L)=Z^*(B)$, and by Proposition~\ref{50}, $Z^*(G_L)=Z^*(B_{G_L})$. The isomorphism $B\to B_{G_L}$ carries $Z^*(B)$ onto $Z^*(B_{G_L})$ by Proposition~\ref{prop:epicenter-equivariance}. Hence $Z^*(L)\cong Z^*(G_L)$. In particular, $L$ is capable if and only if $Z^*(B)=0$ if and only if $G_L$ is capable.
\end{proof}

The following corollary shows that capability is preserved under the correspondence between groups and Lie algebras.

For $p\geq5$, the preservation of capability also follows from \cite{eick}. The argument here compares the epicenters through the criteria based on alternating maps of \cite[Theorem~5.5]{mazur} and \cite[Corollary~2.4 and Proposition~4.5]{johari5}, and applies also when $p=3$.

\begin{cor}\label{cor:capability-correspondence}The following statements hold:
\begin{enumerate}
\item Let $G\in\mathcal{EX}_p (n,m).$  Then $G$ is capable
if and only if   $ L_G $ is capable, equivalently, $B_G$ is capable.
\item Let $ L\in \mathcal{N}_2(n,m,p).$ Then $L$  is capable
if and only if   $ G_L \in\mathcal{EX}_p (n,m)$ is capable, equivalently, $B_L$ is capable. 
\end{enumerate}

\end{cor}

\begin{proof}
The result follows immediately from Theorem~\ref{lllf}(2)--(3).
\end{proof}

By Corollary~\ref{cor:capability-correspondence}, the equivalence of Theorem~F restricts to the full subcategories of capable objects.
\begin{cor}\label{cor:capable-subcategories}
Let $\mathcal{EX}_p^{\mathrm{cap}}(n,m)$ and $\mathcal N_2^{\mathrm{cap}}(n,m,p)$ be the full
subcategories of capable objects in $\mathcal{EX}_p(n,m)$ and $\mathcal N_2(n,m,p)$, respectively.
Let $\mathcal{ALT}_p^{+,\mathrm{cap}}(n-m,m)$ be the full subcategory of capable objects in $\mathcal{ALT}_p^+(n-m,m)$, with the same enriched morphisms. Then the equivalences in Theorem~F restrict to equivalences
\[
\mathcal{EX}_p^{\mathrm{cap}}(n,m)\simeq
\mathcal{ALT}_p^{+,\mathrm{cap}}(n-m,m)\simeq\mathcal N_2^{\mathrm{cap}}(n,m,p).
\]
\end{cor}
\begin{proof}
By Corollary~\ref{cor:capability-correspondence}(1), an object $G$ of $\mathcal{EX}_p(n,m)$ is capable if and only if $L_G$ is capable.
Hence the equivalence of Theorem~F maps capable objects to capable objects.
Let $L$ be a capable object of $\mathcal N_2(n,m,p)$. Then $G_L$ is capable by Corollary~\ref{cor:capability-correspondence}(2),
and $L_{G_L}\cong L$ because $B_{G_L}\cong B_L$. Hence the restriction is essentially surjective on the
capable objects. By the same corollary, $B_G$ and $B_L$ are capable exactly when their corresponding objects are capable. Every capable $B$ in the enriched category has realizations $G_B$ and $L_B$ with $B_{G_B}\cong B\cong B_{L_B}$; these realizations are capable. Thus both restricted equivalences are essentially surjective. Since the subcategories are full, the restrictions remain full and faithful, proving the asserted equivalences.
\end{proof}

The following proposition combines the comparisons of the squares and the commutator kernel with their dimension formulas. 
The Lie algebra decompositions underlying this comparison are also discussed in \cite[Section~2]{j1n}. We use the common multiplier and derived subobject to compare the group and Lie algebra squares and their commutator kernels as vector spaces.

\begin{prop}\label{tes}
Let $G\in\mathcal{EX}_p(n,m)$, and let $L_G\in\mathcal{N}_2(n,m,p)$ be its associated Lie algebra. Put $d=n-m$ and, locally in this proposition, $r=\dim_{\mathbb F_p}\mathcal M(G)$. Then the following statements hold, with isomorphisms and dimensions taken over $\mathbb F_p$:
\begin{enumerate}
\item $G\wedge G\cong\mathcal E(B_G)\cong L_G\wedge L_G$.
\item $G\otimes G\cong\mathcal T(B_G)\cong L_G\otimes L_G$.
\item $J_2(G)\cong J_2(B_G)\cong J_2(L_G)$.
\item $\dim(G\wedge G)=\dim\mathcal E(B_G)=\dim(L_G\wedge L_G)=r+m$.
\item $\dim(G\otimes G)=\dim\mathcal T(B_G)=\dim(L_G\otimes L_G)=r+m+\binom{d+1}{2}$.
\item $\dim J_2(G)=\dim J_2(B_G)=\dim J_2(L_G)=r+\binom{d+1}{2}$.
\end{enumerate}
\end{prop}
\begin{proof}
(1)--(3). Put $d=n-m$ and $U=G/\gamma_2(G)$. Corollary~\ref{cor:derived-special} and
Theorem~\ref{lllf} give $\gamma_2(G)\cong \gamma_2(L_G)$ and
$\mathcal M(G)\cong\mathcal M(L_G)$ as vector spaces.
By Lemma~\ref{ten},
\(G\wedge G\cong\mathcal M(G)\oplus \gamma_2(G)\).
The corresponding exact sequence for $L_G\wedge L_G$
splits over $\mathbb F_p$, giving
$L_G\wedge L_G\cong\mathcal M(L_G)\oplus \gamma_2(L_G)$.
Thus the exterior squares are isomorphic as vector spaces. Theorem~B identifies the Lie algebra exterior square with $\mathcal E(B_G)$, so (1) follows.

Since $U\cong\mathbb F_p^d$ and $p$ is odd, both diagonal
factors $\nabla(G/\gamma_2(G))$ and $\nabla(L_G/\gamma_2(L_G))$
have dimension $\binom{d+1}{2}$ (see also \cite[Corollary~3.2]{pa}), with basis elements
(for a basis $(e_i)_{i=1}^d$ of $U$) represented by $e_i\otimes_{\mathbb F_p} e_i$ and
$e_i\otimes_{\mathbb F_p} e_j+e_j\otimes_{\mathbb F_p} e_i$ for $i<j$.
By Lemmas~\ref{ten} and~\ref{les}, adjoining this factor to
the corresponding exterior squares gives the tensor square
isomorphism. The same lemmas express $J_2$ as the direct sum of
the Schur multiplier and the diagonal factor. Hence the
multiplier comparison gives $J_2(G)\cong J_2(L_G)$. Theorem~B identifies the Lie tensor square and its commutator kernel with $\mathcal T(B_G)$ and $J_2(B_G)$, respectively. This establishes (2)--(3).

(4)--(6). By Theorem~\ref{lllf}(1), $\dim\mathcal M(L_G)=r$, and $\dim\gamma_2(G)=\dim\gamma_2(L_G)=m$.
Lemma~\ref{ten} and the splitting of the exact sequence
$0\to\mathcal M(L_G)\to L_G\wedge L_G\to\gamma_2(L_G)\to0$ over $\mathbb F_p$ give the dimensions of the
exterior squares. The diagonal factors $\nabla(G/\gamma_2(G))$ and $\nabla(L_G/\gamma_2(L_G))$ both have
dimension $\binom{d+1}{2}$, as shown in the proof of parts~(1)--(3). Lemmas~\ref{ten} and~\ref{les}
now give the dimensions of the tensor squares and of $J_2$. The intermediate spaces associated with the alternating maps have the same dimensions by (1)--(3).
\end{proof}

Tables~\ref{tab:census} and~\ref{tab:n7} in Section~\ref{sec6} illustrate the dimension formulas of Proposition~\ref{tes}, subject to the computational limitations stated there.

\subsection{\texorpdfstring{$k$}{k}-nilpotent multipliers and \texorpdfstring{$k$}{k}-capability}\label{subsec:higher}
We now allow $G$ to be a finite $p$-group of class at most $c\ge 1$ and exponent dividing $p^a$, where $a\geq 1$. Fix $k\geq 1$ and assume that $t=c+k<p$. Here $c$ bounds the nilpotency class, $k$ is the index of the nilpotent multiplier, and the integer $m$ used below in reduction modulo $p^m$ is independent of the derived dimension in the categories with fixed parameters. We write $L=\mathrm{Lie}(G)$ for the corresponding Lie ring; under the Lazard correspondence, $L$ likewise has class at most $c$ and additive exponent dividing $p^a$. The bound on $t$ allows us to apply the Lazard correspondence to a $k$-central extension of $G$.

Let $X=F/R$ be a free presentation of finite rank in the category of groups, Lie rings, or Lie algebras over $\mathbb F_p$. Put $[R,{}_0F]=R$ and $[R,{}_{i+1}F]=[[R,{}_iF],F]$. Write
\[
 Q_X=F/[R,{}_kF],\qquad \pi_X:Q_X\longrightarrow X,\qquad
 K_X=\ker\pi_X,\qquad D_X=\gamma_{k+1}(Q_X).
\]
Thus $K_X\leq Z_k(Q_X)$. The $k$-nilpotent multiplier and the $k$-epicenter are given by
\[
 \mathcal M^{(k)}(X)=\frac{R\cap\gamma_{k+1}(F)}{[R,{}_kF]}
 \cong K_X\cap D_X,\qquad Z_k^*(X)=\pi_X(Z_k(Q_X)).
\]
For the group multiplier, see~\cite{BurnsEllis1997}. We use subscripts $\mathbb Z$ and $\mathbb F_p$ on the Lie side to distinguish the two choices of free presentation.

Recall that $X$ is $k$-capable if $X\cong H/Z_k(H)$ for some $H$ in the same category. To see why the image above detects $k$-capability, consider any epimorphism $H\to X$ with kernel in $Z_k(H)$. Lifting the free generators gives a map $Q_X\to H$ whose image, together with $Z_k(H)$, generates $H$. A left-normed commutator of length $k+1$ is unchanged if any entry is changed modulo $Z_k(H)$. Indeed, after $i$ entries the two values agree modulo $Z_{k+1-i}(H)$, by induction using $[\gamma_r(H),Z_s(H)]\leq Z_{s-r}(H)$ (with $Z_j(H)=1$ for groups and $Z_j(H)=0$ for Lie rings or Lie algebras when $j\leq 0$). The same argument applies to Lie brackets. Hence the lift sends $Z_k(Q_X)$ into $Z_k(H)$. In particular, if $X=H/Z_k(H)$, then $Z_k^*(X)$ is trivial. Conversely, triviality gives $K_X=Z_k(Q_X)$, hence $X\cong Q_X/Z_k(Q_X)$ is $k$-capable. This also shows that $Z_k^*(X)$ is independent of the presentation, since it is the intersection of the images of $Z_k(H)$ over all such epimorphisms, including $\pi_X$.

\begin{lem}\label{higher:reduction}
Let $X=G$ or $L$, using a free group or a free Lie ring, respectively. Put $P_m(Q)=Q^{p^m}$ in the group case, where $Q^{p^m}$ denotes the subgroup generated by all $p^m$-th powers, and $P_m(Q)=p^mQ$ in the Lie ring case. For all sufficiently large $m\geq a$, the projection $q:Q_X\to\overline Q_X=Q_X/P_m(Q_X)$ induces
\[
 K_X\cap D_X\xrightarrow{\ \sim\ }\ker\overline\pi_X\cap\gamma_{k+1}(\overline Q_X),
 \qquad q^{-1}(Z_k(\overline Q_X))=Z_k(Q_X),
\]
where $\overline\pi_X:\overline Q_X\to X$ is induced by $\pi_X$.
\end{lem}
\begin{proof}
Since $\gamma_{c+1}(F)\leq R$, we have $\gamma_{t+1}(F)\leq[R,{}_kF]$. Thus $Q=Q_X$ has class at most $t$. For $k+1\leq j\leq t$, the factor $\gamma_j(Q)/\gamma_{j+1}(Q)$ is generated by finitely many simple commutators of weight $j$. Here a simple commutator is left-normed, and replacing its first entry by its $p^a$-th power induces multiplication by $p^a$ in this abelian factor. Each is killed by $p^a$ by multilinearity modulo $\gamma_{j+1}(Q)$, since the $p^a$-th power of its first entry lies in $K_X\leq Z_k(Q)$. In the Lie ring case use the $p^a$-multiple of that entry. It follows that $D_X$ is a finite $p$-group in the group case and a finite abelian $p$-group under addition in the Lie ring case.

By Hirsch's residual finiteness theorem for finitely generated nilpotent groups, a single finite quotient of $Q_G$ separates all nonidentity elements of $D_G$ from the identity. This quotient is nilpotent, so projection onto its Sylow $p$-subgroup is still injective on $D_G$. Taking $p^m$ divisible by the exponent of this subgroup gives $P_m(Q_G)\cap D_G=1$. For $Q_L$, since $Q_L$ is finitely generated as a Lie ring of class at most $t$, its underlying additive group is finitely generated, and the same conclusion follows from the decomposition of this additive group into a free part and a finite torsion part.

Now $P_m(Q)\leq K_X$ for $m\geq a$. The projection restricts to an isomorphism from $D_X$ onto $\gamma_{k+1}(\overline Q_X)$, giving the first assertion. The second follows because each commutator testing membership in $Z_k(Q)$ belongs to $D_X$ and vanishes precisely when its image does.
\end{proof}

\begin{lem}\label{higher:free}
Let $F$ and $\mathfrak F$ be the free group and the free Lie ring on the same finite set. Assume $t<p$. For $m\geq 1$, put
\[
 F_m=F/(\gamma_{t+1}(F)F^{p^m}),\qquad
 \mathfrak F_m=\mathfrak F/(\gamma_{t+1}(\mathfrak F)+p^m\mathfrak F).
\]
There is a unique isomorphism $\mathrm{Lie}(F_m)\to\mathfrak F_m$ matching the specified generators. If these generators map to corresponding elements of $G$ and $L$ in free presentations, then for $m\geq a$ this isomorphism induces
\[
 \mathrm{Lie}(Q_G/Q_G^{p^m})\cong Q_L/p^mQ_L
\]
over $L$.
\end{lem}
\begin{proof}
Both objects are finite, since their lower central factors are finitely generated of bounded exponent. The Lazard correspondence for class at most $t<p$ preserves the underlying maps and identifies powers with integral multiples~\cite[Chapter~10]{kh}. In particular, $F_m$ is a finite $p$-group of class at most $t$ and exponent dividing $p^m$, so $\mathrm{Lie}(F_m)$ is a finite Lie ring of class at most $t$ and additive exponent dividing $p^m$. Let $A$ be a finite Lie ring of class at most $t$ and additive exponent dividing $p^m$. Any assignment of the generators to $A$ extends uniquely to a group homomorphism $F_m\to\mathrm{Grp}(A)$ and hence to a Lie ring homomorphism $\mathrm{Lie}(F_m)\to A$. This is the defining universal property of $\mathfrak F_m$, yielding the unique isomorphism matching the specified generators $\mathrm{Lie}(F_m)\xrightarrow{\sim}\mathfrak F_m$. For the exponent-$p$ correspondence and free nilpotent Lie algebras over a field, compare~\cite[Fact~2.13 and Section~4.2.1]{DElbee2025}.

For $m\geq a$, let $R_m$ and $S_m$ be the kernels of $F_m\to G$ and $\mathfrak F_m\to L$. Since these surjections agree on the matched generators, the isomorphism identifies $\mathrm{Lie}(R_m)$ with $S_m$. For a normal subgroup $N$ of a group $H$ in the correspondence, $[N,H]$ is the least normal subgroup modulo which $N$ becomes central. Since the correspondence preserves quotients and commutativity, it identifies $[N,H]$ with $[\mathrm{Lie}(N),\mathrm{Lie}(H)]$. Iterating and using $\gamma_{t+1}(F)\leq[R,{}_kF]$ and its Lie analogue gives the assertion, since
\[
 Q_G/Q_G^{p^m}\cong F_m/[R_m,{}_kF_m],\qquad
 Q_L/p^mQ_L\cong\mathfrak F_m/[S_m,{}_k\mathfrak F_m].
\]
\end{proof}

\begin{thm}\label{higher:multiplier}
Fix $c$ and $k$ in $\mathbb Z_{\ge1}$ with $c+k<p$. Let $G$ be a finite $p$-group of class at most $c$ and let $L=\mathrm{Lie}(G)$. Then:
\begin{enumerate}
\item There is an isomorphism of abelian $p$-groups
\[
 \mathcal M^{(k)}(G)\cong\mathcal M^{(k)}_{\mathbb Z}(L)
\]
natural in $G$ (for homomorphisms of finite $p$-groups of class at most $c$).
\item $\mathrm{Lie}(Z_k^*(G))=Z_{k,\mathbb Z}^*(L)$ inside $L$.
\item $G$ is $k$-capable if and only if $L$ is $k$-capable as a Lie ring.
\end{enumerate}
\end{thm}
\begin{proof}
(1) Choose $m$ as in Lemma~\ref{higher:reduction} for both presentations. Lemma~\ref{higher:free} identifies the kernels of the two projections and their respective $(k+1)$st lower central terms under the correspondence. Thus the comparison on $K_G\cap D_G$ is obtained by projection, the identification preserving the generators, and the inverse of the projection on $K_L\cap D_L$. On these intersections the group law is Lie addition, since $[Z_k(\overline Q_X),\gamma_{k+1}(\overline Q_X)]$ is trivial.

For naturality, take one free generator for each element of the underlying set on both sides. A homomorphism $f:G\to H$ lifts on both sides by sending the generator indexed by $g$ to the one indexed by $f(g)$. These lifts induce the usual maps on the multipliers, independently of the lifts, since changing them modulo the target kernel in $Z_k(Q_H)$ leaves all commutators of length at least $k+1$ unchanged. Choose a common $m$ sufficiently large for both $G$ and $H$ (in particular, $m\ge\max\{a_G,a_H\}$ where $\exp(G)\mid p^{a_G}$ and $\exp(H)\mid p^{a_H}$). The identifications in Lemma~\ref{higher:free} commute with the lifts and with reduction from any larger $m$, as is seen on generators. The isomorphisms of Lemma~\ref{higher:reduction} are induced by projection, so the comparison is independent of $m$ and commutes with $f$.

(2) The correspondence preserves centers and quotients, hence each term of the upper central series by induction. In Lemma~\ref{higher:free} it therefore identifies the two $k$th centers. By Lemma~\ref{higher:reduction} their images in $G$ and $L$ are exactly the two $k$-epicenters.

(3) The criterion above identifies $k$-capability with the triviality of the $k$-epicenter. By (2), one epicenter is trivial exactly when the other is trivial, giving the equivalence.
\end{proof}

\begin{cor}\label{higher:field}
If $G$ has exponent $p$ and $c+k<p$, then
\[
 \mathcal M^{(k)}(G)\cong\mathcal M^{(k)}_{\mathbb F_p}(L)
 \quad\text{naturally as $\mathbb F_p$-vector spaces},\qquad
 \mathrm{Lie}(Z_k^*(G))=Z_{k,\mathbb F_p}^*(L).
\]
Thus $G$ is $k$-capable if and only if $L$ is $k$-capable as an $\mathbb F_p$-Lie algebra.
\end{cor}
\begin{proof}
Write $L=\mathfrak F/S$ over $\mathbb Z$ and put $E=\mathfrak F/[S,{}_k\mathfrak F]$ and $D=\gamma_{k+1}(E)$. Since $p\mathfrak F\subseteq S$, multilinearity gives $pD=0$. Also $E/D\cong\mathfrak F/\gamma_{k+1}(\mathfrak F)$ (since $[S,{}_k\mathfrak F]\subseteq\gamma_{k+1}(\mathfrak F)$) is torsion-free by the Hall basis theorem. Thus $pe\in D$ implies $e\in D$, whence $pe=0$. Consequently $pE\cap D=0$ and $pE$ lies in the kernel of $E\to L$. The last step of Lemma~\ref{higher:reduction} now applies with $m=1$ on the Lie side. The quotient $E/pE$ is precisely the one obtained from the free Lie algebra $\mathfrak F/p\mathfrak F$ with relation ideal $S/p\mathfrak F$. Indeed, the universal property of the free Lie ring gives the universal property of $\mathfrak F/p\mathfrak F$ for Lie algebras over $\mathbb F_p$, and the image of $[S,{}_k\mathfrak F]$ under reduction is $[S/p\mathfrak F,{}_k(\mathfrak F/p\mathfrak F)]$. Reduction commutes with the lifted maps, and $pD=0$ implies that both multipliers have exponent dividing $p$ (hence are $\mathbb F_p$-vector spaces), so both claims follow from Theorem~\ref{higher:multiplier}(1)--(2).
\end{proof}

For the groups of class two considered above, the bound is $k+2<p$. This is a sufficient bound for the method using free $k$-central extensions, not a claim that the comparison fails at the boundary. For $B\in\mathcal{ALT}_p$ the free presentation $F/R_B\cong L_B$, where $F=\mathfrak F(U)$, of Theorem~A(3), together with the invariant definitions in Definitions~\ref{alt:def:higher} and~\ref{alt:def:epicenter} and Theorems~C and~D, identifies the $c$-nilpotent multipliers and epicenters for alternating maps and Lie algebras. Under the identification of $W$ with $0\oplus W$, Corollary~\ref{higher:field} therefore gives, for $k+2<p$,
\[
\mathcal M^{(k)}(G_B)\cong\mathcal M^{(k)}(B)\cong\mathcal M^{(k)}_{\mathbb F_p}(L_B),
\]
and $Z_k^*(G_B)\cong Z_k^*(B)\cong Z_{k,\mathbb F_p}^*(L_B)$ under the corresponding realizations. Moreover, $G_B$ is $k$-capable if and only if $B$ is $k$-capable if and only if $L_B$ is $k$-capable.
In particular, the comparison for $k=2$ holds for $p\geq 5$. For $k=1$ and $p=3$, Theorem~\ref{lllf} gives the objectwise comparison of Schur multipliers and epicenters by a separate argument.

\subsection{Proof of Theorem G}\label{subsec:proof-G}
We now combine the invariant formulas of Section~\ref{sec3} with the comparisons established above in Section~\ref{sec5} to prove Theorem~G.

\begin{proof}[Proof of Theorem G]
Fix $G\in\mathcal{EX}_p(n,m)$, where $p$ is an odd prime, and let $B_G\in\mathcal{ALT}_p(n-m,m)$ and $L_G=L_{B_G}\in\mathcal{N}_2(n,m,p)$ be the associated alternating bilinear map and Lie algebra.

\medskip\noindent\textit{(1) Automorphism groups.}
Theorem~\ref{thm:automorphism-equivalence} establishes the group isomorphisms
\[
\operatorname{Aut}(G)\cong\operatorname{Aut}_{+}(B_G)\cong\operatorname{Aut}(L_G).
\]

\medskip\noindent\textit{(2)--(7) Schur multipliers, tensor and exterior squares, commutator kernels, epicenters, and capability.}
For every odd prime $p$, Theorem~\ref{lllf}(1)--(2) yields the isomorphisms of vector spaces over $\mathbb F_p$
\[
\mathcal M(G)\cong\mathcal M(B_G)\cong\mathcal M(L_G)
\qquad\text{and}\qquad
Z^*(G)\cong Z^*(B_G)\cong Z^*(L_G),
\]
proving (2) and (6). Proposition~\ref{tes}(1)--(3) gives the isomorphisms of vector spaces over $\mathbb F_p$
\[
G\otimes G\cong\mathcal T(B_G)\cong L_G\otimes L_G,\quad
G\wedge G\cong\mathcal E(B_G)\cong L_G\wedge L_G,\quad
J_2(G)\cong J_2(B_G)\cong J_2(L_G),
\]
proving (3)--(5). Corollary~\ref{cor:capability-correspondence}(1) (from Theorem~\ref{lllf}(2)) gives the capability equivalence in (7).

\medskip\noindent\textit{(8)--(10) $k$-nilpotent multipliers, $k$-epicenters, and $k$-capability.}
Now let $k\ge 1$ satisfy $k+2<p$. Since $G$ has nilpotency class $2$ and exponent $p$, Theorem~\ref{thm:lazard-realization}(1) gives an isomorphism of $\mathbb F_p$-Lie algebras $\mathrm{Lie}(G)\cong L_G$, and Corollary~\ref{higher:field} (with $c=2$) yields
\[
\mathcal M^{(k)}(G)\cong\mathcal M^{(k)}_{\mathbb F_p}(L_G)
\qquad\text{and}\qquad
\mathrm{Lie}(Z_k^*(G))\cong Z_{k,\mathbb F_p}^*(L_G)
\]
as $\mathbb F_p$-vector spaces, together with the equivalence that $G$ is $k$-capable if and only if $L_G$ is $k$-capable as an $\mathbb F_p$-Lie algebra. Applying Theorems~C and~D to $B_G$ (whose codomain $W_G=\gamma_2(G)$ has dimension $m\ge 1$, so $W_G\ne 0$) gives $\mathcal M^{(k)}(B_G)\cong\mathcal M^{(k)}_{\mathbb F_p}(L_G)$ and $Z_{k,\mathbb F_p}^*(L_G)=0\oplus Z_k^*(B_G)\subseteq\gamma_2(L_G)$, with $L_G$ $k$-capable if and only if $B_G$ is $k$-capable. In particular, $Z_k^*(G)\le\gamma_2(G)$ is central and elementary abelian, so the group product on $Z_k^*(G)$ coincides with Lie addition in $\mathrm{Lie}(G)$ and the identification $Z_k^*(G)\cong Z_k^*(B_G)\cong Z_k^*(L_G)$ is an isomorphism of $\mathbb F_p$-vector spaces. Combining these identifications establishes (8)--(10).
\end{proof}

Tables~\ref{tab:census} and~\ref{tab:n7} illustrate the comparisons in Theorem~G(2)--(7), while Table~\ref{tab:aut} illustrates Theorem~G(1). These tables do not test the comparisons of $k$-nilpotent multipliers, $k$-epicenters, and $k$-capability in parts~(8)--(10).

\subsection{Applications to rank-two \texorpdfstring{$p$}{p}-groups}
  By Corollary~\ref{cor:capability-correspondence}, every capable special $p$-group of rank two in $\mathcal{EX}_p(n,2)$ has a corresponding capable generalized Heisenberg Lie algebra of rank two. We identify the corresponding Lie algebras. \par

\begin{lem}\label{core}
With the notation and assumptions of Lemmas~\ref{sp} and~\ref{he}, the Lie algebras associated with the capable special $p$-groups of rank two satisfy
\begin{align*}
L_{G_1}=L_{\Phi_4(15)}&\cong L_{5,8},\\
L_{G_2}=L_{\Phi_{12}(16)}&\cong H(1)\oplus H(1)\cong L_{6,22}(1),\\
L_{G_3}=L_{\Phi_{13}(16)}&\cong L_{6,22}(0),\\
L_{G_4}=L_{\Phi_{15}(16)}&\cong L_{6,22}(t),\\
L_{G_5}=L_T&\cong L_1,
\end{align*}
where $t$ is a quadratic nonresidue modulo $p$. Here $t$ is the local parameter of the rank-two classification.
\end{lem}

\begin{proof}
By construction, $L_{G_i}=L_{B_{G_i}}$, so the Lie brackets of the associated
Lie algebras are given by the commutator maps of the groups in
Lemma~\ref{sp}. We apply this identification to the
chosen generators.

For $G_1$, the ordered basis $(a,a_1,a_2,-b_1,-b_2)$ gives the defining relations of $L_{5,8}$.

For $G_2\cong E_1\times E_1$, the corresponding Lie algebra is $H(1)\oplus H(1)$. To identify this Lie algebra with $L_{6,22}(1)$, consider the defining relations
\([x_1,x_2]=[x_3,x_4]=x_5,\qquad [x_1,x_3]=[x_2,x_4]=x_6\).
Define
\[
\begin{aligned}
u_1&=x_1+x_4, &v_1&=x_3-x_2, &z_1&=2(x_6-x_5),\\
u_2&=x_4-x_1, &v_2&=x_2+x_3, &z_2&=-2(x_5+x_6).
\end{aligned}
\]
Since $p$ is odd, these elements form a basis. Their only nonzero brackets are
\([u_1,v_1]=z_1,\qquad [u_2,v_2]=z_2\).
More explicitly, the defining relations give $[u_1,v_1]=2(x_6-x_5)$ and $[u_2,v_2]=-2(x_5+x_6)$, and the mixed brackets satisfy
\[
[u_1,u_2]=[v_1,v_2]=[u_1,v_2]=[u_2,v_1]=0.
\]
All brackets involving $z_1$ or $z_2$ vanish because $x_5$ and $x_6$ are central.
Consequently,
\(L_{6,22}(1)\cong H(1)\oplus H(1)\).
This identification also agrees with the classification of six-dimensional nilpotent Lie algebras given by de Graaf~\cite{deGraaf}.

For $G_3$, the ordered basis $(a_1,a_3,a_4,-a_2,b_1,b_2)$ yields
\([x_1,x_2]=[x_3,x_4]=x_5,\qquad [x_1,x_3]=x_6\),
which is the defining multiplication table of $L_{6,22}(0)$. Using the same ordering for $G_4$, the additional relation $[a_2,a_3]=b_2^t$ yields
\([x_2,x_4]=t x_6\).
Hence $L_{G_4}\cong L_{6,22}(t)$.

Finally, for $G_5$, the ordered basis $(a_2,a_3,a_4,a_5,-a_1,b_2,b_1)$ gives
\([x_1,x_2]=[x_3,x_4]=x_6,\qquad [x_1,x_5]=[x_2,x_3]=x_7\),
which coincides with the defining relations of $L_1$ in Lemma~\ref{he}. This completes the proof.
\end{proof}
Table~\ref{tab:named} records the corresponding named groups and Lie algebras from Lemma~\ref{core}.
The Lie algebra $H(1)\oplus H(1)$ is capable by \cite[Lemma~2.6 and Theorem~4.11]{johari5}, in accordance with the capability of $G_2$.
The Schur multiplier, the exterior square, and the tensor square of the capable generalized Heisenberg Lie algebras of rank two were previously determined; see \cite[Proposition~1.12 and Theorem~2.14]{j1n}. By Proposition~\ref{tes}, a group $G$ and its Lie algebra $L_G$ have isomorphic invariants, so the same values hold for the corresponding groups. We state them as an application of the equivalence.
For the finite-field forms considered here, the multiplier dimensions can also be compared after extension to an algebraic closure, since the Chevalley--Eilenberg chain complex commutes with extension of scalars.

In the following rank-two results, $\mathbb Z_p^{(r)}$ denotes the elementary abelian group of order $p^r$.
\begin{prop}\label{prop:capable-rank-two-invariants}
    Let $G\in \mathcal{EX}_p(n,2)$ be a capable special $p$-group of rank two. Then we have the following results:
\begin{enumerate}
    \item  If $G \cong G_1$, then  $\mathcal{M}(G) \cong \mathbb{Z}_p^{(6)}$,
$G \wedge G \cong \mathbb{Z}_p^{(8)}$, $G \otimes G \cong \mathbb{Z}_p^{(14)}$, and
$J_2(G) \cong \mathbb{Z}_p^{(12)}$.
\item  If $G \cong G_i$ for some $i$ with $2 \le i \le 4$, then 
$\mathcal{M}(G) \cong \mathbb{Z}_p^{(8)}$, $G \wedge G \cong \mathbb{Z}_p^{(10)}$,
$G \otimes G \cong \mathbb{Z}_p^{(20)}$, and
$J_2(G) \cong \mathbb{Z}_p^{(18)}$.
\item  If $G \cong G_5$, then $\mathcal{M}(G) \cong \mathbb{Z}_p^{(9)}$,
$G \wedge G \cong \mathbb{Z}_p^{(11)}$, $G \otimes G \cong \mathbb{Z}_p^{(26)}$, and
$J_2(G) \cong \mathbb{Z}_p^{(24)}$.

\end{enumerate}

\end{prop}
\begin{proof}
By Lemma~\ref{sp}, $G$ is isomorphic to one of $G_1,\ldots,G_5$, and Lemma~\ref{core} identifies the corresponding Lie algebras. Lemma~\ref{mca1} and Theorem~\ref{lllf}(1) therefore give the following dimensions, which are used in Proposition~\ref{tes}:
\[
\begin{array}{c|ccc}
\text{Group}&n&d=n-2&r=\dim_{\mathbb{F}_p}\mathcal{M}(G)\\ \hline
G_1&5&3&6\\
G_2,G_3,G_4&6&4&8\\
G_5&7&5&9
\end{array}
\]
In each case $m=2$, so the dimension identities in
Proposition~\ref{tes} read $r+2$, $r+2+\binom{d+1}{2}$, and
$r+\binom{d+1}{2}$ for $G\wedge G$, $G\otimes G$, and $J_2(G)$.
Applied to $(d,r)=(3,6),(4,8),(5,9)$, they give
respectively $(8,14,12)$, $(10,20,18)$, and $(11,26,24)$. Lemma~\ref{ten}
then identifies these elementary abelian $p$-groups by their
dimensions.
\end{proof}
For noncapable Lie algebras of class two with a derived subalgebra of dimension two, the Schur multiplier was previously determined in \cite[Theorem~2.5]{j1n}, and the tensor square in \cite[Corollary~2.10]{j1n}. By Proposition~\ref{tes}, the same values hold for the corresponding groups. We state them as an application of the equivalence.
For Lie algebras, $L\cong H\oplus A(k)$ with $Z^*(L)=Z^*(H)$ by \cite[Theorem~2.7]{johari5}, so $L$ is noncapable if and only if its generalized Heisenberg factor $H$ is noncapable.
For noncapable groups we use the decomposition of Section~\ref{sec2} into a special direct factor and an elementary abelian factor to recover the dimensions of these invariants.
\begin{prop}\label{prop:noncapable-rank-two-invariants}
    Let  $G\in \mathcal{EX}_p(n,2)$ be a noncapable $p$-group. Then exactly one of the following holds:
\begin{enumerate}
    \item  $\mathcal{M}(G) \cong \mathbb{Z}_p^{(\frac{1}{2}(n-3)(n-2)-2)}$,
$G \wedge G \cong \mathbb{Z}_p^{(\frac{1}{2}(n-3)(n-2))}$,
$G \otimes G \cong \mathbb{Z}_p^{((n-2)^2)}$, and
$J_2(G) \cong \mathbb{Z}_p^{((n-2)^2-2)}$.
\item  $\mathcal{M}(G) \cong \mathbb{Z}_p^{(\frac{1}{2}(n-3)(n-2))}$,
$G \wedge G \cong \mathbb{Z}_p^{(\frac{1}{2}(n-3)(n-2)+2)}$,
$G \otimes G \cong \mathbb{Z}_p^{(n^2 - 4n + 6)}$, and
$J_2(G) \cong \mathbb{Z}_p^{((n-2)^2)}$.
\end{enumerate}
\end{prop}
\begin{proof}
Since $G$ has exponent $p$, its center is elementary abelian.
By the factorization recalled in Section~\ref{sec2} (see \cite[Proposition~3.8]{mazur}), we may write
$G\cong H\times E$, where $H$ is a special $p$-group of
exponent $p$ and rank two (since $\gamma_2(H)=\gamma_2(G)\cong\mathbb Z_p^{(2)}$), and
$E\cong\mathbb{Z}_p^{(k)}$ is elementary abelian, possibly trivial. Here $k=\dim_{\mathbb F_p}E$ is a local parameter, independent of the index of the nilpotent multiplier. Put $h=\log_p|H|$, so that $n=h+k$. Let $U_0=H/\gamma_2(H)$, $V=E$, and $W=\gamma_2(H)=\gamma_2(G)$. Thus $\dim U_0=h-2$ and $\dim V=k$, while the alternating commutator map of $G$ is the extension of $B_H:U_0\times U_0\to W$ to $U_0\oplus V$, with all brackets involving $V$ equal to zero.

The generators defining $X_B$ show that
\[
X_{B_G}=X_{B_H}\oplus(V\otimes_{\mathbb F_p} W)
\subseteq (U_0\oplus V)\otimes_{\mathbb F_p} W.
\]
Indeed, triples from $U_0$ generate $X_{B_H}$, while
triples $(v,u_1,u_2)$ with $v\in V$ and $u_i\in U_0$
give $v\otimes_{\mathbb F_p} B_H(u_1,u_2)$. These span $V\otimes_{\mathbb F_p} W$, since the values of $B_H$ span $W$.
Triples with at least two entries in $V$ contribute zero because the extended commutator map vanishes whenever one of its arguments belongs to $V$. By trilinearity, these cases account for all generators of $X_{B_G}$.
The two summands lie in complementary tensor factors.
Consequently, Proposition~\ref{50} identifies $Z^*(G)$ and $Z^*(H)$ with the same subspace of $W$. Since $G$ is noncapable, so is $H$. Since $H$ is special, $Z(H)=\gamma_2(H)$, so $B_H$ has trivial radical. The center of $L_{B_H}=U_0\oplus W$ is the radical of $B_H$ together with $W$, hence $Z(L_H)=\{0\}\oplus W=\gamma_2(L_H)$, and $L_H$ is a generalized Heisenberg Lie algebra of rank two. It is noncapable by Theorem~\ref{lllf}(2).

By Lemma~\ref{mca} and Theorem~\ref{lllf}(1),
\[
\dim\mathcal{M}(H)\in\left\{\frac{(h-3)(h-2)}{2}-2,\ \frac{(h-3)(h-2)}{2}\right\}.
\]
Furthermore, the decomposition $U_G=U_0\oplus V$, together with $X_{B_G}=X_{B_H}\oplus(V\otimes_{\mathbb F_p} W)$ (so that $(U_G\otimes_{\mathbb F_p} W)/X_{B_G}\cong (U_0\otimes_{\mathbb F_p} W)/X_{B_H}$) and the multiplier formula~\eqref{eqqm}, gives
\[
\dim\mathcal{M}(G)=\dim\mathcal{M}(H)+k(h-2)+\binom{k}{2}.
\]
Indeed, the additional summands come from $U_0\otimes_{\mathbb F_p} V$ and $\bigwedge^2V$ in $\bigwedge^2(U_0\oplus V)$, on which the commutator map vanishes. Using $n=h+k$, the identity
\[
\frac{(h-3)(h-2)}{2}+k(h-2)+\binom{k}{2}=\frac{(n-3)(n-2)}{2}
\]
shows that
\[
r:=\dim\mathcal{M}(G)\in\left\{\frac{(n-3)(n-2)}{2}-2,\ \frac{(n-3)(n-2)}{2}\right\}.
\]
Take $d=n-2$ and $m=2$ in Proposition~\ref{tes}. Substituting
the two values of $r$ gives precisely the dimensions in (1)
and (2). By Lemma~\ref{ten}, these dimensions determine the
respective elementary abelian $p$-groups.
\end{proof}

Tables~\ref{tab:n7} and~\ref{tab:samples} illustrate Propositions~\ref{prop:capable-rank-two-invariants} and~\ref{prop:noncapable-rank-two-invariants} where their hypotheses hold. The capable proposition applies only to special groups; the sampled Lie algebra values are compared through the corresponding invariant formulas.

\section{Computations}\label{sec6}
The computations illustrate the correspondence of isomorphism classes in Theorem~F and the comparisons of algebraic invariants in Theorems~B, E, and G, independently of their proofs. We used GAP~\cite{GAP} 4.16.1 with HAP~\cite{HAP} 1.78, SmallGrp~\cite{SmallGrp} 1.7.0, AutPGrp~\cite{AutPGrp} 1.12.0, Polycyclic~\cite{Polycyclic} 2.18, and LieAlgDB~\cite{LieAlgDB} 2.3.1. Lie algebra invariants were computed using the Chevalley--Eilenberg complex and compared with HAP; group invariants were computed separately where feasible. Throughout this section, $G'=\gamma_2(G)$, $d=\dim_{\mathbb F_p}(G/G')$, $m=\dim_{\mathbb F_p}G'$, and $n=d+m$. Appendix~\ref{app:gap} gives the GAP programs. The formulas for nilpotent multipliers and indexed epicenters in Theorems~C, D, and G(8)--(10) are not tested here.

\subsection{Group identification and orbit enumeration}\label{subsec:orbits}
Table~\ref{tab:named} illustrates Theorem~F and the classifications in Lemmas~\ref{sp}, \ref{he}, and~\ref{core} for $p=3,5$. The columns for $p=3,5$ give SmallGrp identifiers $(|G|,k)$, where $k$ is the library index. The groups $G_1,\ldots,G_5=T$ follow the notation of Lemma~\ref{core}, and $t$ is a quadratic nonresidue in $\mathbb F_p$. Here $E_1$ is extraspecial of order $p^3$ and exponent $p$, $E_2$ is extraspecial of order $p^5$ and exponent $p$, and $F_3$ is the free group on three generators in the variety of groups of class at most two and exponent $p$. Its Lie algebra $L_{6,26}$ is free of class at most two on three generators. The invariant data (dimensions, ranks of alternating forms, multiplier and exterior square dimensions, center, and capability, supplemented by group center and automorphism orders) agree in all 16 cases. Direct isomorphism tests were performed for orders at most $729$; larger identifications rely on matching these data within the tested library.

\begin{table}[H]
\caption{Named groups and their associated Lie algebras.}\label{tab:named}
\centering\small\setlength{\tabcolsep}{4pt}
\begin{tabular}{lllllcc}
\toprule
$G$ & Name in~\cite{j} & $p=3$ & $p=5$ & $L_G$ & $\dim\mathcal M(L_G)$ & capable\\
\midrule
$E_1$ & -- & $(27,3)$ & $(125,3)$ & $H(1)$ & 2 & yes \\
$E_2$ & -- & $(243,65)$ & $(3125,75)$ & $H(2)$ & 5 & no \\
$G_1$ & $\Phi_4(15)$ & $(243,37)$ & $(3125,45)$ & $L_{5,8}$ & 6 & yes \\
$G_2$ & $\Phi_{12}(16)$ & $(729,453)$ & $(15625,240)$ & $L_{6,22}(1)\cong H(1)\oplus H(1)$ & 8 & yes \\
$G_3$ & $\Phi_{13}(16)$ & $(729,440)$ & $(15625,258)$ & $L_{6,22}(0)$ & 8 & yes \\
$G_4$ & $\Phi_{15}(16)$ & $(729,469)$ & $(15625,276)$ & $L_{6,22}(t)$ & 8 & yes \\
$G_5=T$ & -- & $(2187,9111)$ & $(78125,34051)$ & $L_1$ & 9 & yes \\
$F_3$ & -- & $(729,122)$ & $(15625,220)$ & $L_{6,26}$ & 8 & yes \\
\bottomrule
\end{tabular}
\end{table}

Table~\ref{tab:orbits} illustrates the bijection of isomorphism classes in Theorem~F by comparing $\mathrm{GL}(d,p)$ orbits of $m$-dimensional subspaces of $\bigwedge^2((\mathbb F_p^d)^*)$ with SmallGrp classes. The counts and sets of identifiers agree for all thirteen triples tested. The case $(5,5,1)$ was omitted because of the size of the orbit enumeration. Matching invariant data is not a general isomorphism criterion.

\begin{table}[H]
\caption{Orbit counts and SmallGrp identifiers.}\label{tab:orbits}
\centering\small
\begin{tabular}{ccccccl}
\toprule
$p$ & $d$ & $m$ & $|G|$ & orbits & Library classes & Library identifiers\\
\midrule
3 & 2 & 1 & $3^3$ & 1 & 1 & 3 \\
3 & 3 & 1 & $3^4$ & 1 & 1 & 12 \\
3 & 3 & 2 & $3^5$ & 1 & 1 & 37 \\
3 & 3 & 3 & $3^6$ & 1 & 1 & 122 \\
3 & 4 & 1 & $3^5$ & 2 & 2 & 62, 65 \\
3 & 4 & 2 & $3^6$ & 4 & 4 & 425, 440, 453, 469 \\
3 & 5 & 1 & $3^6$ & 2 & 2 & 498, 501 \\
5 & 2 & 1 & $5^3$ & 1 & 1 & 3 \\
5 & 3 & 1 & $5^4$ & 1 & 1 & 12 \\
5 & 3 & 2 & $5^5$ & 1 & 1 & 45 \\
5 & 3 & 3 & $5^6$ & 1 & 1 & 220 \\
5 & 4 & 1 & $5^5$ & 2 & 2 & 72, 75 \\
5 & 4 & 2 & $5^6$ & 4 & 4 & 92, 240, 258, 276 \\
\bottomrule
\end{tabular}
\end{table}

\subsection{Invariants of groups and Lie algebras}\label{subsec:census}
Table~\ref{tab:census} illustrates the comparisons in Theorem~G(2)--(7) and Proposition~\ref{tes} for all 24 groups of class two and exponent $p$ of order at most $p^6$, for $p=3,5$. Write $M_L=\dim_{\mathbb F_p}\mathcal M(L_G)$, $e_L=\dim_{\mathbb F_p}(L_G\wedge L_G)$, $e_G=\log_p|G\wedge G|$, $t_G=\log_p|G\otimes G|$, and $j_G=\log_p|J_2(G)|$. Lie algebra values were checked for all 24 groups, group invariants for 22, and group multipliers directly for 17 (orders at most $3125$). The available group exterior square values agree with $e_L$. Here $A(k)$ denotes the abelian Lie algebra of dimension $k$. Dashes indicate omitted group computations for $(15625,220)$ and $(15625,276)$ because of computational resource limits. All available comparisons agree with the corresponding formulas.

\begin{table}[H]
\caption{Invariants of groups of class two and exponent $p$ of order at most $p^6$.}\label{tab:census}
\centering\small\setlength{\tabcolsep}{3pt}
\begin{tabular}{clllccccccc}
\toprule
$p$ & $\mathrm{SmallGroup}$ & $G$ & $L_G$ & $d$ & $m$ & $M_L$ & $e_L$ & $t_G$ & $j_G$ & capable\\
\midrule
3 & $(27,3)$ & $E_1$ & $H(1)$ & 2 & 1 & 2 & 3 & 6 & 5 & yes \\
3 & $(81,12)$ & $E_1\times\mathbb Z_p^{(1)}$ & $H(1)\oplus A(1)$ & 3 & 1 & 4 & 5 & 11 & 10 & yes \\
3 & $(243,37)$ & $G_1$ & $L_{5,8}$ & 3 & 2 & 6 & 8 & 14 & 12 & yes \\
3 & $(243,62)$ & $E_1\times\mathbb Z_p^{(2)}$ & $H(1)\oplus A(2)$ & 4 & 1 & 7 & 8 & 18 & 17 & yes \\
3 & $(243,65)$ & $E_2$ & $H(2)$ & 4 & 1 & 5 & 6 & 16 & 15 & no \\
3 & $(729,122)$ & $F_3$ & $L_{6,26}$ & 3 & 3 & 8 & 11 & 17 & 14 & yes \\
3 & $(729,425)$ & $G_1\times\mathbb Z_p^{(1)}$ & $L_{5,8}\oplus A(1)$ & 4 & 2 & 9 & 11 & 21 & 19 & yes \\
3 & $(729,440)$ & $G_3$ & $L_{6,22}(0)$ & 4 & 2 & 8 & 10 & 20 & 18 & yes \\
3 & $(729,453)$ & $G_2$ & $L_{6,22}(1)$ & 4 & 2 & 8 & 10 & 20 & 18 & yes \\
3 & $(729,469)$ & $G_4$ & $L_{6,22}(t)$ & 4 & 2 & 8 & 10 & 20 & 18 & yes \\
3 & $(729,498)$ & $E_1\times\mathbb Z_p^{(3)}$ & $H(1)\oplus A(3)$ & 5 & 1 & 11 & 12 & 27 & 26 & yes \\
3 & $(729,501)$ & $E_2\times\mathbb Z_p^{(1)}$ & $H(2)\oplus A(1)$ & 5 & 1 & 9 & 10 & 25 & 24 & no \\
5 & $(125,3)$ & $E_1$ & $H(1)$ & 2 & 1 & 2 & 3 & 6 & 5 & yes \\
5 & $(625,12)$ & $E_1\times\mathbb Z_p^{(1)}$ & $H(1)\oplus A(1)$ & 3 & 1 & 4 & 5 & 11 & 10 & yes \\
5 & $(3125,45)$ & $G_1$ & $L_{5,8}$ & 3 & 2 & 6 & 8 & 14 & 12 & yes \\
5 & $(3125,72)$ & $E_1\times\mathbb Z_p^{(2)}$ & $H(1)\oplus A(2)$ & 4 & 1 & 7 & 8 & 18 & 17 & yes \\
5 & $(3125,75)$ & $E_2$ & $H(2)$ & 4 & 1 & 5 & 6 & 16 & 15 & no \\
5 & $(15625,38)$ & $E_1\times\mathbb Z_p^{(3)}$ & $H(1)\oplus A(3)$ & 5 & 1 & 11 & 12 & 27 & 26 & yes \\
5 & $(15625,92)$ & $G_1\times\mathbb Z_p^{(1)}$ & $L_{5,8}\oplus A(1)$ & 4 & 2 & 9 & 11 & 21 & 19 & yes \\
5 & $(15625,124)$ & $E_2\times\mathbb Z_p^{(1)}$ & $H(2)\oplus A(1)$ & 5 & 1 & 9 & 10 & 25 & 24 & no \\
5 & $(15625,220)$ & $F_3$ & $L_{6,26}$ & 3 & 3 & 8 & 11 & -- & -- & yes \\
5 & $(15625,240)$ & $G_2$ & $L_{6,22}(1)$ & 4 & 2 & 8 & 10 & 20 & 18 & yes \\
5 & $(15625,258)$ & $G_3$ & $L_{6,22}(0)$ & 4 & 2 & 8 & 10 & 20 & 18 & yes \\
5 & $(15625,276)$ & $G_4$ & $L_{6,22}(t)$ & 4 & 2 & 8 & 10 & -- & -- & yes \\
\bottomrule
\end{tabular}
\end{table}

Table~\ref{tab:n7} illustrates the available comparisons in Theorem~G(2)--(7), Proposition~\ref{tes}, and the rank two formulas in Propositions~\ref{prop:capable-rank-two-invariants} and~\ref{prop:noncapable-rank-two-invariants}, where applicable. Nine representatives obtained by the stabilizer procedure for groups of order $3^7$ with derived subgroup of order $3^2$ were grouped into six sets of invariant data. The column Multiplicity records multiplicities, not numbers of isomorphism classes; this is not a complete census. The identifier is $(2187,k)$. The group $H$ corresponds to the Lie algebra $L_H$ with nonzero brackets $[x_1,x_2]=z_1$, $[x_2,x_5]=z_2$, and $[x_3,x_4]=z_2$, up to antisymmetry, with $z_1,z_2$ forming a basis of the central derived subalgebra and all other basis brackets zero. No group multiplier was computed directly for this table.

\begin{table}[H]
\caption{Invariants of selected groups of order $3^7$ with derived subgroup of order $3^2$.}\label{tab:n7}
\centering\small\setlength{\tabcolsep}{4pt}
\begin{tabular}{cclllccccc}
\toprule
$k$ & Multiplicity & $G$ & $L_G$ & special & capable & $M_L$ & $e_G$ & $t_G$ & $j_G$\\
\midrule
9106 & 1 & $G_1\times\mathbb Z_3^{(2)}$ & $L_{5,8}\oplus A(2)$ & no & yes & 13 & 15 & 30 & 28 \\
9107 & 2 & $G_2\times\mathbb Z_3^{(1)}$ & $L_{6,22}(1)\oplus A(1)$ & no & yes & 12 & 14 & 29 & 27 \\
9110 & 2 & $H$ & $L_H$ & yes & no & 10 & 12 & 27 & 25 \\
9108 & 2 & $G_3\times\mathbb Z_3^{(1)}$ & $L_{6,22}(0)\oplus A(1)$ & no & yes & 12 & 14 & 29 & 27 \\
9111 & 1 & $G_5$ & $L_1$ & yes & yes & 9 & 11 & 26 & 24 \\
9109 & 1 & $G_4\times\mathbb Z_3^{(1)}$ & $L_{6,22}(t)\oplus A(1)$ & no & yes & 12 & 14 & 29 & 27 \\
\bottomrule
\end{tabular}
\end{table}

\subsection{Automorphisms and additional samples}\label{subsec:aut}
Table~\ref{tab:aut} compares automorphism group orders for 22 groups, illustrating Theorems~E and G(1). The cases $(15625,38)$ and $(15625,124)$ were omitted because of the size of the orbit enumeration. The Lie algebra order is obtained from $|\operatorname{Aut}(L_G)|=p^{dm}|\operatorname{Aut}(B_G)|$, using the stabilizer of the space of alternating forms in $\mathrm{GL}(d,p)$. All computed orders agree with those of the corresponding groups. Separately, the Lazard operations of Theorem~\ref{thm:lazard-realization} were checked on 40 random pairs per group, and bijectivity was checked for orders at most $729$.

\begin{table}[H]
\caption{Automorphism group orders.}\label{tab:aut}
\centering\small\setlength{\tabcolsep}{4pt}
\begin{tabular}{clcccrr}
\toprule
$p$ & $\mathrm{SmallGroup}$ & $G$ & $d$ & $m$ & $|\operatorname{Aut}(G)|$ & $|\operatorname{Aut}(L_G)|$\\
\midrule
3 & $(27,3)$ & $E_1$ & 2 & 1 & 432 & 432 \\
3 & $(81,12)$ & $E_1\times\mathbb Z_p^{(1)}$ & 3 & 1 & 23328 & 23328 \\
3 & $(243,37)$ & $G_1$ & 3 & 2 & 629856 & 629856 \\
3 & $(243,62)$ & $E_1\times\mathbb Z_p^{(2)}$ & 4 & 1 & 15116544 & 15116544 \\
3 & $(243,65)$ & $E_2$ & 4 & 1 & 8398080 & 8398080 \\
3 & $(729,122)$ & $F_3$ & 3 & 3 & 221079456 & 221079456 \\
3 & $(729,425)$ & $G_1\times\mathbb Z_p^{(1)}$ & 4 & 2 & 306110016 & 306110016 \\
3 & $(729,440)$ & $G_3$ & 4 & 2 & 51018336 & 51018336 \\
3 & $(729,453)$ & $G_2$ & 4 & 2 & 30233088 & 30233088 \\
3 & $(729,469)$ & $G_4$ & 4 & 2 & 75582720 & 75582720 \\
3 & $(729,498)$ & $E_1\times\mathbb Z_p^{(3)}$ & 5 & 1 & 95506324992 & 95506324992 \\
3 & $(729,501)$ & $E_2\times\mathbb Z_p^{(1)}$ & 5 & 1 & 4081466880 & 4081466880 \\
5 & $(125,3)$ & $E_1$ & 2 & 1 & 12000 & 12000 \\
5 & $(625,12)$ & $E_1\times\mathbb Z_p^{(1)}$ & 3 & 1 & 6000000 & 6000000 \\
5 & $(3125,45)$ & $G_1$ & 3 & 2 & 750000000 & 750000000 \\
5 & $(3125,72)$ & $E_1\times\mathbb Z_p^{(2)}$ & 4 & 1 & 90000000000 & 90000000000 \\
5 & $(3125,75)$ & $E_2$ & 4 & 1 & 23400000000 & 23400000000 \\
5 & $(15625,92)$ & $G_1\times\mathbb Z_p^{(1)}$ & 4 & 2 & 9375000000000 & 9375000000000 \\
5 & $(15625,220)$ & $F_3$ & 3 & 3 & 2906250000000 & 2906250000000 \\
5 & $(15625,240)$ & $G_2$ & 4 & 2 & 180000000000 & 180000000000 \\
5 & $(15625,258)$ & $G_3$ & 4 & 2 & 468750000000 & 468750000000 \\
5 & $(15625,276)$ & $G_4$ & 4 & 2 & 292500000000 & 292500000000 \\
\bottomrule
\end{tabular}
\end{table}

Table~\ref{tab:samples} illustrates the Lie algebra invariant formulas in Theorem~B and Proposition~\ref{tes} and the rank two formulas in Propositions~\ref{prop:capable-rank-two-invariants} and~\ref{prop:noncapable-rank-two-invariants}, subject to their respective hypotheses. The 180 sampled spaces have dimension $m=2$, with 60 for each $(p,d)=(3,5),(5,6),(3,7)$, with a fixed random seed of 1. Half of the samples were generated using sparse alternating forms, and the first 20 in each set (60 in total) were also checked with HAP. All available comparisons agree.

\begin{table}[H]
\caption{Invariants of sampled spaces of alternating forms.}\label{tab:samples}
\centering\small
\begin{tabular}{cccccc}
\toprule
$n$ & special & capable & $M_L$ & $e_L$ & samples\\
\midrule
7 & yes & yes & 9 & 11 & 29 \\
7 & no & yes & 12 & 14 & 13 \\
7 & no & yes & 13 & 15 & 10 \\
7 & yes & no & 10 & 12 & 8 \\
8 & no & yes & 14 & 16 & 3 \\
8 & no & yes & 17 & 19 & 11 \\
8 & no & yes & 18 & 20 & 2 \\
8 & yes & no & 13 & 15 & 32 \\
8 & yes & no & 15 & 17 & 1 \\
8 & no & no & 15 & 17 & 11 \\
9 & no & yes & 23 & 25 & 8 \\
9 & no & yes & 24 & 26 & 7 \\
9 & yes & no & 19 & 21 & 31 \\
9 & no & no & 19 & 21 & 3 \\
9 & no & no & 21 & 23 & 11 \\
\bottomrule
\end{tabular}
\end{table}

In addition, 20 comparisons with LieAlgDB for named Lie algebras of dimensions five and six over $\mathbb F_3$ and $\mathbb F_5$ agreed in multiplier dimension, exterior square dimension, and capability.

\clearpage
\appendix
\section{GAP programs}\label{app:gap}
This appendix provides the GAP programs and parameter settings used in Section~\ref{sec6}, with each stage run separately after loading the first listing. To match the archived logs, the internal script labels \texttt{"P5.8"} and \texttt{"P5.9"} correspond to Propositions~\ref{prop:capable-rank-two-invariants} and~\ref{prop:noncapable-rank-two-invariants}, and \texttt{Lemma sp}, \texttt{Lemma he}, and \texttt{Lemma core} correspond to Lemmas~\ref{sp}, \ref{he}, and~\ref{core}.

\subsection*{Shared library}
\begin{lstlisting}
#############################################################################
# nb_lib.g -- shared GAP code for the notebook "Class two exponent-p groups and Lie algebras"
# Everything printed as  ROW|<table>|key=value|key=value ...  is read back by the notebook.
#############################################################################
SizeScreen([100000, 24]);
LoadPackage("autpgrp");
LoadPackage("hap");
LoadPackage("smallgrp");
CosetTableDefaultMaxLimit := 40000000;

# ------------------------------------------------------------------ output helpers
Row := function(table, kv)
  local x;
  Print("ROW|", table);
  for x in kv do Print("|", x[1], "=", x[2]); od;
  Print("\n");
end;
Flag := function(b) if b then return "OK"; else return "FAIL"; fi; end;

# ------------------------------------------------------------------ small helpers
LogP := function(p, N) return Length(FactorsInt(N)); end;
IsElemAb := function(H, p) return IsAbelian(H) and (Size(H) = 1 or Exponent(H) = p); end;
PairIndex := function(d, i, j)       # position of the pair (i<j) in lexicographic order
  local idx, a, b;
  idx := 0;
  for a in [1..d-1] do for b in [a+1..d] do
    idx := idx + 1;
    if a = i and b = j then return idx; fi;
  od; od;
  return fail;
end;
NonResidue := function(p) local t; t := 2; while Legendre(t, p) <> -1 do t := t + 1; od; return t; end;
VecOf := function(p, d, pairs)       # pairs = list of [coef, i, j]: the alternating form  sum coef e_i ^ e_j
  local v, x, F;
  F := GF(p); v := List([1..d*(d-1)/2], i -> Zero(F));
  for x in pairs do v[PairIndex(d, x[2], x[3])] := x[1] * One(F); od;
  return v;
end;

# ------------------------------------------------------------------ the group G_B and the Lie algebra L_B built from m forms S
# S = list of m vectors of length d(d-1)/2:   [x_j,x_i] = prod_k z_k^{S[k][pair(i,j)]}   (exponent p, class 2)
MakeGroup := function(p, d, S)
  local m, n, F, coll, i, j, k, w, idx, e;
  m := Length(S); n := d + m;
  F := FreeGroup(n);
  coll := SingleCollector(F, List([1..n], i -> p));
  for i in [1..d-1] do for j in [i+1..d] do
    idx := PairIndex(d, i, j);
    w := F.(j);
    for k in [1..m] do
      e := IntFFE(S[k][idx]);
      if e <> 0 then w := w * F.(d+k)^e; fi;
    od;
    SetConjugate(coll, j, i, w);
  od; od;
  return GroupByRws(coll);
end;
# plain structure-constant record  (basis x_1..x_d, z_1..z_m)
LieFromForms := function(p, d, S)
  local m, n, F, brk, i, j, k, v, idx;
  m := Length(S); n := d + m; F := GF(p);
  brk := List([1..n], i -> List([1..n], j -> List([1..n], k -> Zero(F))));
  for i in [1..d-1] do for j in [i+1..d] do
    idx := PairIndex(d, i, j);
    v := List([1..n], k -> Zero(F));
    for k in [1..m] do v[d+k] := S[k][idx]; od;
    brk[i][j] := v; brk[j][i] := -v;
  od; od;
  return rec(d := d, m := m, n := n, brk := brk, p := p);
end;
# Lie algebra data of a class-two exponent-p group G, in the basis (lifts of minimal generators, pcgs of G')
LieFromGroup := function(G, p)
  local gens, d, D, pc, m, n, F, brk, i, j, c, ex, v;
  gens := MinimalGeneratingSet(G);
  d := Length(gens); D := DerivedSubgroup(G); pc := Pcgs(D); m := Length(pc); n := d + m; F := GF(p);
  brk := List([1..n], i -> List([1..n], j -> List([1..n], k -> Zero(F))));
  for i in [1..d-1] do for j in [i+1..d] do
    c := Comm(gens[i], gens[j]);
    ex := ExponentsOfPcElement(pc, c);
    v := List([1..n], k -> Zero(F));
    v{[d+1..d+m]} := ex * One(F);
    brk[i][j] := v; brk[j][i] := -v;
  od; od;
  return rec(d := d, m := m, n := n, brk := brk, p := p, gens := gens, pc := pc);
end;
FormsOfLie := function(L)             # back to the list of m forms
  local d, m, pairs;
  d := L.d; m := L.m; pairs := Combinations([1..d], 2);
  return List([1..m], k -> List(pairs, pr -> L.brk[pr[1]][pr[2]][d + k]));
end;
# GAP library Lie algebra (LieAlgebraByStructureConstants) from the same data
MakeLieAlg := function(L)
  local F, T, i, j, k, c;
  F := GF(L.p);
  T := EmptySCTable(L.n, Zero(F), "antisymmetric");
  for i in [1..L.n-1] do for j in [i+1..L.n] do
    c := [];
    for k in [1..L.n] do if L.brk[i][j][k] <> Zero(F) then Append(c, [L.brk[i][j][k], k]); fi; od;
    if c <> [] then SetEntrySCTable(T, i, j, c); fi;
  od; od;
  return LieAlgebraByStructureConstants(F, T);
end;
# readable brackets:  [x1,x2]=z1+2*z2 ...   (coefficients in -(p-1)/2..(p-1)/2)
BracketString := function(L)
  local d, m, p, s, i, j, k, c, parts, e, first;
  d := L.d; m := L.m; p := L.p; s := "";
  for i in [1..d-1] do for j in [i+1..d] do
    parts := "";
    for k in [1..m] do
      e := IntFFE(L.brk[i][j][d + k]);
      if e > p/2 then e := e - p; fi;
      if e <> 0 then
        if parts <> "" and e > 0 then Append(parts, "+"); fi;
        if e = 1 then Append(parts, Concatenation("z", String(k)));
        elif e = -1 then Append(parts, Concatenation("-z", String(k)));
        else Append(parts, Concatenation(String(e), "*z", String(k))); fi;
      fi;
    od;
    if parts <> "" then
      if s <> "" then Append(s, ", "); fi;
      Append(s, Concatenation("[x", String(i), ",x", String(j), "]=", parts));
    fi;
  od; od;
  if s = "" then s := "abelian"; fi;
  return s;
end;

# ------------------------------------------------------------------ Lie side, own Chevalley-Eilenberg code
LieInvariants := function(L)
  local n, p, F, pairs, triples, pidx, np, D3, a, b, c, row, t, r3, r2, D2, Zbasis, Fn, rows, bb, wv, z, rk, wedgeVec, res, addTerm;
  n := L.n; p := L.p; F := GF(p);
  pairs := Combinations([1..n], 2); np := Length(pairs);
  pidx := function(a, b) return Position(pairs, [a, b]); end;
  wedgeVec := function(k, c)
    local v; v := List([1..np], x -> Zero(F));
    if k < c then v[pidx(k, c)] := One(F); elif k > c then v[pidx(c, k)] := -One(F); fi;
    return v;
  end;
  addTerm := function(u, c)
    local v, k; v := List([1..np], x -> Zero(F));
    for k in [1..n] do if u[k] <> Zero(F) then v := v + u[k] * wedgeVec(k, c); fi; od;
    return v;
  end;
  triples := Combinations([1..n], 3); D3 := [];
  for t in triples do
    a := t[1]; b := t[2]; c := t[3];
    row := addTerm(L.brk[a][b], c) - addTerm(L.brk[a][c], b) + addTerm(L.brk[b][c], a);
    Add(D3, row);
  od;
  r3 := RankMat(D3);
  D2 := List(pairs, pr -> L.brk[pr[1]][pr[2]]); r2 := RankMat(D2);
  res := rec(n := n, m := r2, wedge := np - r3, M := np - r2 - r3);
  Zbasis := NullspaceMat(List([1..n], a -> Concatenation(L.brk[a])));
  Fn := NullspaceMat(TransposedMat(D3));
  if Length(Zbasis) = 0 then res.Z := 0; res.Zwedge := 0; res.capable := true; return res; fi;
  rows := [];
  for z in Zbasis do
    row := [];
    for bb in [1..n] do
      wv := addTerm(z, bb);
      if Length(Fn) > 0 then Append(row, List(Fn, f -> f * wv)); fi;
    od;
    Add(rows, row);
  od;
  if Length(rows[1]) = 0 then rk := 0; else rk := RankMat(rows); fi;
  res.Z := Length(Zbasis); res.Zwedge := Length(Zbasis) - rk; res.capable := (res.Zwedge = 0);
  return res;
end;
# ------------------------------------------------------------------ Lie side, GAP/HAP library functions
#   LieAlgebraByStructureConstants (GAP library), LieExteriorSquare and LieEpiCentre (HAP)
HapLieAlg := function(A)
  local ext, w, der, ep;
  ext := LieExteriorSquare(A);
  w := Dimension(Source(ext.homomorphism));
  der := Dimension(LieDerivedSubalgebra(A));
  ep := Dimension(LieEpiCentre(A));
  return rec(wedge := w, M := w - der, epi := ep, capable := (ep = 0), centre := Dimension(LieCentre(A)), nilpotent := IsLieNilpotent(A));
end;
HapLie := function(L)
  return HapLieAlg(MakeLieAlg(L));
end;

# ------------------------------------------------------------------ group side (HAP): tensor and exterior squares
GroupSide := function(G, p)
  local D, m, n, d, T, TG, nab, ext, K, r;
  n := LogP(p, Size(G)); D := DerivedSubgroup(G); m := LogP(p, Size(D)); d := n - m;
  T := NonabelianTensorSquare(G);
  TG := Source(T.homomorphism);
  nab := Subgroup(TG, List(Elements(G), g -> T.pairing(g, g)));
  ext := FactorGroup(TG, nab);
  K := Kernel(T.homomorphism);
  return rec(n := n, m := m, d := d, wedge := LogP(p, Size(ext)), tensor := LogP(p, Size(TG)), J2 := LogP(p, Size(K)),
             nabla := LogP(p, Size(nab)),
             elem := IsElemAb(ext, p) and IsElemAb(TG, p) and IsElemAb(K, p),
             capable := (Size(EpiCentre(G)) = 1),
             special := (Size(Centre(G)) = Size(D)), Z := LogP(p, Size(Centre(G))));
end;

# ------------------------------------------------------------------ comparisons of algebraic invariants
# returns list of failure messages; r = dim M(G); gs = record from GroupSide; capable/special as booleans
CheckProps := function(n, m, d, r, wedge, tensor, J2, capable, special)
  local msgs, k, pred;
  msgs := [];
  if wedge <> r + m then Add(msgs, "P5.6 wedge"); fi;
  if tensor <> r + m + Binomial(d + 1, 2) then Add(msgs, "P5.6 tensor"); fi;
  if J2 <> r + Binomial(d + 1, 2) then Add(msgs, "P5.6 J2"); fi;
  if m = 2 then
    if capable and special then
      if n = 5 then pred := [6, 8, 14, 12]; elif n = 6 then pred := [8, 10, 20, 18]; elif n = 7 then pred := [9, 11, 26, 24]; else pred := fail; fi;
      if pred = fail or [r, wedge, tensor, J2] <> pred then Add(msgs, "P5.8"); fi;
    elif not capable then
      k := (n - 3) * (n - 2) / 2;
      if not ([r, wedge, tensor, J2] = [k - 2, k, (n - 2)^2, (n - 2)^2 - 2] or [r, wedge, tensor, J2] = [k, k + 2, n^2 - 4*n + 6, (n - 2)^2]) then Add(msgs, "P5.9"); fi;
    fi;
  fi;
  return msgs;
end;

# ------------------------------------------------------------------ names used in the paper
# Each entry: key, group name, Lie algebra name, d, m, forms of the GROUP presentation (Lemma sp), forms of the LIE table (Lemma he)
NamedTypes := function(p)
  local t, e;
  t := NonResidue(p);
  e := function(d, l) return VecOf(p, d, l); end;
  return [
   rec(key := "E1", gname := "E1 = extraspecial p^(1+2), exponent p", lname := "H(1) (3-dim Heisenberg)", dbname := "N3_2 (not in LieAlgDB: dim<5)", d := 2, m := 1,
       Sg := [e(2, [[1,1,2]])], Sl := [e(2, [[1,1,2]])]),
   rec(key := "E2", gname := "E2 = extraspecial p^(1+4), exponent p", lname := "H(2)", dbname := "N5_4", d := 4, m := 1,
       Sg := [e(4, [[1,1,2],[1,3,4]])], Sl := [e(4, [[1,1,2],[1,3,4]])]),
   rec(key := "G1", gname := "G1 = Phi_4(15)", lname := "L_{5,8}", dbname := "N5_8", d := 3, m := 2,
       Sg := [e(3, [[1,1,2]]), e(3, [[1,1,3]])], Sl := [e(3, [[1,1,2]]), e(3, [[1,1,3]])]),
   rec(key := "G2", gname := "G2 = Phi_12(16) = E1 x E1", lname := "L_{6,22}(1) = H(1)+H(1)", dbname := "N6_22(1)", d := 4, m := 2,
       Sg := [e(4, [[1,1,2]]), e(4, [[1,3,4]])], Sl := [e(4, [[1,1,2],[1,3,4]]), e(4, [[1,1,3],[1,2,4]])]),
   rec(key := "G3", gname := "G3 = Phi_13(16)", lname := "L_{6,22}(0)", dbname := "N6_22(0)", d := 4, m := 2,
       Sg := [e(4, [[1,1,3],[1,2,4]]), e(4, [[1,1,4]])], Sl := [e(4, [[1,1,2],[1,3,4]]), e(4, [[1,1,3]])]),
   rec(key := "G4", gname := Concatenation("G4 = Phi_15(16), t=", String(t)), lname := Concatenation("L_{6,22}(t), t=", String(t)), dbname := "N6_22(t)", d := 4, m := 2,
       Sg := [e(4, [[1,1,3],[1,2,4]]), e(4, [[1,1,4],[t,2,3]])], Sl := [e(4, [[1,1,2],[1,3,4]]), e(4, [[1,1,3],[t,2,4]])]),
   rec(key := "G5", gname := "G5 = T (order p^7)", lname := "L_1", dbname := "(dim 7: not in LieAlgDB nilpotent identification)", d := 5, m := 2,
       Sg := [e(5, [[1,1,2],[1,3,4]]), e(5, [[1,2,3],[1,4,5]])], Sl := [e(5, [[1,1,2],[1,3,4]]), e(5, [[1,1,5],[1,2,3]])]),
   rec(key := "F3", gname := "free class-2 exp-p group on 3 generators", lname := "L_{6,26} (free 2-step nilpotent, 3 gens)", dbname := "N6_26", d := 3, m := 3,
       Sg := [e(3, [[1,1,2]]), e(3, [[1,1,3]]), e(3, [[1,2,3]])], Sl := [e(3, [[1,1,2]]), e(3, [[1,1,3]]), e(3, [[1,2,3]])])
  ];
end;
# radical of the forms (vectors u of U with B_k(u,.) = 0 for all k) and the reduced forms on a complement
ReduceForms := function(p, d, S)
  local F, m, k, i, j, Bm, rad, steinitz, comp, newS, c1, c2, v, r;
  F := GF(p); m := Length(S);
  Bm := List([1..m], k -> NullMat(d, d, F));
  for k in [1..m] do for i in [1..d-1] do for j in [i+1..d] do
    Bm[k][i][j] := S[k][PairIndex(d, i, j)]; Bm[k][j][i] := -S[k][PairIndex(d, i, j)];
  od; od; od;
  rad := NullspaceMat(TransposedMat(Concatenation(List(Bm, TransposedMat))));
  r := Length(rad);
  if r = 0 then return rec(d := d, m := m, S := S, k := 0); fi;
  steinitz := BaseSteinitzVectors(IdentityMat(d, F), rad);
  comp := steinitz.factorspace;
  newS := List([1..m], k -> []);
  for c1 in [1..Length(comp)-1] do for c2 in [c1+1..Length(comp)] do
    for k in [1..m] do Add(newS[k], comp[c1] * Bm[k] * comp[c2]); od;
  od; od;
  return rec(d := d - r, m := m, S := newS, k := r);
end;

# ------------------------------------------------------------------ SmallGroups library
OrderAvailable := function(p, n)
  if SmallGroupsAvailable(p^n) then return NrSmallGroups(p^n); else return fail; fi;
end;
SMALLIDS := rec();
SmallIdsExpP := function(p, n)       # ids of SmallGroup(p^n,i) with exponent p and class 2
  local key, N, ids, i, G;
  key := Concatenation(String(p), "_", String(n));
  if IsBound(SMALLIDS.(key)) then return SMALLIDS.(key); fi;
  N := OrderAvailable(p, n);
  if N = fail then SMALLIDS.(key) := fail; return fail; fi;
  ids := [];
  for i in [1..N] do
    G := SmallGroup(p^n, i);
    if Exponent(G) = p and NilpotencyClassOfGroup(G) = 2 then Add(ids, i); fi;
  od;
  SMALLIDS.(key) := ids;
  return ids;
end;
# ------------------------------------------------------------------ invariant keys used for identification
# rank distribution of the nonzero forms in the span of S (an invariant of the GL(d,p)-orbit)
RankProfile := function(p, d, S)
  local F, m, ranks, c, f, A, i, j, k, v;
  F := GF(p); m := Length(S); ranks := [];
  for c in Tuples(Elements(F), m) do
    if not IsZero(c) then
      f := c * S;
      A := NullMat(d, d, F);
      for i in [1..d-1] do for j in [i+1..d] do
        A[i][j] := f[PairIndex(d, i, j)]; A[j][i] := -f[PairIndex(d, i, j)];
      od; od;
      Add(ranks, RankMat(A));
    fi;
  od;
  return Collected(ranks);
end;
# invariant key of a space of forms: [d, m, rank profile, dim M, dim L^L, dim Z, capable]
InvKey := function(p, d, S)
  local li;
  li := LieInvariants(LieFromForms(p, d, S));
  return [d, Length(S), RankProfile(p, d, S), li.M, li.wedge, li.Z, li.capable];
end;
# SmallGroup identifier [order, i] of a group G of exponent p and class 2.
#   Uses IdGroup when the library supports it for this order; otherwise it matches the invariant key
#   (|Z|, |Aut|, rank profile of the commutator forms, dim M, capability) against the exponent-p class-2 groups of that order
#   and returns the id only if exactly one library group has the same key.
FindSmallId := function(G, p)
  local n, ids, L, key, hits, i, H, LH, Gkey, extra;
  n := LogP(p, Size(G));
  if IdGroupsAvailable(Size(G)) then return IdGroup(G); fi;
  ids := SmallIdsExpP(p, n);
  if ids = fail then return fail; fi;
  L := LieFromGroup(G, p);
  key := [InvKey(p, L.d, FormsOfLie(L)), Size(Centre(G)), Size(AutomorphismGroup(G))];
  hits := [];
  for i in ids do
    H := SmallGroup(p^n, i);
    if Size(Centre(H)) = Size(Centre(G)) and Size(DerivedSubgroup(H)) = Size(DerivedSubgroup(G)) then
      LH := LieFromGroup(H, p);
      if [InvKey(p, LH.d, FormsOfLie(LH)), Size(Centre(H)), Size(AutomorphismGroup(H))] = key then Add(hits, i); fi;
    fi;
  od;
  if Length(hits) = 1 then return [p^n, hits[1]]; fi;
  return fail;
end;
IdString := function(id)
  if id = fail then return "not in this SmallGrp installation (or not unique)"; fi;
  return Concatenation("SmallGroup(", String(id[1]), ",", String(id[2]), ")");
end;

# ------------------------------------------------------------------ naming a group / Lie algebra through the named types of the paper
# A group (Lie algebra) is named when its radical-free reduction has the same invariant key as a named type.
NAMEDCACHE := rec();
NameOf := function(p, d, S)
  local key, red, nt, types, keys, k;
  key := Concatenation("p", String(p));
  if not IsBound(NAMEDCACHE.(key)) then
    types := NamedTypes(p);
    NAMEDCACHE.(key) := rec(types := types, keys := List(types, x -> InvKey(p, x.d, x.Sl)));
  fi;
  red := ReduceForms(p, d, S);
  k := InvKey(p, red.d, red.S);
  for nt in [1..Length(NAMEDCACHE.(key).types)] do
    if NAMEDCACHE.(key).keys[nt] = k then
      types := ShallowCopy(NAMEDCACHE.(key).types[nt]);
      types.k := red.k;
      return types;
    fi;
  od;
  return rec(key := "unnamed", k := red.k, gname := "", lname := "", dbname := "-", d := red.d, m := red.m, invkey := k);
end;
NameStrings := function(nm, p)
  local g, l, db;
  if nm.key = "unnamed" then
    return rec(g := Concatenation("unnamed: reduced d'=", String(nm.d), ", m=", String(nm.m), " (rank profile ", String(nm.invkey[3]), ") x C_p^", String(nm.k)),
               l := Concatenation("unnamed: reduced d'=", String(nm.d), ", m=", String(nm.m), " + F^", String(nm.k)), db := "-");
  fi;
  g := nm.gname; l := nm.lname; db := nm.dbname;
  if nm.k > 0 then
    g := Concatenation(g, " x C_p^", String(nm.k));
    l := Concatenation(l, " + F^", String(nm.k));
    if nm.key = "E1" and nm.k = 2 then db := "N5_2";
    elif nm.key = "E1" and nm.k = 3 then db := "N6_2";
    elif nm.key = "E2" and nm.k = 1 then db := "N6_4";
    elif nm.key = "G1" and nm.k = 1 then db := "N6_8";
    else db := "(abelian summand; outside LieAlgDB dimensions 5, 6)"; fi;
  fi;
  return rec(g := g, l := l, db := db);
end;

# ------------------------------------------------------------------ orbits of GL(d,p) on m-dimensional subspaces of Lambda^2
Lam2 := function(g, d)
  local pairs;
  pairs := Combinations([1..d], 2);
  return List(pairs, pr -> List(pairs, qr -> g[pr[1]][qr[1]] * g[pr[2]][qr[2]] - g[pr[1]][qr[2]] * g[pr[2]][qr[1]]));
end;
OrbitRepresentatives := function(p, d, m)
  local N, G2, V, subs, orbs;
  N := d * (d - 1) / 2;
  G2 := Group(List(GeneratorsOfGroup(GL(d, p)), g -> Lam2(g, d)));
  V := GF(p)^N;
  subs := List(Subspaces(V, m), x -> BasisVectors(CanonicalBasis(x)));
  orbs := Orbits(G2, subs, OnSubspacesByCanonicalBasis);
  return List(orbs, o -> o[1]);
end;
# m = 2, d <= 5: every 2-dimensional space of forms contains a form of rank 2 or 4; take it as f1 (e12 or e12+e34) and
# let the stabilizer of <f1> act on the 2-dimensional spaces containing f1.   (Representatives may repeat.)
OrbitRepsM2 := function(p, d)
  local N, G2, V, F, f1list, f1, st, ph, comp, basisC, lines, subs, orbs, res, v;
  N := d*(d-1)/2; F := GF(p); V := F^N;
  G2 := Group(List(GeneratorsOfGroup(GL(d, p)), g -> Lam2(g, d)));
  f1list := [VecOf(p, d, [[1,1,2]])];
  if d >= 4 then Add(f1list, VecOf(p, d, [[1,1,2],[1,3,4]])); fi;
  res := [];
  for f1 in f1list do
    st := Stabilizer(G2, BasisVectors(CanonicalBasis(Subspace(V, [f1]))), OnSubspacesByCanonicalBasis);
    ph := PositionNonZero(f1);
    comp := Filtered([1..N], i -> i <> ph);
    basisC := List(comp, i -> BasisVectors(Basis(V))[i]);
    lines := List(Subspaces(Subspace(V, basisC), 1), x -> BasisVectors(CanonicalBasis(x))[1]);
    subs := List(lines, c -> BasisVectors(CanonicalBasis(Subspace(V, [f1, c]))));
    orbs := Orbits(st, subs, OnSubspacesByCanonicalBasis);
    Append(res, List(orbs, o -> o[1]));
  od;
  return res;
end;
\end{lstlisting}
\subsection*{Group inventory}
\begin{lstlisting}
PRIMES := [3,5];
NLIST := [3,4,5,6];
# Stage "ids": which SmallGroups of order p^n have exponent p and class 2
for p in PRIMES do
  for n in NLIST do
    ids := SmallIdsExpP(p, n);
    if ids = fail then
      Row("ids", [["p", p], ["n", n], ["available", false], ["ids", "-"]]);
    else
      Row("ids", [["p", p], ["n", n], ["available", true], ["count", Length(ids)], ["ids", JoinStringsWithSeparator(List(ids, String), ",")]]);
    fi;
  od;
od;
\end{lstlisting}
\subsection*{Named groups}
\begin{lstlisting}
PRIMES := [3,5];
# Stage "named": the groups and Lie algebras that carry names in the paper.
#   * the group of each name is built from the presentation in Lemma sp  (forms Sg),
#   * the Lie algebra from the multiplication table in Lemma he           (forms Sl).
#   Lemma core says that L_G is that Lie algebra.  We test: invariant keys of Sg and Sl agree
#   (rank profile of the forms, dim M, dim L^L, dim Z, capability) and, for orders up to 729, G(Sg) and G(Sl) are isomorphic (GAP IsomorphismGroups).
for p in PRIMES do
  for nt in NamedTypes(p) do
    Gg := MakeGroup(p, nt.d, nt.Sg);
    Gl := MakeGroup(p, nt.d, nt.Sl);
    Ll := LieFromForms(p, nt.d, nt.Sl);
    kg := InvKey(p, nt.d, nt.Sg); kl := InvKey(p, nt.d, nt.Sl);
    if Size(Gg) <= 729 then isoS := Flag(IsomorphismGroups(Gg, Gl) <> fail); else isoS := "skipped (order > 729)"; fi;
    li := LieInvariants(Ll);
    hl := HapLie(Ll);
    id := FindSmallId(Gl, p);
    Row("named", [["p", p], ["key", nt.key], ["group", nt.gname], ["smallgroup", IdString(id)],
                  ["lie", nt.lname], ["liealgdb", nt.dbname], ["lie_brackets_paper_table", BracketString(Ll)],
                  ["order", Concatenation(String(p), "^", String(nt.d + nt.m))],
                  ["d", nt.d], ["m", nt.m], ["M_dim", li.M], ["capable", li.capable], ["HAP_M", hl.M], ["HAP_capable", hl.capable],
                  ["invariant_keys_agree", kg = kl], ["isomorphism_test", isoS],
                  ["ok", kg = kl and li.M = hl.M and li.capable = hl.capable and li.wedge = hl.wedge and isoS <> "FAIL"]]);
  od;
od;
\end{lstlisting}
\subsection*{Orbit enumeration}
\begin{lstlisting}
DM_LIST := [[3, 2, 1], [3, 3, 1], [3, 3, 2], [3, 3, 3], [3, 4, 1], [3, 4, 2], [3, 5, 1], [5, 2, 1], [5, 3, 1], [5, 3, 2], [5, 3, 3], [5, 4, 1], [5, 4, 2]];
# Stage "orbits" (classification by alternating forms):  isomorphism classes of groups in EX_p(n,m)  <->  GL(d,p)-orbits on m-dimensional subspaces of Lambda^2(F_p^d).
# For each (d,m) with n = d+m:   orbits found by GAP  versus  number of SmallGroups of order p^n with exponent p, class 2, |G'| = p^m;
# every orbit representative is turned into a group (collector) and identified in SmallGrp (IdGroup, or invariant key).
for dm in DM_LIST do
  p := dm[1]; d := dm[2]; m := dm[3]; n := d + m;
  reps := OrbitRepresentatives(p, d, m);
  ids := List(reps, S -> FindSmallId(MakeGroup(p, d, S), p));
  libids := SmallIdsExpP(p, n);
  if libids = fail then
    Row("orbits", [["p", p], ["d", d], ["m", m], ["n", n], ["orbits", Length(reps)], ["smallgrp_classes", "-"],
                   ["smallgroups", "order not available in this SmallGrp installation"], ["ok", "n/a"]]);
  else
    lib := Filtered(libids, i -> Size(DerivedSubgroup(SmallGroup(p^n, i))) = p^m);
    got := List(Filtered(ids, x -> x <> fail), x -> x[2]);
    ok := (Length(reps) = Length(lib)) and (Set(got) = Set(lib)) and Length(got) = Length(Set(got));
    Row("orbits", [["p", p], ["d", d], ["m", m], ["n", n], ["orbits", Length(reps)], ["smallgrp_classes", Length(lib)],
                   ["smallgroups", JoinStringsWithSeparator(List(Set(got), i -> Concatenation("SmallGroup(", String(p^n), ",", String(i), ")")), "; ")],
                   ["ok", ok]]);
  fi;
od;
\end{lstlisting}
\subsection*{Group and Lie algebra invariants}
The following parameters specify the census groups for which group invariants are computed. The remaining two groups use the parameter assignments given below.
\begin{lstlisting}
TODO := [[3, 3, 3], [3, 4, 12], [3, 5, 37], [3, 5, 62], [3, 5, 65], [3, 6, 122], [3, 6, 425], [3, 6, 440], [3, 6, 453], [3, 6, 469], [3, 6, 498], [3, 6, 501], [5, 3, 3], [5, 4, 12], [5, 5, 45], [5, 5, 72], [5, 5, 75], [5, 6, 38], [5, 6, 92], [5, 6, 124], [5, 6, 240], [5, 6, 258]];
MULT_MAX := 3125;
GROUP_SIDE := true;
# Stage "census": SmallGroups of order p^n with exponent p and class 2 (the groups given by TODO = [[p,n,i],...]).
#   group side : HAP NonabelianTensorSquare / EpiCentre / AbelianInvariantsMultiplier on the SmallGroup itself   (only if GROUP_SIDE)
#   Lie side   : own Chevalley-Eilenberg code AND the HAP library functions LieExteriorSquare / LieEpiCentre
#                on the Lie algebra L_G whose bracket is the commutator of G (Lazard correspondence for class 2, exponent p)
for item in TODO do
  p := item[1]; n := item[2]; i := item[3];
  G := SmallGroup(p^n, i);
  L := LieFromGroup(G, p);
  S := FormsOfLie(L);
  nm := NameOf(p, L.d, S);
  ns := NameStrings(nm, p);
  li := LieInvariants(L);
  hl := HapLie(L);
  if GROUP_SIDE then gs := GroupSide(G, p); else gs := fail; fi;
  Mg := fail;
  if GROUP_SIDE and p^n <= MULT_MAX then Mg := AbelianInvariantsMultiplier(G); fi;
  msgs := [];
  r := li.M;
  if Mg <> fail then
    r := Length(Mg);
    if not ForAll(Mg, x -> x = p) then Add(msgs, "M(G) not elementary abelian"); fi;
    if li.M <> r then Add(msgs, "M(G) vs M(L_G)"); fi;
  fi;
  if gs <> fail then
    if not gs.elem then Add(msgs, "not elementary abelian"); fi;
    if gs.nabla <> Binomial(L.d + 1, 2) then Add(msgs, "nabla"); fi;
    if gs.wedge <> li.wedge then Add(msgs, "wedge group vs Lie"); fi;
    if gs.capable <> li.capable then Add(msgs, "capable group vs Lie"); fi;
    Append(msgs, CheckProps(n, L.m, L.d, r, gs.wedge, gs.tensor, gs.J2, gs.capable, gs.special));
  else
    # Lie side only: Prop 5.6 / 5.8 / 5.9 read off from dim M(L), dim L^L (tensor and J2 are given by Prop 5.6 itself)
    Append(msgs, CheckProps(n, L.m, L.d, r, li.wedge, r + L.m + Binomial(L.d + 1, 2), r + Binomial(L.d + 1, 2), li.capable, li.Z = L.m));
  fi;
  if hl.wedge <> li.wedge or hl.M <> li.M or hl.capable <> li.capable then Add(msgs, "own CE vs HAP Lie"); fi;
  special := (li.Z = L.m);
  cap := li.capable;
  scope := "";
  if L.m = 2 then
    if cap and special then scope := "Prop 5.8";
    elif cap then scope := "capable, not special: outside Prop 5.8/5.9";
    else scope := "Prop 5.9"; fi;
  fi;
  if Mg <> fail then Mdim := Length(Mg); else Mdim := "-"; fi;
  if gs <> fail then
    gcols := [["wedge_group", gs.wedge], ["tensor_group", gs.tensor], ["J2_group", gs.J2], ["capable_group", gs.capable]];
  else
    gcols := [["wedge_group", "-"], ["tensor_group", "-"], ["J2_group", "-"], ["capable_group", "-"]];
  fi;
  Row("census", Concatenation(
     [["p", p], ["n", n], ["group", IdString([p^n, i])], ["group_name", ns.g], ["lie_name", ns.l], ["liealgdb", ns.db],
      ["lie_brackets", BracketString(L)], ["d", L.d], ["m", L.m], ["special", special], ["capable", cap], ["dimZ", li.Z],
      ["M_group", Mdim]],
     gcols,
     [["M_Lie_own", li.M], ["wedge_Lie_own", li.wedge],
      ["M_HAP_Lie", hl.M], ["wedge_HAP_Lie", hl.wedge], ["capable_HAP_Lie", hl.capable], ["scope", scope],
      ["group_side", GROUP_SIDE], ["failures", msgs], ["ok", Length(msgs) = 0]]));
od;
\end{lstlisting}
The following parameters restrict the computation to Lie algebra invariants for the two remaining groups. After setting these parameters, rerun the preceding census loop.
\begin{lstlisting}
TODO := [[5,6,220],[5,6,276]];
MULT_MAX := 3125;
GROUP_SIDE := false;
\end{lstlisting}
\subsection*{Groups of order \texorpdfstring{$3^7$}{3\textasciicircum 7}}
\begin{lstlisting}
N7_PRIME := 3;
N7_GROUP_MULT := false;
# Stage "n7": groups of order p^7, exponent p, class 2, |G'| = p^2  (d = 5, m = 2), built from the orbit representatives of
# GL(5,p) on 2-dimensional spaces of alternating forms. The recorded run uses p=3; SmallGrp includes order 2187.
p := N7_PRIME; d := 5; m := 2; n := 7;
reps := OrbitRepsM2(p, d);
keys := []; classes := [];
for S in reps do
  k := InvKey(p, d, S);
  pos := Position(keys, k);
  if pos = fail then Add(keys, k); Add(classes, [S]); else Add(classes[pos], S); fi;
od;
Row("n7_summary", [["p", p], ["representatives_from_stabilizer_method", Length(reps)], ["distinct_invariant_keys", Length(keys)],
                   ["library_has_order", SmallGroupsAvailable(p^n)]]);
for c in [1..Length(classes)] do
  S := classes[c][1];
  G := MakeGroup(p, d, S);
  L := LieFromForms(p, d, S);
  nm := NameOf(p, d, S); ns := NameStrings(nm, p);
  li := LieInvariants(L); hl := HapLie(L);
  gs := GroupSide(G, p);
  Mg := "-";
  if N7_GROUP_MULT then Mg := Length(AbelianInvariantsMultiplier(G)); fi;
  r := li.M; if Mg <> "-" then r := Mg; fi;
  msgs := [];
  if Mg <> "-" and Mg <> li.M then Add(msgs, "M(G) vs M(L_G)"); fi;
  if not gs.elem then Add(msgs, "not elementary abelian"); fi;
  if gs.wedge <> li.wedge then Add(msgs, "wedge group vs Lie"); fi;
  if gs.capable <> li.capable then Add(msgs, "capable group vs Lie"); fi;
  if hl.wedge <> li.wedge or hl.M <> li.M or hl.capable <> li.capable then Add(msgs, "own CE vs HAP Lie"); fi;
  Append(msgs, CheckProps(n, m, d, r, gs.wedge, gs.tensor, gs.J2, gs.capable, gs.special));
  special := (li.Z = m);
  scope := "";
  if li.capable and special then scope := "Prop 5.8(3)"; elif not li.capable then scope := "Prop 5.9"; else scope := "capable, not special: outside Prop 5.8/5.9"; fi;
  Row("n7", [["class", c], ["reps_in_class", Length(classes[c])], ["group", IdString(FindSmallId(G, p))], ["group_name", ns.g], ["lie_name", ns.l],
             ["lie_brackets", BracketString(L)], ["special", special], ["capable", li.capable], ["dimZ", li.Z],
             ["M_group", Mg], ["wedge_group", gs.wedge], ["tensor_group", gs.tensor], ["J2_group", gs.J2],
             ["M_Lie_own", li.M], ["wedge_Lie_own", li.wedge], ["M_HAP_Lie", hl.M], ["wedge_HAP_Lie", hl.wedge], ["capable_HAP_Lie", hl.capable],
             ["scope", scope], ["failures", msgs], ["ok", Length(msgs) = 0]]);
od;
\end{lstlisting}
\subsection*{Automorphisms and Lazard realization}
\begin{lstlisting}
SEED := 1;
NPAIRS := 40;
TODO := [[3, 3, 3], [3, 4, 12], [3, 5, 37], [3, 5, 62], [3, 5, 65], [3, 6, 122], [3, 6, 425], [3, 6, 440], [3, 6, 453], [3, 6, 469], [3, 6, 498], [3, 6, 501], [5, 3, 3], [5, 4, 12], [5, 5, 45], [5, 5, 72], [5, 5, 75], [5, 6, 38], [5, 6, 92], [5, 6, 124], [5, 6, 220], [5, 6, 240], [5, 6, 258], [5, 6, 276]];
# Stage "aut_lazard": comparison of automorphism groups and Lazard realizations.
#  |Aut(G)|  : GAP AutomorphismGroup (AutPGrp).
#  |Aut(L_G)|: p^(d m) * #{ g in GL(d,p) : g preserves the commutator map U^U -> W }  (count by orbit-stabilizer on the form space,
#              checked by brute force over GL(d,p) when d <= 3).
#  Lazard    : psi : L_G -> (G,+), x+y = x*y*[x,y]^((p-1)/2), is bijective (|G| <= 729), additive and bracket preserving on random pairs.
FormSpace := function(L)
  local d, m, pairs;
  d := L.d; m := L.m; pairs := Combinations([1..d], 2);
  return BasisVectors(CanonicalBasis(Subspace(GF(L.p)^Length(pairs), FormsOfLie(L))));
end;
AutLieCount := function(L)
  local p, d, m, S, G2, orb;
  p := L.p; d := L.d; m := L.m;
  S := FormSpace(L);
  G2 := Group(List(GeneratorsOfGroup(GL(d, p)), g -> Lam2(g, d)));
  orb := Orbit(G2, S, OnSubspacesByCanonicalBasis);
  return rec(autL := p^(d*m) * Size(GL(d, p)) / Length(orb), pairs := Size(GL(d, p)) / Length(orb));
end;
BruteStab := function(L)
  local p, d, S, cnt, g, M, im;
  p := L.p; d := L.d; S := FormSpace(L); cnt := 0;
  for g in GL(d, p) do
    M := Lam2(g, d); im := List(S, v -> v * M);
    if RankMat(Concatenation(S, im)) = Length(S) then cnt := cnt + 1; fi;
  od;
  return cnt;
end;
LazardCheck := function(G, p, L, npairs)
  local gens, pc, d, m, n, psi, add, F, ok, v, w, cnt, elts, imgs, bracket, sz;
  d := L.d; m := L.m; n := L.n; gens := L.gens; pc := L.pc; F := GF(p);
  add := function(x, y) return x * y * Comm(x, y)^((p - 1) / 2); end;
  psi := function(v)
    local e, i; e := One(G);
    for i in [1..d] do e := add(e, gens[i]^IntFFE(v[i])); od;
    for i in [1..m] do e := add(e, pc[i]^IntFFE(v[d + i])); od;
    return e;
  end;
  bracket := function(v, w)
    local r, i, j; r := List([1..n], k -> Zero(F));
    for i in [1..n] do for j in [1..n] do
      if v[i] <> Zero(F) and w[j] <> Zero(F) then r := r + v[i] * w[j] * L.brk[i][j]; fi;
    od; od;
    return r;
  end;
  ok := true; sz := Size(G);
  if sz <= 729 then
    elts := Elements(F^n); imgs := Set(List(elts, psi));
    if Length(imgs) <> sz then ok := false; fi;
  fi;
  for cnt in [1..npairs] do
    v := Random(F^n); w := Random(F^n);
    if add(psi(v), psi(w)) <> psi(v + w) then ok := false; fi;
    if Comm(psi(v), psi(w)) <> psi(bracket(v, w)) then ok := false; fi;
  od;
  return ok;
end;
Reset(GlobalMersenneTwister, SEED);
for item in TODO do
  p := item[1]; n := item[2]; i := item[3];
  G := SmallGroup(p^n, i);
  L := LieFromGroup(G, p);
  S := FormsOfLie(L);
  nm := NameOf(p, L.d, S); ns := NameStrings(nm, p);
  if p >= 5 and L.d >= 5 then
    Row("aut_lazard", [["p", p], ["n", n], ["group", IdString([p^n, i])], ["group_name", ns.g], ["lie_name", ns.l], ["d", L.d], ["m", L.m],
                       ["note", "skipped: the orbit of GL(d,p) on the form space is too large for the orbit-stabilizer count"], ["ok", "n/a"]]);
  else
    A1 := Size(AutomorphismGroup(G));
    r := AutLieCount(L);
    brute := "-";
    if L.d <= 3 then brute := (BruteStab(L) = r.pairs); fi;
    lz := LazardCheck(G, p, L, NPAIRS);
    Row("aut_lazard", [["p", p], ["n", n], ["group", IdString([p^n, i])], ["group_name", ns.g], ["lie_name", ns.l],
                       ["d", L.d], ["m", L.m], ["Aut_G", A1], ["Aut_L_G", r.autL], ["equal", A1 = r.autL],
                       ["pair_automorphisms", r.pairs], ["Aut_G_over_pair", A1 / r.pairs], ["p_pow_dm", p^(L.d * L.m)],
                       ["brute_force_check", brute], ["lazard_bijective_additive_bracket", lz],
                       ["ok", A1 = r.autL and lz and (brute = "-" or brute = true)]]);
  fi;
od;
\end{lstlisting}
\subsection*{Additional samples}
\begin{lstlisting}
SEED := 1;
NSAMP := 60;
SAMPLES_HAP := 20;
SAMPLE_PD := [[3,5],[5,6],[3,7]];
# Stage "sampling": Lie-side invariant comparisons on random and sparse 2-dimensional spaces of forms (class two, derived dimension 2).
#   Chevalley-Eilenberg (own code); HAP cross-check for the first 20 samples of each parameter pair.
Reset(GlobalMersenneTwister, SEED);
RandSub := function(p, d, sparse)
  local N, F, S, v, k, i;
  N := d*(d-1)/2; F := GF(p);
  while true do
    S := [];
    for k in [1..2] do
      if sparse then
        v := List([1..N], i -> Zero(F));
        for i in [1..Random([1..4])] do v[Random([1..N])] := Random(F); od;
      else v := List([1..N], i -> Random(F)); fi;
      Add(S, v);
    od;
    if RankMat(S) = 2 then return S; fi;
  od;
end;
tally := []; total := 0; bad := 0;
for pd in SAMPLE_PD do
  p := pd[1]; d := pd[2]; n := d + 2; k := (n-3)*(n-2)/2;
  for s in [1..NSAMP] do
    S := RandSub(p, d, s mod 2 = 0);
    L := LieFromForms(p, d, S);
    li := LieInvariants(L);
    ok := true;
    if s <= SAMPLES_HAP then
      hl := HapLie(L);
      if hl.wedge <> li.wedge or hl.M <> li.M or hl.capable <> li.capable then ok := false; fi;
    fi;
    cap := li.capable; spec := (li.Z = 2);
    if cap and spec then
      if n = 5 then ok := ok and [li.M, li.wedge] = [6, 8]; elif n = 6 then ok := ok and [li.M, li.wedge] = [8, 10];
      elif n = 7 then ok := ok and [li.M, li.wedge] = [9, 11]; else ok := false; fi;
    elif not cap then
      ok := ok and ([li.M, li.wedge] in [[k-2, k], [k, k+2]]);
    fi;
    total := total + 1; if not ok then bad := bad + 1; fi;
    key := [n, cap, spec, li.M, li.wedge];
    pos := PositionProperty(tally, x -> x.key = key);
    if pos = fail then
      nm := NameOf(p, d, S); ns := NameStrings(nm, p);
      Add(tally, rec(key := key, p := p, count := 1, bad := 0, example := BracketString(L), name := ns.l));
      pos := Length(tally);
    else tally[pos].count := tally[pos].count + 1; fi;
    if not ok then tally[pos].bad := tally[pos].bad + 1; fi;
  od;
od;
for t in tally do
  scope := "";
  if t.key[2] and t.key[3] then scope := "capable special (Prop 5.8)"; elif not t.key[2] then scope := "non-capable (Prop 5.9)"; else scope := "capable, not special"; fi;
  Row("sampling", [["n", t.key[1]], ["capable", t.key[2]], ["special", t.key[3]], ["M", t.key[4]], ["wedge", t.key[5]], ["scope", scope],
                   ["samples", t.count], ["violations", t.bad], ["first_example_prime", t.p], ["example_lie_name", t.name], ["example_brackets", t.example],
                   ["ok", t.bad = 0]]);
od;
Row("sampling_total", [["samples", total], ["violations", bad], ["ok", bad = 0]]);
\end{lstlisting}
\subsection*{Lie algebra database check}
\begin{lstlisting}
PRIMES := [3,5];
# Stage "liealgdb" (optional; needs the GAP package LieAlgDB of S. Cicalo and W. de Graaf).  Skipped if the package is not installed.
# Names of the nilpotent Lie algebras of dimension 5 and 6 are those of the classification of Cicalo-de Graaf-Schneider
# (Linear Algebra Appl. 436 (2012)), as implemented in LieAlgDB:  N5_2, N5_4, N5_8, N6_k, N6_22(a), N6_26, ...
#   (a) LieAlgebraIdentification applied to OUR Lie algebras (paper table, padded by abelian summands F^k) must return the expected name;
#   (b) the LieAlgDB Lie algebra NilpotentLieAlgebra(GF(p), [dim, k, a]) must have the same dim M, dim L^L and capability as ours (HAP).
if LoadPackage("liealgdb") = fail then
  Row("liealgdb", [["status", "package LieAlgDB is not installed: stage skipped"], ["ok", "n/a"]]);
else
  ParamClass := function(a, p)
    if IsZero(a) then return "0"; fi;
    if Legendre(IntFFE(a), p) = 1 then return "1"; fi;
    return "t";
  end;
  PadForms := function(p, d, k, S)
    local F, res, v, w, i, j;
    F := GF(p); res := [];
    for v in S do
      w := List([1..(d+k)*(d+k-1)/2], x -> Zero(F));
      for i in [1..d-1] do for j in [i+1..d] do
        w[PairIndex(d+k, i, j)] := v[PairIndex(d, i, j)];
      od; od;
      Add(res, w);
    od;
    return res;
  end;
  for p in PRIMES do
    Row("liealgdb_count", [["p", p], ["nilpotent_dim5", NrNilpotentLieAlgebras(GF(p), 5)], ["nilpotent_dim6", NrNilpotentLieAlgebras(GF(p), 6)]]);
    for nt in NamedTypes(p) do
      if nt.key <> "G5" then
        for k in [0..3] do
          dim := nt.d + nt.m + k;
          if dim = 5 or dim = 6 then
            ntk := ShallowCopy(nt); ntk.k := k;
            ns := NameStrings(ntk, p);
            A := MakeLieAlg(LieFromForms(p, nt.d + k, PadForms(p, nt.d, k, nt.Sl)));
            id := LieAlgebraIdentification(A);
            parts := SplitString(ns.db, "(");
            base := parts[1];
            cls := "";
            if Length(parts) > 1 then cls := SplitString(parts[2], ")")[1]; fi;
            gotbase := SplitString(id.name, "(")[1];
            pc := "-";
            if cls <> "" and Length(id.parameters) >= 1 and IsFFE(id.parameters[1]) then pc := ParamClass(id.parameters[1], p); fi;
            okid := (gotbase = base) and (cls = "" or pc = cls);
            # (b) the LieAlgDB Lie algebra itself
            num := Int(SplitString(base, "_")[2]);
            if cls = "" then pars := [dim, num];
            elif cls = "0" then pars := [dim, num, Zero(GF(p))];
            elif cls = "1" then pars := [dim, num, One(GF(p))];
            else pars := [dim, num, NonResidue(p) * One(GF(p))]; fi;
            B := NilpotentLieAlgebra(GF(p), pars);
            hA := HapLieAlg(A); hB := HapLieAlg(B);
            okinv := (hA.M = hB.M) and (hA.wedge = hB.wedge) and (hA.capable = hB.capable);
            Row("liealgdb", [["p", p], ["lie_algebra", ns.l], ["dim", dim], ["expected_LieAlgDB_name", ns.db],
                             ["LieAlgDB_identification", id.name], ["identification_matches", okid],
                             ["M_ours", hA.M], ["M_LieAlgDB", hB.M], ["wedge_ours", hA.wedge], ["wedge_LieAlgDB", hB.wedge],
                             ["capable_ours", hA.capable], ["capable_LieAlgDB", hB.capable], ["invariants_match", okinv],
                             ["ok", okid and okinv]]);
          fi;
        od;
      fi;
    od;
  od;
fi;
\end{lstlisting}

\section*{Statements and Declarations}
\noindent\textbf{Author Contributions.} Both authors contributed to the theoretical results and manuscript preparation. Farangis Johari performed the GAP computations. Both authors reviewed and approved the final manuscript.\par\smallskip
\noindent\textbf{Funding.} No funding was received specifically for this paper.\par\smallskip
\noindent\textbf{Competing Interests.} The authors declare no competing interests.\par\smallskip
\noindent\textbf{Data Availability.} The computational data supporting the results in Section~\ref{sec6} are publicly available in the GitHub repository given below.\par\smallskip
\noindent\textbf{Code Availability.} The GAP programs are provided in Appendix~\ref{app:gap}. The complete computational code and data are available at \url{https://github.com/Fara-2023/Alternating-Bilinear-Maps}.\par
\end{document}